\documentclass[11pt]{article}

\usepackage[margin=1in]{geometry}
\usepackage[utf8]{inputenc}
\usepackage[T1]{fontenc}
\usepackage{lmodern}
\DeclareFontSeriesDefault[tt]{bf}{b}
\usepackage{microtype}
\usepackage{amsmath,amssymb,amsthm}
\numberwithin{equation}{section}
\usepackage{booktabs}
\usepackage{tabularx}
\newcolumntype{R}{>{\raggedleft\arraybackslash}X}
\usepackage{array}
\usepackage{colortbl}
\newcommand{\rowrule}{\arrayrulecolor{black!15}\specialrule{0.3pt}{2pt}{2pt}\arrayrulecolor{black}}
\usepackage{relsize}
\usepackage{graphicx}
\usepackage{subcaption}
\usepackage{xcolor}
\usepackage{tikz}
\usetikzlibrary{arrows.meta,positioning,fit,backgrounds,calc}
\usepackage{listings}
\usepackage{enumitem}
\usepackage{float}

\floatstyle{ruled}
\newfloat{algorithm}{htb}{loa}
\floatname{algorithm}{Algorithm}
\newcommand{\algkw}[1]{\textbf{#1}}
\usepackage{pdflscape}
\usepackage{afterpage}
\usepackage[numbers,sort&compress]{natbib}
\usepackage[colorlinks=true,linkcolor=blue!60!black,citecolor=blue!60!black,urlcolor=blue!60!black]{hyperref}

\graphicspath{{figures/}}

\newtheorem{proposition}{Proposition}[section]
\theoremstyle{remark}
\newtheorem{remark}{Remark}[section]
\newcommand{\proxax}{\texttt{proxax}}
\newcommand{\CC}{C\nolinebreak[4]\hspace{-.05em}\raisebox{.35ex}{\scalebox{0.68}{\textbf{++}}}}
\newcommand{\R}{\mathbb{R}}
\newcommand{\norm}[1]{\left\|#1\right\|}
\newcommand{\ip}[2]{\left\langle #1, #2 \right\rangle}
\DeclareMathOperator{\prox}{prox}
\DeclareMathOperator{\Tr}{tr}
\DeclareMathOperator{\dom}{dom}
\DeclareMathOperator{\dist}{dist}
\DeclareMathOperator{\Diag}{Diag}

\title{Proxax: XLA-Compiled First-Order Optimization with Certified KKT Stationarity in JAX}
\author{Weiwei Kong\thanks{Google LLC. Email: \texttt{wwkong92@gmail.com}. Repository: \url{https://github.com/wwkong/proxax}; documentation: \url{https://proxax.readthedocs.io/}.}}
\date{\today{}}

\begin{document}
\clubpenalty=4000
\widowpenalty=4000
\maketitle

\begin{abstract}
We present \proxax{}, an open-source Python library built on JAX for structured nonconvex composite, conic-constrained, spectral, multi-block, and min--max optimization with \emph{a~posteriori} Karush--Kuhn--Tucker (KKT) stationarity and feasibility guarantees. Whereas existing software largely splits between host-bound solvers that break compiler fusion and deep-learning optimizers that lack KKT certificates, \proxax{} lowers a three-layer hierarchy of accelerated proximal, augmented Lagrangian, spectral, splitting, and semismooth-Newton solvers into fixed-shape Accelerated Linear Algebra (XLA) computation graphs. The library pairs these solvers with Ruiz equilibration, matrix-free and sparse linear operators, early-exit CPU and vectorized GPU batching, and damped KKT implicit differentiation for bilevel optimization. In single-host compilation ablations, whole-program XLA compilation accelerates \proxax{} solves by nearly three to five orders of magnitude over eager Python, and compiled \proxax{} (\texttt{PANOC}) runs $1.70\text{--}3.04\times$ faster than compiled matrix-free \texttt{JAXopt} (accelerated proximal gradient) on fast Fourier transform deconvolution. Across 304 benchmark configurations spanning literature replications, external CPU and GPU suites, Maros--M\'esz\'aros quadratic programs, differentiable layers, and closed-loop model predictive control rollouts, compiled \proxax{} runs up to three orders of magnitude faster than explicit-matrix conic solvers on fast Fourier transform deconvolution and substantially faster than host-bound baselines on structured repeated-solve and differentiable workloads.
\end{abstract}

\par\medskip\noindent\textbf{Keywords:} first-order optimization, composite optimization, augmented Lagrangian methods, JAX, implicit differentiation, mathematical programming software

\medskip\noindent\textbf{Mathematics Subject Classification (2020):} 90C25 $\cdot$ 90C26 $\cdot$ 90C30 $\cdot$ 90-04 $\cdot$ 65K05

\section{Introduction}
\label{sec:intro}

Recent developments in composite optimization theory have produced nonasymptotic complexity bounds for general nonconvex composite, conic, spectral, min--max, and multi-block programs, yet most implementations remain isolated research scripts with custom data formats and ad hoc stopping criteria. Moreover, published studies seldom pair replications of methods with external baselines under consistent tolerances. 

On the other hand, practical solvers such as \texttt{Clarabel}, \texttt{SCS}, and \texttt{alpaqa} (and modeling front-ends such as \texttt{CVXPY}) have 
robust termination criteria and are well-optimized for their specific problem instances, but (i) do not support the full spectrum of composite problems in the literature; and (ii) invoke external C/\CC{} or Rust subroutines across a foreign function interface (FFI) from Python, Julia, or R front-ends, which breaks whole-program compiler fusion across outer loops and prevents native in-graph JAX automatic differentiation (even when host-bound implicit-differentiation wrappers exist).

To address the above issues, we introduce \proxax{}, an open-source composite optimization Python library built on JAX and Optax with (i) provable stationarity and feasibility guarantees,  (ii) competitive practical performance, and (iii) a relatively simple oracle-based user interface. 
In particular, \proxax{} supports a significantly wider range of composite optimization problems compared to individual specialized solvers and supports
lowering its implemented algorithms into Accelerated Linear Algebra (XLA) computation graphs, which typically produces nearly three to five orders of magnitude improvement in runtime efficiency compared to eager Python execution. 
On structured problems such as matrix-free FFT deconvolution, where explicit-matrix solvers must materialize dense operators, \proxax{} can run up to three orders of magnitude faster than standard conic solvers.

In addition to these efficiency gains and a user-friendly interface, \proxax{} also provides the following useful features: (i) problem preconditioning subroutines; (ii) interfaces for linear matrix-free transforms and sparse matrix operations; 
(iii) support for implicit differentiation in bilevel optimization problems, and batched execution of subproblems in vectorized or multi-threaded CPU/GPU code; and 
(iv) a comprehensive benchmark suite spanning 304 problem configurations in Section~\ref{sec:benchmarks} (224 core configurations plus an 80-QP extended Maros--M\'esz\'aros audit, alongside 9 compilation-ablation configurations in Section~\ref{sec:xla}) across existing publications, popular practical benchmarks, internal solver comparisons, and structured tasks that delineate where \proxax{} excels relative to external solvers.

\subsection{Literature Review}
\label{subsec:lit_review}

The solvers in \proxax{} build on recent first-order complexity theory for composite, constrained, spectral, saddle-point, and multi-block optimization. For unconstrained nonconvex composite minimization, accelerated gradient and proximal-point frameworks establish stationary-point complexity bounds with known curvature~\cite{ghadimi2016accelerated,kong2019qp,kong2020efficient,liang2022fista} as well as adaptive or parameter-free schemes requiring no prior smoothness or weak-convexity constants~\cite{lin2014adaptive,liang2021average,liang2022fista,kong2024spectrahedron,ghadimi2019generalized,beck2017first,stella2017simple,themelis2018forward,pas2022alpaqa}. For set- and cone-constrained problems, inexact augmented Lagrangian methods with dampened dual anchors, smoothed alternating updates, or quadratic penalty stages achieve $\tilde{\mathcal{O}}(\varepsilon^{-3})$ as well as refined $\tilde{\mathcal{O}}(\varepsilon^{-2.5})$ and $\mathcal{O}(\varepsilon^{-2})$ KKT complexity bounds without dual-smoothing or full-rank assumptions~\cite{kong2019qp,kong2023alm,kong2023nonlinear,zhang2020proximal,kong2024spectrahedron}.

For matrix spectral optimization, curvature-redistribution conditional gradient methods avoid quadratic or cubic semidefinite liftings by freezing singular bases at outer iterates~\cite{kong2022spectral}. For saddle-point and coupled multi-block optimization, primal--dual splitting~\cite{nemirovski2004prox,chambolle2011first,kong2021minmax} and proximal ADMM~\cite{boyd2011distributed,kong2024dpadmm,maia2026dqp} handle weakly nonconvex--concave games, rank-deficient couplings, and distributed updates.

Complementary open-source software addresses adjacent parts of the optimization workflow. Convex conic solvers and canonicalizers such as \texttt{Clarabel}~\cite{goulart2024clarabel}, \texttt{SCS}~\cite{odonoghue2016scs,odonoghue2021scs}, \texttt{CVXPY}~\cite{diamond2016cvxpy}, and \texttt{cvxpylayers}~\cite{agrawal2019differentiable} reliably solve convex quadratic and conic programs to tight tolerances. However, interior-point methods cannot treat primal nonconvexity directly, lift convex spectral penalties into larger semidefinite cones without supporting nonconvex regularizers natively, and rely on Python host canonicalization during differentiable or rollout loops.

Within JAX~\cite{jax2018github}, which represents structured solver states as nested array containers (\emph{PyTrees}), \texttt{Optax}~\cite{optax2020github} supplies PyTree utilities and composable unconstrained optimizers without KKT stopping certificates; \proxax{} depends on \texttt{Optax} at runtime and provides wrappers compatible with \texttt{Optax} optimizer chains. Meanwhile, \texttt{MPAX}~\cite{lu2024mpax} compiles GPU-resident restarted primal--dual hybrid gradient (PDHG) solvers---restarted average PDHG (\texttt{raPDHG}) and restarted Halpern PDHG (\texttt{r2HPDHG})---for linear and convex quadratic programs. Closer to \proxax{}, \texttt{JAXopt}~\cite{blondel2022efficient} introduced XLA-compiled proximal and differentiable optimization layers over structured array containers with implicit KKT differentiation, though it omits certified nonconvex/conic ALM hierarchies, Ruiz equilibration, and spectral or min--max solvers. Related JAX packages such as \texttt{optimistix}~\cite{rader2024optimistix}, \texttt{lineax}~\cite{rader2023lineax}, and \texttt{qpax}~\cite{arrizabalaga2026qpax} focus on nonlinear root-finding/least-squares, linear systems, and convex interior-point QP layers, respectively.

Embedded and host-bound packages target specialized solver families outside end-to-end XLA graphs. In \CC{}/C, \texttt{OSQP}~\cite{stellato2020osqp} implements ADMM with cached sparse $LDL^\top$ factorizations for convex QPs, \texttt{ProxQP} and \texttt{PIQP}~\cite{bambade2025proxqp,schwan2023piqp} target single-thread CPU convex QPs, \texttt{qpalm}~\cite{hermans2022qpalm} solves nonconvex QPs via proximal augmented Lagrangian steps with sparse semismooth-Newton updates, and \texttt{alpaqa}~\cite{pas2022alpaqa}, commonly paired with \texttt{CasADi}~\cite{andersson2019casadi} for compiled C/\CC{} optimal-control oracles, provides \texttt{PANOC} and augmented Lagrangian solvers. Similarly, \texttt{IPOPT}~\cite{wachter2006implementation} handles smooth nonlinear programs without discontinuous proximal operators, Julia's \texttt{JuMP}~\cite{lubin2023jump}, \texttt{DiffOpt.jl}~\cite{besancon2024flexible}, and proximal-splitting packages model, solve, and differentiate host-based programs, and GPU conic/LP packages such as \texttt{cuPDLP.jl}~\cite{lu2023cupdlp} (alongside GPU-accelerated \texttt{OSQP}/\texttt{SCS} backends) target specialized convex problem classes. Unlike JAX-native libraries, these host-bound packages cannot fuse general composite or nonconvex solver loops into compiled sequential rollouts, vectorize batches directly onto GPUs, or differentiate through optimization steps end-to-end inside JAX automatic-differentiation pipelines. To assess \proxax{} across both ecosystems, Section~\ref{sec:benchmarks} evaluates it directly against JAX-native baselines (\texttt{JAXopt}, \texttt{MPAX}, and \texttt{Optax}) as well as host-bound solvers (\texttt{Clarabel}, \texttt{SCS}, \texttt{OSQP}, \texttt{qpalm}, \texttt{alpaqa}, and \texttt{cvxpylayers}).

\subsection{Organization}
\label{sec:org}

Subsection~\ref{subsec:notation} fixes notation and definitions, and Section~\ref{sec:background} presents the problem classes and subdifferential certification. Section~\ref{sec:architecture} details \proxax{}'s component architecture, three-layer solver hierarchy, and preconditioning, batching, and implicit-differentiation interfaces. Section~\ref{sec:xla} examines XLA compilation, JIT ablation benchmarks, and compilation limits. Section~\ref{sec:benchmarks} reports numerical experiments on literature replications, external CPU and GPU baselines, sparse/matrix-free regimes, and differentiable layers, and Section~\ref{sec:conclusion} concludes. Appendices~\ref{app:tech_notes}--\ref{app:tables} cover technical implementation details, practitioner guidelines, and the solver catalog; experimental protocols, residual audits, and canonical benchmark formulations; and Dolan--Mor\'e performance profiles and per-instance benchmark tables.

\subsection{Notation and Basic Definitions}
\label{subsec:notation}

Let $\R$ denote the set of real numbers, $\R_+ := [0, \infty)$, $\R_{++} := (0, \infty)$, and $\R^{m \times n}$ the space of $m \times n$ real matrices equipped with the Frobenius inner product $\ip{A}{B}_F := \Tr(A^\top B)$ and induced norm $\norm{A}_F := \sqrt{\ip{A}{A}_F}$.

Throughout, $\mathcal{X}$ and $\mathcal{Y}$ denote finite-dimensional real Euclidean spaces, represented in software as nested containers of numerical arrays (JAX PyTrees), equipped with inner product $\ip{\cdot}{\cdot}$ and Euclidean norm $\norm{\cdot}_2$. Unless noted otherwise, $\norm{\cdot}$ denotes the default Euclidean $\ell_2$ primal and dual residual norm used by \proxax{}'s stopping checks and post-hoc audits, with $\norm{\cdot}_\infty$ configurable where desired. For a linear operator $\mathcal{A} : \mathcal{X} \to \mathcal{Y}$, the operator $\mathcal{A}^* : \mathcal{Y} \to \mathcal{X}$ denotes its adjoint.

A function $h : \mathcal{X} \to \R \cup \{+\infty\}$ is \emph{proper} if its effective domain $\operatorname{dom} h := \{x \in \mathcal{X} : h(x) < +\infty\}$ is nonempty, \emph{closed} if it is lower semicontinuous, and \emph{prox-bounded} with threshold $\lambda_h \in (0, +\infty]$ if $h + \frac{1}{2\lambda}\norm{\cdot}_2^2$ is bounded below for some $\lambda > 0$, where $\lambda_h$ is the supremum of all such $\lambda$ (in particular, $\lambda_h = +\infty$ whenever $h$ is bounded below, covering convex, indicator, and $\ell_0$ functions). At $x \in \operatorname{dom} h$, $\partial h(x)$ denotes the classical convex subdifferential when $h$ is convex and the limiting Mordukhovich subdifferential~\cite{rockafellar1998variational} when $h$ is nonconvex; for a proper convex function $\phi$ and $\eta \ge 0$, $\partial_\eta \phi(x) := \{v \in \mathcal{X} : \phi(y) \ge \phi(x) + \ip{v}{y - x} - \eta \;\forall y \in \mathcal{X}\}$ denotes its $\eta$-subdifferential. For prox-bounded $h$ and $0 < \gamma < \lambda_h$, $\prox_{\gamma h}(z) \in \operatorname{argmin}_{x \in \mathcal{X}} \{ h(x) + \norm{x - z}_2^2/(2\gamma) \}$ denotes a single-valued selection from the proximal operator; this selection is unique when $h$ is convex~\cite{rockafellar1998variational}.

A continuously differentiable function $f : \mathcal{X} \to \R$ has an $(m, M)$-\emph{curvature pair} with $m \ge 0$ and $M > 0$ if
\[
  -\frac{m}{2}\norm{x - y}_2^2 \le f(x) - f(y) - \ip{\nabla f(y)}{x - y} \le \frac{M}{2}\norm{x - y}_2^2 \qquad \forall x, y \in \mathcal{X}.
\]
Thus $f$ is $m$-weakly convex with upper curvature $M$, and $\nabla f$ is $\max(m, M)$-Lipschitz, reducing to $M$-smooth when $m \le M$.

For a closed convex set $\mathcal{C} \subseteq \mathcal{Y}$, the Euclidean projection $\Pi_{\mathcal{C}}(y)$, point-to-set distance $\dist(y, \mathcal{C})$, and normal cone $N_{\mathcal{C}}(y)$ are given by
\begin{align*}
  \Pi_{\mathcal{C}}(y) &:= \operatorname{argmin}_{z \in \mathcal{C}} \norm{z - y}_2, \qquad
  \dist(y, \mathcal{C}) := \norm{y - \Pi_{\mathcal{C}}(y)}_2, \\
  N_{\mathcal{C}}(y) &:= \begin{cases}
    \{s \in \mathcal{Y} : \ip{s}{z - y} \le 0 \;\forall z \in \mathcal{C}\}, & y \in \mathcal{C}, \\
    \emptyset, & y \notin \mathcal{C}.
  \end{cases}
\end{align*}

For a matrix $X \in \R^{m \times n}$ with $r := \min(m, n)$, $\sigma(X) \in \R^{r}_+$ denotes its vector of singular values arranged in nonincreasing order, $\norm{X}_* := \sum_{i=1}^r \sigma_i(X)$ denotes its nuclear norm, and $\Diag(s)$ denotes the diagonal matrix with diagonal $s \in \R^{r}$, which is square in $\R^{r\times r}$ when paired with thin-SVD factors $U \in \R^{m\times r}$ and $Q \in \R^{n\times r}$. Further, $\mathbb{S}^n$, $\mathbb{S}_+^n$, and $\mathbb{S}_{++}^n$ denote $n \times n$ symmetric, positive semidefinite, and positive definite matrices. As is standard, $\mathcal{O}(\cdot)$ denotes asymptotic big-O order, and $\tilde{\mathcal{O}}(\cdot)$ hides polylogarithmic factors in tolerances and problem constants.

\section{Background}
\label{sec:background}

This section presents the optimization problem classes and stationarity certification framework underlying \proxax{}. It contains two subsections. Subsection~\ref{subsec:problem_classes} presents the four supported problem classes and their approximate solution certificates, while Subsection~\ref{sec:certification} presents the proximal-refinement mechanism used to certify subdifferential residuals.

Throughout this section, let $j\in\{1,\ldots,B\}$ and $m,n\ge 1$. We make the following assumptions:
\begin{itemize}
    \item[(A1)] $\mathcal{X}$, $\mathcal{X}_j$, and $\mathcal{Y}$ are finite-dimensional real Euclidean spaces, and $\mathcal{C} \subseteq \mathcal{Y}$ is a closed convex set or cone;
    \item[(A2)] $h, h_x : \mathcal{X}\to \R\cup\{+\infty\}$, $h_j:\mathcal{X}_j\to\R\cup\{+\infty\}$, $h^{\mathcal{V}}:\R^{\min(m,n)}\to\R\cup\{+\infty\}$, and convex $h_y:\mathcal{Y}\to\R\cup\{+\infty\}$ are proper, closed, prox-bounded, proximable functions (with $h^{\mathcal{V}}$ additionally convex when applying spectral refinement in Subsection~\ref{sec:certification});
    \item[(A3)] $f:\mathcal{X}\to\R$, $f_1:\R^{m\times n}\to\R$, $f_2^{\mathcal{V}}:\R^{\min(m,n)}\to\R$, and $f_j:\mathcal{X}_j\to\R$ are (possibly nonconvex) continuously differentiable functions with locally Lipschitz continuous gradients;
    \item[(A4)] $f_2^{\mathcal{V}}$ and $h^{\mathcal{V}}$ are each permutation-symmetric and sign-invariant on $\R^{\min(m,n)}$;
    \item[(A5)] $\mathcal{A}:\mathcal{X}\to\mathcal{Y}$ and $\mathcal{A}_j:\mathcal{X}_j\to\mathcal{Y}$ are (possibly rank-deficient) linear operators, and $b \in \mathcal{Y}$;
    \item[(A6)] $\Phi:\mathcal{X}\times\mathcal{Y}\to \R$ is continuously differentiable with locally Lipschitz continuous gradients, and $-\Phi(x,\cdot)$ is convex for every $x\in\mathcal{X}$; and
    \item[(A7)] $\varepsilon_{\mathrm{opt}}, \varepsilon_{\mathrm{feas}} > 0$ is a stationarity--feasibility tolerance pair.
\end{itemize}

To avoid notation collisions with the primal maximization variable $y$ and its candidate $\hat{y}$ in \texttt{MinMaxProblem}, we denote all set, cone, and equality/coupling dual multipliers by $p$, with candidates $\hat{p}$ and augmented Lagrangian dual anchors $\bar{p}$.

\subsection{Supported Problem Classes}
\label{subsec:problem_classes}

We now define the precise problem classes and their notions of an approximate Karush--Kuhn--Tucker (KKT) or inexact solution point. 

\begin{itemize}
    \item
(\texttt{CompositeProblem}) A set- or cone-constrained composite problem is of the form
\begin{equation}
\label{eq:composite}
  \min_{x \in \mathcal{X}} \; f(x) + h(x) \quad\text{s.t.}\quad \mathcal{A}(x) \in \mathcal{C},
\end{equation}
where a candidate tuple $(\hat{x}, \hat{p}, \hat{v})\in \dom h \times \mathcal{Y} \times \mathcal{X}$ together with an auxiliary point $w \in \mathcal{C}$ certifies approximate stationarity, complementarity, and feasibility when
\begin{equation}
\label{eq:kkt_cert}
  \hat{v} \in \nabla f(\hat{x}) + \partial h(\hat{x}) + \mathcal{A}^*(\hat{p}), \quad
  \hat{p} \in N_{\mathcal{C}}(w), \quad
  \norm{\hat{v}} \le \varepsilon_{\mathrm{opt}}, \quad
  \norm{\mathcal{A}(\hat{x}) - w} \le \varepsilon_{\mathrm{feas}},
\end{equation}
which, in particular, implies $\dist(\mathcal{A}(\hat{x}), \mathcal{C}) \le \norm{\mathcal{A}(\hat{x}) - w} \le \varepsilon_{\mathrm{feas}}$.

\item (\texttt{SpectralProblem}) A spectral composite problem is of the form
\begin{equation}
\label{eq:spectral}
  \min_{X \in \R^{m \times n}} \; f_1(X) + \big(f_2^{\mathcal{V}} + h^{\mathcal{V}}\big)(\sigma(X)),
\end{equation}
where a candidate tuple $(\hat{Z}, \hat{V})\in \dom (h^{\mathcal{V}} \circ \sigma) \times \R^{m\times n}$ certifies approximate stationarity when
\begin{equation}
\label{eq:cert_spectral}
  \hat{V} \in \nabla f_1(\hat{Z}) + \partial\!\left[\big(f_2^{\mathcal{V}} + h^{\mathcal{V}}\big) \circ \sigma\right](\hat{Z}), \qquad \norm{\hat{V}} \le \varepsilon_{\mathrm{opt}}.
\end{equation}

\item(\texttt{MinMaxProblem}) A composite min--max problem is of the form
\begin{equation}
\label{eq:minmax}
  \min_{x \in \mathcal{X}} \max_{y \in \mathcal{Y}} \; \Phi(x, y) + h_x(x) - h_y(y),
\end{equation}
where a candidate tuple $(\hat{x}, \hat{y}, \hat{v}_x, \hat{v}_y) \in \dom h_x \times \dom h_y \times \mathcal{X} \times \mathcal{Y}$ certifies approximate min--max stationarity when
\begin{align}
\label{eq:cert_minmax}
  \hat{v}_x & \in \nabla_x \Phi(\hat{x}, \hat{y}) + \partial h_x(\hat{x}), \quad
  \hat{v}_y \in -\nabla_y \Phi(\hat{x}, \hat{y}) + \partial h_y(\hat{y}),
\quad \norm{(\hat{v}_x, \hat{v}_y)} \le \varepsilon_{\mathrm{opt}}.
\end{align}
\item (\texttt{BlockProblem})
A block composite problem is of the form
\begin{equation}
\label{eq:block}
  \min_{x_1, \dots, x_B} \; \sum_{j=1}^B \big[f_j(x_j) + h_j(x_j)\big] \quad\text{s.t.}\quad \sum_{j=1}^B \mathcal{A}_j(x_j) = b,
\end{equation}
where a tuple $(\hat{x}_1,\dots,\hat{x}_B, \hat{v}_1,\dots,\hat{v}_B, \hat{p})\in\dom h \times \mathcal{X}\times \mathcal{Y}$, for $h(x)=\sum_{j=1}^B h_j(x_j)$ and $\mathcal{X}=\mathcal{X}_1\times\cdots\times\mathcal{X}_B$, certifies approximate stationarity and feasibility when
\begin{equation}
\label{eq:cert_block}
\begin{aligned}
  &\hat{v}_j \in \nabla f_j(\hat{x}_j) + \partial h_j(\hat{x}_j) + \mathcal{A}_j^*(\hat{p}) \;\;\forall j \in \{1,\dots,B\}, \\
  &\norm{(\hat{v}_1,\dots,\hat{v}_B)} \le \varepsilon_{\mathrm{opt}}, \qquad
  \norm{\sum_{j=1}^B \mathcal{A}_j(\hat{x}_j) - b} \le \varepsilon_{\mathrm{feas}}.
\end{aligned}
\end{equation}
\end{itemize}

We now make four remarks. First, when $\varepsilon_{\mathrm{feas}}=\varepsilon_{\mathrm{opt}}=0$, the above inclusions and norm inequalities for an approximate solution become the first-order KKT conditions for their respective problems. Second, in~\eqref{eq:kkt_cert}, since $\hat{p} \in N_{\mathcal{C}}(w) \iff w = \Pi_{\mathcal{C}}(w + \hat{p})$ and $\Pi_{\mathcal{C}}$ is nonexpansive, the triangle inequality implies the natural primal--dual projection residual bound
\[
  \norm{\mathcal{A}(\hat{x}) - \Pi_{\mathcal{C}}(\mathcal{A}(\hat{x}) + \hat{p})}_2
  \le \norm{\mathcal{A}(\hat{x}) - w}_2 + \norm{\Pi_{\mathcal{C}}(w + \hat{p}) - \Pi_{\mathcal{C}}(\mathcal{A}(\hat{x}) + \hat{p})}_2
  \le 2\norm{\mathcal{A}(\hat{x}) - w}_2 \le 2\varepsilon_{\mathrm{feas}},
\]
whereas the direct inner-product complementarity gap $|\ip{\hat{p}}{\mathcal{A}(\hat{x}) - w}| \le \norm{\hat{p}}_2 \varepsilon_{\mathrm{feas}}$ (equaling $|\ip{\hat{p}}{\mathcal{A}(\hat{x})}|$ when $\mathcal{C}$ is a closed convex cone, or $|\ip{\hat{p}}{\mathcal{A}(\hat{x})} - \delta_{\mathcal{C}}^*(\hat{p})|$ for general closed convex sets with support function $\delta_{\mathcal{C}}^*$) scales with $\norm{\hat{p}}_2$. Third, convergence of the stationarity and feasibility residuals to zero is algorithm-specific, rather than a guarantee that \proxax{}'s certification framework intrinsically provides. Fourth, the stationarity residuals $\hat{v}$, $\hat{V}$, $\hat{v}_x$, $\hat{v}_y$, and $\hat{v}_j$ for $j\in \{1,\ldots, B\}$ always satisfy a set inclusion of a subdifferential of some proper closed prox-bounded function, e.g., $\partial h(\hat{x})$, shifted by some computable quantity, e.g., $\nabla f(\hat{x})$. 

In view of the fourth remark, the main difficulty of finding certificates is that the subdifferential component in the stationarity inclusion may contain an infinite number of arbitrarily large elements. 
To overcome this issue, \proxax{} provides refinement subroutines\footnote{Using the top-level alias \texttt{px} (imported via \texttt{from proxax import px} in Listing~\ref{lst:e2e_usage}), public helpers \texttt{px.\allowbreak certificates.\allowbreak refine} and \texttt{px.\allowbreak certificates.\allowbreak refine\_\allowbreak minmax}, plus spectral helper \texttt{proxax.\allowbreak oracle.\allowbreak spectral.\allowbreak refine\_\allowbreak icg}.} that obtain the stationarity inclusions above from a given anchor point. The next subsection gives the details of these refinement procedures and a sketch of how each of them is implemented.

\subsection{Subdifferential Certification}
\label{sec:certification}

We now discuss the refinement procedures used to certify the stationarity subdifferential inclusions of the previous subsection. 

The procedures can be broken into two types. The first type considers a prox-linear step from an anchor point through the following result.

\begin{proposition}[Prox-linear refinement]
\label{prop:refine}
Let $\phi:\mathcal{X}\to\R$ be continuously differentiable and $\psi:\mathcal{X}\to\R\cup\{+\infty\}$ be proper, closed, prox-bounded, and proximable. Given a base point $y \in \mathcal{X}$ and step curvature $L > 0$ satisfying $1/L < \lambda_\psi$ (strictly below the prox-boundedness threshold of $\psi$), define
\begin{equation}
\label{eq:refine}
  \hat{x} := \prox_{\psi / L}\!\left[y - \frac{1}{L}\nabla \phi(y)\right], \qquad
  \hat{u} := \nabla \phi(\hat{x}) - \nabla \phi(y) + L(y - \hat{x}).
\end{equation}
Then, the refinement residual $\hat{u}\in\mathcal{X}$ satisfies $\hat{u} \in \nabla \phi(\hat{x}) + \partial \psi(\hat{x})$. 
\end{proposition}
\begin{proof}
By the definition of the proximal operator, Fermat's rule, and the smooth-sum rule for limiting subdifferentials~\cite[Theorem~10.1 and Exercise~8.8]{rockafellar1998variational}, the optimality condition at $\hat{x}$ reads
\[
0 \in \partial \psi(\hat{x}) / L + \hat{x} - y + \nabla \phi(y) / L = [\partial \psi(\hat{x}) + \nabla \phi(\hat{x})] / L - \hat{u} / L. \qedhere
\]
\end{proof}

This type is used in the proximal algorithms of three problem classes, namely, \texttt{CompositeProblem}, \texttt{SpectralProblem}, and \texttt{MinMaxProblem}. For completeness, we present how the above proposition is used for each class.

\begin{itemize}

\item (\texttt{CompositeProblem}) Given base point $y\in\dom h$, dual anchor $\bar{p} \in \mathcal{Y}$, penalty parameter $c > 0$, and step curvature $L > 0$ satisfying $1/L < \lambda_h$, \proxax{} defines the Moreau-envelope augmented Lagrangian 
\begin{equation}
\label{eq:moreau_alm}
  \mathcal{L}_c(x; \bar{p}) := f(x) + \frac{c}{2}\norm{\mathcal{A}(x) + \frac{\bar{p}}{c} - \Pi_{\mathcal{C}}\!\left(\mathcal{A}(x) + \frac{\bar{p}}{c}\right)}_2^2 - \frac{1}{2c}\norm{\bar{p}}_2^2,
\end{equation}
and applies~\eqref{eq:refine} directly to $\phi= \mathcal{L}_c(\cdot; \bar{p})$ and $\psi= h$ to obtain a residual $\hat{v} := \hat{u}$ at a refined point $\hat{x}$. The library then computes
\begin{equation}
  \label{eq:alm_iterates}
  w := \Pi_{\mathcal{C}}\!\left(\mathcal{A}(\hat{x}) + \frac{\bar{p}}{c}\right) \in \mathcal{C}, \qquad
  \hat{p} := c\!\left(\mathcal{A}(\hat{x}) + \frac{\bar{p}}{c} - w\right) \in N_{\mathcal{C}}(w),
\end{equation}
to obtain the inclusions in~\eqref{eq:kkt_cert}. In dampened augmented Lagrangian schemes, the dual anchor $\bar{p}$ in~\eqref{eq:moreau_alm}--\eqref{eq:alm_iterates} is damped between stages via $\bar{p}_{s+1} = (1-\theta_{\mathrm{d}})\hat{p}$ with dampening factor $\theta_{\mathrm{d}} \in [0, 1]$ (Algorithm~\ref{alg:xla_three_layer}, where $\theta_{\mathrm{d}} = 1$ recovers pure quadratic penalty methods with $\bar{p}_s \equiv 0$), leaving~\eqref{eq:moreau_alm}--\eqref{eq:alm_iterates} unchanged; see~\cite{kong2023alm} for details.

\item (\texttt{SpectralProblem}) Assume $h^{\mathcal{V}}$ is convex and that redistribution shift $\xi \ge 0$ and $\lambda > 0$ are chosen so that $\lambda\tilde{f}_2 + \frac{1}{2}\norm{\cdot}_2^2$ is convex for $\tilde{f}_2(s) := f_2^{\mathcal{V}}(s) + \frac{\xi}{2}\norm{s}_2^2$. Given anchor $Z_0 \in \R^{m\times n}$, upper curvature estimate $M_2^+ \ge M_2 + \xi$ for $\tilde{f}_2$, and tolerance $\eta \ge 0$, \proxax{} first computes a thin singular value decomposition (SVD) 
\[
U\Diag(x_0^{\mathrm{vec}})Q^\top = Z_0 - \lambda(\nabla f_1(Z_0) - \xi Z_0)
\]
with $x_0^{\mathrm{vec}} \in \R_+^{\min(m,n)}$, and obtains $(z_{\mathrm{vec}}, v_{\mathrm{vec}})\in\dom h^{\mathcal{V}}\times\R^{\min(m,n)}$ (via an inner 1D accelerated composite gradient solver~\cite{kong2022spectral}) satisfying
\[
v_{\mathrm{vec}} \in \partial_\eta\!\left(\lambda[\tilde{f}_2 + h^{\mathcal{V}}] + \frac{1}{2}\norm{\cdot - x_0^{\mathrm{vec}}}_2^2\right)(z_{\mathrm{vec}}).
\]
It then applies a variant of~\eqref{eq:refine} in singular-value space with stepsize $\nu := \lambda/(\lambda M_2^+ + 1)$, namely,
\begin{align*}
  z_{\mathrm{ctr}} &:= z_{\mathrm{vec}} - \frac{\nu}{\lambda}\!\left[\lambda\nabla\tilde{f}_2(z_{\mathrm{vec}}) - (v_{\mathrm{vec}} + x_0^{\mathrm{vec}} - z_{\mathrm{vec}})\right], \qquad
  \hat{z} := \prox_{\nu h^{\mathcal{V}}}(z_{\mathrm{ctr}}), \\
  \hat{Z} &:= U\Diag(\hat{z})Q^\top, \qquad
  \hat{V} := \nabla f_1(\hat{Z}) + U\Diag\!\left(\nabla\tilde{f}_2(\hat{z}) - \xi\hat{z} + \frac{z_{\mathrm{ctr}} - \hat{z}}{\nu}\right)Q^\top,
\end{align*}
to obtain the inclusion of~\eqref{eq:cert_spectral} by Assumption~(A4) and the spectral subdifferential chain rule~\cite{lewis2005nonsmooth}. Here, the proximal step guarantees $(z_{\mathrm{ctr}} - \hat{z})/\nu \in \partial h^{\mathcal{V}}(\hat{z})$ for any center, while choosing $z_{\mathrm{ctr}}$ from the inner $\eta$-subdifferential pair $(z_{\mathrm{vec}}, v_{\mathrm{vec}})$ ties the residual norm $\norm{\hat{V}}_F$ directly to the inner subproblem accuracy; by permutation symmetry and sign invariance in Assumption~(A4), the chain rule~\cite{lewis2005nonsmooth} applies even if entries of $\hat{z}$ are negative or unsorted.

\item (\texttt{MinMaxProblem}) Given primal--dual anchor $(x,y)\in\dom h_x \times \dom h_y$ and step curvatures $L_x = 1/\tau > 0$ (with $\tau < \lambda_{h_x}$) and $L_y = 1/\sigma > 0$ (with dual step size $\sigma > 0$, distinct from the singular-value map $\sigma(\cdot)$ in~\eqref{eq:spectral}), \proxax{} applies~\eqref{eq:refine} simultaneously to $(\phi_x,\psi_x) = (\Phi(\cdot,y), h_x)$ at $x$ with curvature $L_x$ and to $(\phi_y,\psi_y) = (-\Phi(x,\cdot), h_y)$ at $y$ with curvature $L_y$, obtaining refined points $(\hat{x},\hat{y})$ and block residuals $(\hat{u}_x,\hat{u}_y)$. Shifting both residuals to the joint gradient at $(\hat{x},\hat{y})$ yields
\begin{align*}
  \hat{v}_x &:= \hat{u}_x + \nabla_x\Phi(\hat{x},\hat{y}) - \nabla_x\Phi(\hat{x},y) = \nabla_x\Phi(\hat{x},\hat{y}) - \nabla_x\Phi(x,y) + \frac{x-\hat{x}}{\tau}, \\
  \hat{v}_y &:= \hat{u}_y - \nabla_y\Phi(\hat{x},\hat{y}) + \nabla_y\Phi(x,\hat{y}) = -\nabla_y\Phi(\hat{x},\hat{y}) + \nabla_y\Phi(x,y) + \frac{y-\hat{y}}{\sigma},
\end{align*}
which satisfy the inclusions in~\eqref{eq:cert_minmax}.
\end{itemize}
The second type of refinement considers the case where proximal subproblems are solved either exactly or inexactly on subblocks of a composite problem and directly applies to the \texttt{BlockProblem} class. Similarly, we present the details below for given penalty parameter $c>0$ and block prox stepsizes $\lambda_i>0$.
\begin{itemize}
\item (\texttt{BlockProblem}) Given primal anchor $x\in \dom h$, dual anchor $\bar{p}\in\mathcal{Y}$, and index sets $\mathcal{J}_i\subseteq \{1,\ldots,i\}$ containing $i$, \proxax{} applies a multi-block variant of the approach for \texttt{CompositeProblem}. Specifically, for each $i=1,\ldots,B$, \proxax{} sets $z_{> i} := (x_{i+1}, \ldots, x_B) \in \mathcal{X}_{i+1}\times\cdots\times\mathcal{X}_B$ and defines $z_{< i}\in\mathcal{X}_1\times\cdots\times\mathcal{X}_{i-1}$ blockwise by
\[
(z_{< i})_j = 
\begin{cases}
\hat{x}_j, & j\in \mathcal{J}_i,\\ x_j, & j\notin \mathcal{J}_i,
\end{cases}
\qquad j = 1, \ldots, i-1.
\]
It then defines $\phi_i(u) := [\mathcal{L}_c(\cdot;\bar{p}) + h](z_{< i}, u, z_{> i})$ with $\mathcal{L}_c$ as in~\eqref{eq:moreau_alm} for $f(x)=\sum_{j=1}^B f_j(x_j)$, $\mathcal{A}(x)=\sum_{j=1}^B \mathcal{A}_j(x_j)$, and $\mathcal{C}=\{b\}$, and computes $(\hat{x}_i, e_i)$ satisfying
\[
  e_i \in \lambda_i \partial \phi_i(\hat{x}_i) + (\hat{x}_i - x_i)
\]
for $i=1,\ldots,B$. Any exact proximal step $\hat{x}_i = \prox_{\lambda_i\phi_i}(x_i)$ (for $\lambda_i < \lambda_{\phi_i}$) satisfies this inclusion with $e_i = 0$, and conversely $e_i = 0$ implies $\hat{x}_i = \prox_{\lambda_i\phi_i}(x_i)$ whenever $\lambda_i\phi_i + \frac{1}{2}\norm{\cdot - x_i}_2^2$ is strictly convex. In practice, \proxax{} obtains $e_i$ inexactly by applying an inner parameter-free accelerated composite gradient routine (\texttt{PF.ACG}~\cite{kong2024spectrahedron}, also used as an inner solver in Section~\ref{sec:architecture}) together with~\eqref{eq:refine} to the block proximal subproblem $\min_u \lambda_i \phi_i(u) + \frac{1}{2}\norm{u - x_i}_2^2$. Then, it computes $\hat{p}\in\mathcal{Y}$ as in~\eqref{eq:alm_iterates} with $\mathcal{C}=\{b\}$ and the residuals 
\[
  \hat{v}_i = \frac{e_i + x_i - \hat{x}_i}{\lambda_i} + c\mathcal{A}_i^* \sum_{s \in \{1,\ldots,B\} \setminus \mathcal{J}_i} \mathcal{A}_s(\hat{x}_s - x_s)
\]
to obtain the inclusion in~\eqref{eq:cert_block}. Two particular instances are Gauss--Seidel-style refinement with $\mathcal{J}_i=\{1,\ldots,i\}$, e.g., in dampened proximal ADMM (\texttt{DP.ADMM}), and Jacobi-style refinement with $\mathcal{J}_i=\{i\}$, e.g., in parallel adaptive proximal ADMM (\texttt{PAdaptADMM}). Like in the \texttt{CompositeProblem} class, more general schemes apply multiplier dampening between stages (modifying the dual anchor $\bar{p}$ rather than $\mathcal{L}_c$ in~\eqref{eq:moreau_alm}) to improve convergence speed; see~\cite{kong2024dpadmm,maia2026dqp} for details.
\end{itemize}

Across \proxax{}'s solver suite, most composite solvers call \texttt{px.\allowbreak certificates.\allowbreak refine}, spectral ones (\texttt{DAICG}, \texttt{IAICG}) call \texttt{refine\_\allowbreak icg}, and saddle ones (\texttt{PDHG}, \texttt{ExtraGradient}, \texttt{ProxPointMinMax}) call \texttt{refine\_\allowbreak minmax} for certified residuals; by contrast, \texttt{SProxALM} calls \texttt{refine} at initialization and certifies iterations from its proximal step optimality, while \texttt{APD}, \texttt{QPALM} (which targets box- and linearly-constrained problems by folding box bounds into the augmented Lagrangian rather than accepting arbitrary nonsmooth proximal terms), and multi-block ADMM solvers (\texttt{ADMM}, \texttt{DP.ADMM}, \texttt{PAdaptADMM}) construct their stationarity witnesses directly from inner proximal-point, semismooth-Newton, or block-proximal optimality conditions without separate backtracking refinement. For discontinuous sparsity penalties such as $\lambda\norm{x}_0$ and $\iota_{\{\norm{x}_0 \le K\}}$, a global proximal step in Proposition~\ref{prop:refine} further enforces approximate $L$-stationarity~\cite{beck2013sparsity}; see Remark~\ref{rem:discont_sparsity} in Appendix~\ref{app:tech_notes}.

\section{Architecture and Solver Hierarchy}
\label{sec:architecture}

This section describes the software design and algorithmic hierarchy of \proxax{}. A central design constraint in JAX is that compiled numerical code assumes fixed array shapes; \proxax{} therefore separates structural problem definitions from numerical array data so that a solver compiles once per problem shape and executes repeatedly without recompilation. Subsection~\ref{subsec:arch_pipeline} explains the component architecture and dataflow, Subsection~\ref{subsec:solver_layers} introduces the three-layer nested solver hierarchy, and Subsection~\ref{subsec:sharp_bits} details stopping conventions, preconditioning, batched execution, and implicit differentiation.

\subsection{Component Architecture and Dataflow}
\label{subsec:arch_pipeline}

To motivate \proxax{}'s component layout, recall how JAX compiles Python code (discussed in greater detail in Section~\ref{sec:xla}): when a solver is just-in-time compiled, JAX traces the sequence of array operations for fixed array shapes and hands the resulting computation graph to the Accelerated Linear Algebra (XLA) compiler, which produces native CPU or GPU machine code. If any value treated as a compile-time constant changes---or if array shapes vary---JAX must retrace and recompile the solver.

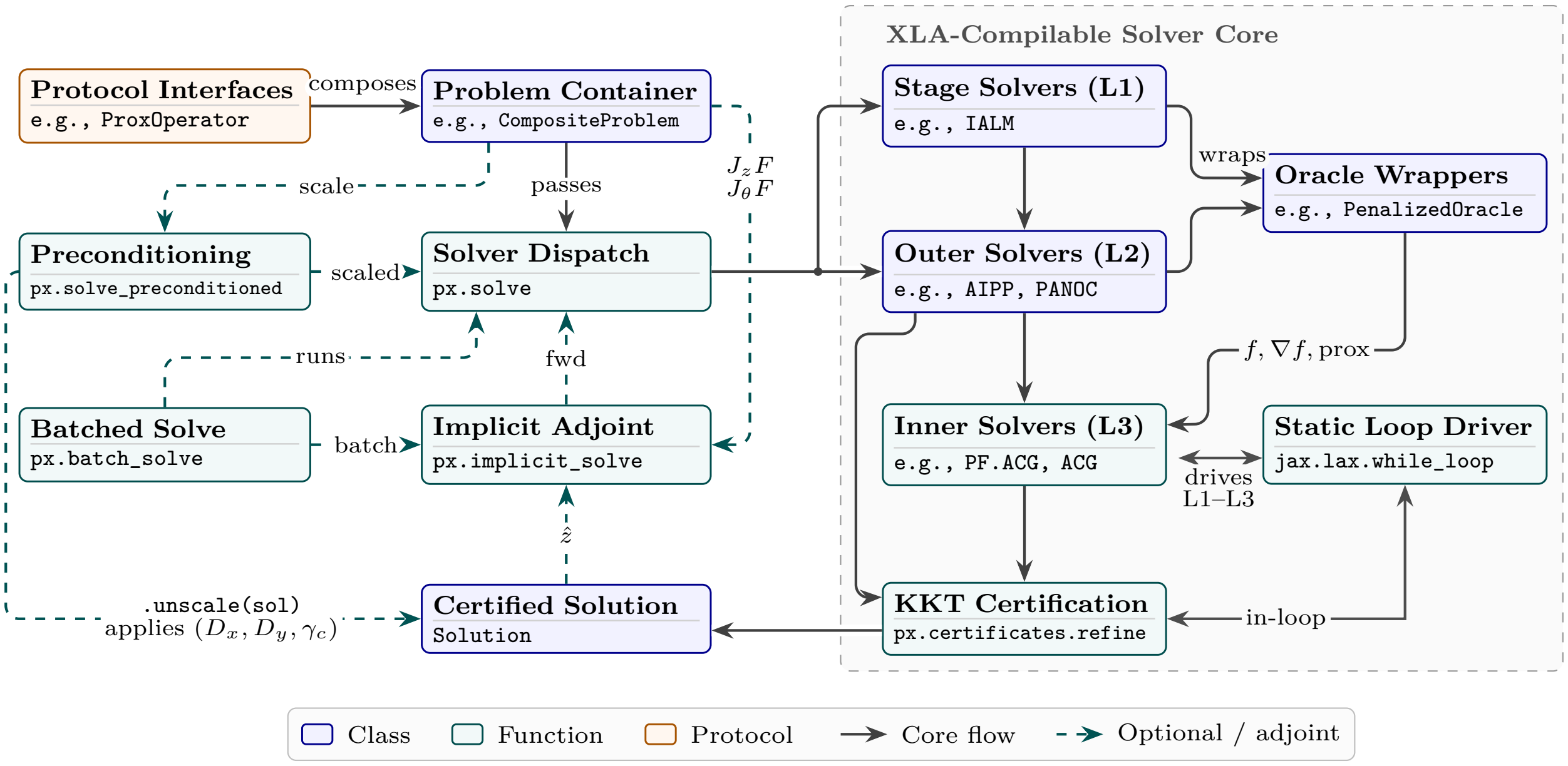
\begin{figure}[htb]
  \centering
  \begin{tikzpicture}[
      >=Stealth,
      font=\fontsize{7.8}{8.8}\selectfont,
      execute at begin node={\hyphenpenalty=10000\exhyphenpenalty=10000},
      cls/.style={draw=blue!55!black, rounded corners=2.5pt, align=left, inner sep=3.3pt, fill=blue!5, line width=0.55pt},
      fn/.style={draw=teal!60!black, rounded corners=2.5pt, align=left, inner sep=3.3pt, fill=teal!5, line width=0.55pt},
      proto/.style={draw=orange!65!black, rounded corners=2.5pt, align=left, inner sep=3.3pt, fill=orange!6, line width=0.55pt},
      arrow/.style={->, thick, draw=black!75, rounded corners=4pt},
      darrow/.style={->, thick, dashed, draw=teal!65!black, rounded corners=4pt},
      biarrow/.style={<->, thick, draw=black!70},
      elabel/.style={font=\fontsize{7.0}{8.0}\selectfont, fill=white, inner sep=1.2pt}
    ]
    \newcommand{\card}[2]{\textbf{#1}\par\vspace{1.8pt}{\color{black!18}\hrule height 0.45pt}\par\vspace{2.0pt}#2}

    \node[proto, text width=2.84cm] (prim) at (1.64, 3.50) {%
      \card{Protocol Interfaces}{{\fontsize{7.0}{8.0}\selectfont\texttt{e.g., ProxOperator}}}};

    \node[fn, text width=2.84cm] (precond) at (1.64, 1.75) {%
      \card{Preconditioning}{{\fontsize{6.2}{7.2}\selectfont\texttt{px.solve\_preconditioned}}}};

    \node[fn, text width=2.84cm] (batch) at (1.64, -0.08) {%
      \card{Batched Solve}{{\fontsize{7.0}{8.0}\selectfont\texttt{px.batch\_solve}}}};

    \node[cls, text width=2.82cm] (prob) at (5.88, 3.50) {%
      \card{Problem Container}{{\fontsize{6.4}{7.4}\selectfont\texttt{e.g., CompositeProblem}}}};

    \node[fn, text width=2.82cm] (dispatch) at (5.88, 1.75) {%
      \card{Solver Dispatch}{{\fontsize{7.0}{8.0}\selectfont\texttt{px.solve}}}};

    \node[fn, text width=2.82cm] (implicit) at (5.88, -0.08) {%
      \card{Implicit Adjoint}{{\fontsize{7.0}{8.0}\selectfont\texttt{px.implicit\_solve}}}};

    \node[cls, text width=2.82cm] (sol) at (5.88, -1.92) {%
      \card{Certified Solution}{{\fontsize{7.0}{8.0}\selectfont\texttt{Solution}}}};

    \node[cls, text width=2.76cm] (l1) at (10.72, 3.50) {%
      \card{Stage Solvers (L1)}{{\fontsize{7.0}{8.0}\selectfont\texttt{e.g., IALM}}}};

    \node[cls, text width=2.76cm] (l2) at (10.72, 1.75) {%
      \card{Outer Solvers (L2)}{{\fontsize{7.0}{8.0}\selectfont\texttt{e.g., AIPP, PANOC}}}};

    \node[fn, text width=2.76cm] (l3) at (10.72, -0.08) {%
      \card{Inner Solvers (L3)}{{\fontsize{7.0}{8.0}\selectfont\texttt{e.g., PF.ACG, ACG}}}};

    \node[fn, text width=2.76cm] (kkt) at (10.72, -1.92) {%
      \card{KKT Certification}{{\fontsize{6.5}{7.5}\selectfont\texttt{px.certificates.refine}}}};

    \node[cls, text width=2.76cm] (oracle) at (14.74, 2.58) {%
      \card{Oracle Wrappers}{{\fontsize{6.8}{7.8}\selectfont\texttt{e.g., PenalizedOracle}}}};

    \node[fn, text width=2.76cm] (loop) at (14.74, -0.08) {%
      \card{Static Loop Driver}{{\fontsize{6.9}{7.9}\selectfont\texttt{jax.lax.while\_loop}}}};

    \coordinate (l2bypass) at (8.94, 0.0);

    \node[anchor=south west, font=\fontsize{7.5}{8.5}\selectfont\bfseries, text=black!70, inner sep=1pt]
      (coretitle) at ([yshift=0.14cm]l1.north west) {XLA-Compilable Solver Core};

    \begin{scope}[on background layer]
      \node[draw=blue!30!black!45, dotted, rounded corners=2.5pt, fill=blue!2, inner sep=3.2pt,
            fit=(l1)(l2)(l3)] (layers) {};
      \node[draw=black!40, dashed, rounded corners=3pt, fill=black!2, inner sep=4.6pt,
            fit=(coretitle)(layers)(oracle)(loop)(kkt)(l2bypass)] (corebox) {};
    \end{scope}

    \draw[darrow] (sol.north) -- node[elabel, pos=0.5]{$\hat{z}$} (implicit.south);
    \draw[darrow] (implicit.north) -- node[elabel, pos=0.5]{fwd} (dispatch.south);
    \draw[darrow] (batch.east) -- node[elabel, pos=0.5]{batch} (implicit.west);
    \draw[darrow] (batch.north) -- (1.64, 0.84) -- node[elabel, pos=0.5]{runs} (4.93, 0.84) -- ([xshift=-0.95cm]dispatch.south);

    \draw[darrow] ([xshift=-0.82cm]prob.south) -- (5.06, 2.66) -- node[elabel, pos=0.50]{scale} (1.64, 2.66) -- (precond.north);
    \draw[darrow] (precond.east) -- node[elabel, pos=0.5]{scaled} (dispatch.west);
    \draw[darrow] (precond.west) -- (-0.04, 1.75) -- (-0.04, -1.92) -- node[elabel, pos=0.52, align=center]{\texttt{.unscale(sol)}\\[-1pt]applies $(D_x,D_y,\gamma_c)$} (sol.west);

    \draw[darrow] (prob.east) -- (7.82, 3.50) -- (7.82, -0.08) -- (implicit.east);
    \path (7.82, 2.74) node[elabel, align=center]{$J_z F$\\[-1pt]$J_\theta F$};

    \draw[arrow] (prim.east) -- node[elabel, above=1.8pt, pos=0.47]{composes} (prob.west);
    \draw[arrow] (prob.south) -- node[elabel, pos=0.52]{passes} (dispatch.north);
    \draw[arrow, preaction={draw=white, -, line width=3.5pt}] (dispatch.east) -- (8.54, 1.75) -- (l2.west);
    \draw[arrow] (8.54, 1.75) -- (8.54, 3.50) -- (l1.west);
    \fill[black!75] (8.54, 1.75) circle (1.3pt);

    \draw[arrow] ([xshift=10pt]l2.south west) -- ++(0,-0.22) -| (8.94, -1.70) -- ([yshift=6.5pt]kkt.west);

    \draw[arrow] (l1.east) -- (12.48, 3.50) -- (12.48, 2.74) -- node[elabel, fill=black!2, above=2.0pt, pos=0.58]{wraps} ([yshift=4.5pt]oracle.west);
    \draw[arrow] (l2.east) -- (12.48, 1.75) -- (12.48, 2.42) -- ([yshift=-4.5pt]oracle.west);
    \draw[arrow] (oracle.south) -- (14.74, 0.92) -- node[elabel, fill=black!2, pos=0.50]{$f, \nabla f, \prox$} (12.66, 0.92) -- (12.66, 0.14) -- ([yshift=6pt]l3.east);
    \draw[arrow] (l1.south) -- (l2.north);
    \draw[arrow] (l2.south) -- (l3.north);
    \draw[arrow] (l3.south) -- (kkt.north);
    \draw[biarrow] ([yshift=-4pt]layers.east |- loop.west) -- node[elabel, fill=black!2, below=1.5pt, pos=0.48, align=center]{drives\\[-1.5pt]L1--L3} ([yshift=-4pt]loop.west);
    \draw[biarrow] (loop.south) -- (14.74, -1.92) -- node[elabel, fill=black!2, pos=0.5]{in-loop} (kkt.east);

    \draw[arrow, preaction={draw=white, -, line width=3.5pt}] ([yshift=-3.5pt]kkt.west) -- ([yshift=-3.5pt]sol.east);

    \node[cls, minimum width=3.2mm, minimum height=2.1mm, rounded corners=1.2pt, inner sep=0pt]
      (sw_cls) at (3.25, -3.14) {};
    \node[font=\fontsize{7.3}{8.3}\selectfont, anchor=west, inner sep=0pt]
      (lbl_cls) at ([xshift=4pt]sw_cls.east) {Class};
    \node[fn, minimum width=3.2mm, minimum height=2.1mm, rounded corners=1.2pt, inner sep=0pt, anchor=west]
      (sw_fn) at ([xshift=12pt]lbl_cls.east) {};
    \node[font=\fontsize{7.3}{8.3}\selectfont, anchor=west, inner sep=0pt]
      (lbl_fn) at ([xshift=4pt]sw_fn.east) {Function};
    \node[proto, minimum width=3.2mm, minimum height=2.1mm, rounded corners=1.2pt, inner sep=0pt, anchor=west]
      (sw_proto) at ([xshift=12pt]lbl_fn.east) {};
    \node[font=\fontsize{7.3}{8.3}\selectfont, anchor=west, inner sep=0pt]
      (lbl_proto) at ([xshift=4pt]sw_proto.east) {Protocol};
    \coordinate (ea_l) at ([xshift=14pt]lbl_proto.east);
    \coordinate (ea_r) at ([xshift=28pt]lbl_proto.east);
    \draw[arrow] (ea_l) -- (ea_r);
    \node[font=\fontsize{7.3}{8.3}\selectfont, anchor=west, inner sep=0pt]
      (lbl_core) at ([xshift=4pt]ea_r) {Core flow};
    \coordinate (da_l) at ([xshift=12pt]lbl_core.east);
    \coordinate (da_r) at ([xshift=26pt]lbl_core.east);
    \draw[darrow] (da_l) -- (da_r);
    \node[font=\fontsize{7.3}{8.3}\selectfont, anchor=west, inner sep=0pt]
      (lbl_wrap) at ([xshift=4pt]da_r) {Optional / adjoint};
    \begin{scope}[on background layer]
      \node[draw=black!25, rounded corners=2.5pt, fill=black!1.5, inner sep=4.0pt,
            fit=(sw_cls)(lbl_cls)(sw_fn)(lbl_fn)(sw_proto)(lbl_proto)(ea_l)(lbl_core)(da_l)(lbl_wrap)] (legend) {};
    \end{scope}
  \end{tikzpicture}
  \caption{Software component architecture and PyTree dataflow in \proxax{}. Colors distinguish Python classes (blue), functions (teal), and interfaces/protocols (amber); \texttt{px.solve} enters the compiled core at the top active layer (\texttt{L1} for staged/ALM solvers, \texttt{L2} for unconstrained/single-loop solvers, with single-loop \texttt{L2} methods bypassing \texttt{L3}), \texttt{Oracle Wrappers} supply smooth and proximal evaluations to the active layers and refinement, and the static loop driver (\texttt{jax.lax.while\_loop}) drives both the active \texttt{L1--L3} layers and in-loop KKT certification before returning a certified \texttt{Solution}. Optional outer wrappers handle Ruiz preconditioning (supplying $(D_x, D_y, \gamma_c)$ to \texttt{.unscale(sol)}), batching (invoking \texttt{make\_problem} inside \texttt{px.solve}), and implicit differentiation through $\hat{z}$ ($J_z F, J_\theta F$ in Subsection~\ref{subsec:sharp_bits}; batched implicit differentiation composes both via \texttt{px.batch\_implicit\_solve}).}
  \label{fig:arch_pipeline}
\end{figure}

To avoid recompilation inside optimization loops and parameter sweeps, \proxax{} packages problem definitions, oracle wrappers (such as penalized and proximal-point subproblem wrappers), and solver states as immutable structured array containers (\emph{PyTrees}). Each container stores Python functions and structural metadata (such as dimensions and constraint types) as fixed compile-time metadata, while exposing all numerical arrays---problem coefficients, dual anchors $\bar{p}_s$, penalty parameters $c_s$, and proximal centers $z_k$---as runtime numerical data. Updating $(c_s, \bar{p}_s, z_k)$ across solver stages or sweeping problem parameters across a batch therefore reuses a single compiled executable. Figure~\ref{fig:arch_pipeline} illustrates the resulting execution pipeline.

In Figure~\ref{fig:arch_pipeline}, the user builds a problem from three lightweight Python interfaces summarized in Table~\ref{tab:api_protocols}---a proximal operator (\texttt{ProxOperator}), a linear map (\texttt{LinearOperator}), and a convex target set or cone (\texttt{ConvexSet}). These components assemble immutable problem containers corresponding to the four problem classes of Section~\ref{sec:background}: \texttt{Composite\allowbreak Problem}, \texttt{Spectral\allowbreak Problem}, \texttt{MinMax\allowbreak Problem}, and \texttt{Block\allowbreak Problem}. Passing any container to \texttt{px.solve} dispatches it to an implementation of the fourth interface (\texttt{Solver}).

When the user does not request a specific algorithm, \texttt{px.solve} selects conservative defaults with established regularity-free worst-case convergence guarantees: an accelerated inexact proximal-point or quadratic-penalty solver (\texttt{AIPP} or \texttt{QP-AIPP}) for composite problems---which automatically activate adaptive proximal step-sizing with convexity/descent safeguarding (\texttt{R-AIPP} style) when no weak-convexity constant $m$ is supplied, while exploiting $m$ directly via $\lambda = 1/(2m)$ when known (retaining \texttt{QP-AIPP} as the conservative constrained default because its worst-case complexity avoids dual-boundedness or constraint-qualification assumptions, even though dampened ALM solvers such as \texttt{IALM} and \texttt{PANOC-ALM} are far faster in practice)---an inexact accelerated composite-gradient method (\texttt{IAICG}) for spectral problems, alternating direction splitting (\texttt{ADMM}) for multi-block problems, and an extragradient method (\texttt{ExtraGradient}) for min--max problems, switching to an anchored proximal-point method (\texttt{ProxPoint\allowbreak MinMax}) when weak-convexity constants are supplied. Users can override these defaults by passing a method name or an explicit solver object; faster practical choices---such as the quasi-Newton forward--backward solvers \texttt{PANOC} (Proximal Averaged Newton-type method for Optimal Control) and \texttt{PANOC-ALM}, or doubly accelerated \texttt{DAICG}---are summarized in Table~\ref{tab:solver_families} and Subsection~\ref{app:recommendations}, and the complete solver catalog appears in Tables~\ref{tab:solvers_unconstrained}--\ref{tab:solvers_structured} of Subsection~\ref{app:solvers}.

\begin{table}[htb]
  \centering
  \setlength{\tabcolsep}{4.0pt}
  \renewcommand{\arraystretch}{1.08}
  \caption{Core Python interfaces (protocols) in \proxax{}. Built-in implementations are immutable data containers registered as JAX PyTrees, keeping functions and shape metadata fixed at compile time while passing numerical arrays at runtime.}
  \label{tab:api_protocols}
  \scriptsize
  \begin{tabular}{@{} l >{\raggedright\arraybackslash}p{6.6cm} >{\raggedright\arraybackslash}p{6.1cm} @{}}
    \toprule
    \textbf{Protocol} & \textbf{Required Methods / Properties} & \textbf{Role in Pipeline} \\
    \midrule
    \texttt{ProxOperator} & \texttt{strong\_convexity} ($0$ if nonconvex or not strongly convex), \texttt{value(x)}, \texttt{prox(x, step\_size)}, \texttt{domain\_project(x)} & Nonsmooth $h$, indicators, and proximal calculus wrappers (\texttt{Zero}, \texttt{Shifted}, \texttt{Box}, \texttt{L1}, \texttt{L0}); custom nonconvex terms are assumed bounded below ($\lambda_h = +\infty$) or paired with $1/L < \lambda_h$. \\
    \rowrule
    \texttt{LinearOperator} & \texttt{operator\_norm\_sq}, \texttt{matvec(x)}, \texttt{bind(x\_example)} $\to$ \texttt{BoundLinearOperator} (adds \texttt{rmatvec(y)}) & Dense, batched coordinate (\texttt{BCOO}) sparse, or matrix-free maps $\mathcal{A}$; \texttt{bind(x\_example)} traces primal shape and precision so JAX's \texttt{jax.linear\_transpose} can automatically derive the adjoint $\mathcal{A}^*$ from \texttt{matvec}. \\
    \rowrule
    \texttt{ConvexSet} & \texttt{project(y)} & Closed convex target sets and cones $\mathcal{C}$ (\texttt{Singleton}, \texttt{UpperBound}, second-order cone \texttt{SOC}, \texttt{ExpCone}). \\
    \rowrule
    \texttt{Solver} & \texttt{solve(problem, x0, *, jit, callback, time\_limit)} $\to$ \texttt{Solution} & Runs compiled fixed-shape iterative loops (checking \texttt{time\_limit} at outer/stage boundaries) and exits via KKT refinement to return a certified \texttt{Solution}. \\
    \bottomrule
  \end{tabular}
\end{table}

Inside the solver core reached by \texttt{px.solve}, every proximal and projection primitive preserves fixed output shapes under a unified compiled loop driver (\texttt{jax.lax.while\_loop} for data-dependent early stopping, or standard eager Python execution when \texttt{jit=False} is set for debugging). Keeping array shapes constant lets the compiler reuse working memory in place across iterations rather than allocating fresh buffers; for unstructured sparsity, \proxax{} represents matrices in JAX's batched coordinate (\texttt{BCOO}) format---fixing the stored-entry count (\texttt{nse}) at compile time as the primary sparse layout supported by JAX's batched, differentiable XLA primitives (unlike host-oriented compressed sparse column/row, CSC/CSR, formats used only inside our CPU FFI kernel of Subsection~\ref{subsec:xla_qpalm_limits}). Across Table~\ref{tab:api_protocols}, \texttt{domain\_project} projects initial iterates onto $\dom h$ before starting a solve, while \texttt{operator\_norm\_sq} supplies an optional upper bound on $\norm{\mathcal{A}}_{\mathrm{op}}^2$ for stepsize-sensitive constrained solvers (returning \texttt{None} or an analytic bound such as $1$ for unitary FFTs on matrix-free maps). Because \texttt{jax.lax.while\_loop} is not reverse-mode differentiable in JAX, outer differentiable layers rely on the implicit-differentiation wrapper of Subsection~\ref{subsec:sharp_bits}, whereas fixed-length sequential rollouts and parameter sweeps fuse directly via compiled fixed-length loops (\texttt{jax.lax.scan}).

To maintain fixed shapes even for nontrivial operators, \proxax{} implements fixed-iteration kernels: a $60$-step bisection routine for the exponential cone and capped simplex, partial sorting for cardinality-ball projections, and an $\mathcal{O}(n\log n)$ implementation of the Pool Adjacent Violators Algorithm (PAVA)~\cite{bogdan2015slope} on a fixed-length buffer for Octagonal Shrinkage and Clustering Algorithm for Regression (\texttt{OSCAR}) regularization~\cite{bondell2008oscar}. During execution, each solver monitors stopping tolerances and records the best finite iterate seen so far; upon termination, it runs the refinement routine of Subsection~\ref{sec:certification} (\texttt{px.\allowbreak certificates.\allowbreak refine} or its problem-class counterpart) and returns a \texttt{Solution} object containing the primal iterate, dual multiplier, certified stationarity witness $\hat{v}$, integer termination status (an enum, since XLA-compiled outputs cannot return Python strings), and residual diagnostics.

Listing~\ref{lst:e2e_usage} illustrates this workflow end to end for defining, solving, batching, and differentiating a constrained composite program. High-level wrappers for preconditioning, batching, and implicit differentiation compose cleanly around \texttt{px.solve} without altering solver internals, and each wrapper accepts explicit solver choices alongside default dispatch. Passing a problem-construction function \texttt{make\_problem(c)} to \texttt{px.batch\_solve} or \texttt{px.implicit\_solve} allows JAX to trace problem construction once and reuse the compiled code across all parameter values $c$ in a batch or training loop. Core \proxax{} depends only on JAX and Optax at runtime (aside from the optional compiled CPU sparse linear solver extension described in Subsection~\ref{subsec:xla_qpalm_limits}), and exposes proximal steps and solvers as composable Optax gradient transformations (stateless \texttt{(init, update)} optimizer steps) for deep-learning workflows.

After solving, because \texttt{Solution} stores $(\hat{x}, \hat{p}, \hat{v})$ without returning the auxiliary projection $w$, calling \texttt{prob.\allowbreak evaluate\_\allowbreak residuals}\allowbreak\texttt{(sol.x, sol.subgrad)} inspects the stationarity norm $\norm{\hat{v}}$ from the solver-returned witness alongside the constraint violation $\dist(\mathcal{A}\hat{x}, \mathcal{C}) \le \norm{\mathcal{A}\hat{x} - w}$ (it does not accept \texttt{sol.dual} or independently re-verify subdifferential inclusion or complementarity). Complementarity $\hat{p} \in N_{\mathcal{C}}(w)$ holds internally by construction in Moreau refinement (implying $\norm{\mathcal{A}\hat{x} - \Pi_{\mathcal{C}}(\mathcal{A}\hat{x} + \hat{p})}_2 \le 2\varepsilon_{\mathrm{feas}}$ per Section~\ref{sec:background}), Subsection~\ref{app:exp_audits} independently audits unscaled \texttt{float64} stationarity and primal feasibility directly from returned $(\hat{x}, \hat{p})$ and raw problem data (without relying on \texttt{sol.subgrad} or \texttt{sol.stats}), and automated single- and double-precision unit tests verify exact subdifferential inclusions for convex $h$ via the proximal fixed-point identity $\hat{x} = \prox_h(\hat{x} + \hat{v} - \nabla f(\hat{x}) - \mathcal{A}^*(\hat{p}))$ (and active-support gradients plus Proposition~\ref{prop:refine}'s $L$-stationarity bound of Remark~\ref{rem:discont_sparsity} for discontinuous $\ell_0$/cardinality regularizers), preconditioning unscaling identities, and finite-difference derivatives.

\begin{lstlisting}[float=htb,language=Python,caption={End-to-end usage of \proxax{} for defining, solving, batching, and differentiating a constrained composite program (blocks marked \texttt{\# Optional} are modular extensions).},label={lst:e2e_usage}]
import jax, jax.numpy as jnp
from proxax import px

def make_problem(c):
    Q = jnp.array([[2.0, 0.3], [0.3, 1.5]])
    A = jnp.array([[1.0, 1.0]])
    return px.CompositeProblem(
        smooth=lambda x: 0.5 * jnp.dot(x, Q @ x) + jnp.dot(c, x),
        proximal=px.prox.Box(lower=-1.0, upper=1.0),         # Optional: ProxOperator
        constraints=px.constraints.equality(A, jnp.array([0.5])),  # LinearOperator + Singleton
    )

c0, x0 = jnp.array([-1.0, 0.2]), jnp.zeros(2)
prob = make_problem(c0)

# Solve & inspect KKT residuals (optional: px.solve_preconditioned for Ruiz scaling)
sol = px.solve(prob, x0, solver=px.solvers.IALM(opt_tol=1e-6, feas_tol=1e-6))

# sol exposes sol.x, sol.dual, sol.subgrad, sol.status_enum, and sol.stats.{opt,feas}_residual
# Optional residual summary from returned primal iterate and stationarity vector v_hat
res = prob.evaluate_residuals(sol.x, sol.subgrad)  # checks ||v_hat|| and dist(Ax, C)

# Optional: batched solve via CPU thread pool ("threads") or GPU ("vmap")
c_batch = jnp.stack([c0, 0.5 * c0, -c0])
sol_b = px.batch_solve(make_problem, x0, c_batch, backend="threads", chunk_size=1)

# Optional: implicit differentiation through the active KKT fixed point
def loss(c):
    x_hat = px.implicit_solve(make_problem, x0, c, opt_tol=1e-6, feas_tol=1e-6)
    return 0.5 * jnp.sum((x_hat - 0.25) ** 2)

val, grad_c = jax.jit(jax.value_and_grad(loss))(c0)  # Compiled objective value and gradient
\end{lstlisting}

\subsection{Three-Layer Solver Hierarchy}
\label{subsec:solver_layers}

Inside the compiled solver core reached by \texttt{px.solve} in Figure~\ref{fig:arch_pipeline}, all solver classes in \proxax{}---covering the four problem classes of Section~\ref{sec:background} and cataloged in full in Tables~\ref{tab:solvers_unconstrained}--\ref{tab:solvers_structured} of Subsection~\ref{app:solvers}---share a common three-layer nested iteration structure~\cite{kong2023alm,kong2024spectrahedron,kong2022spectral}: constraints are folded into a sequence of smooth penalty or augmented Lagrangian subproblems, nonconvexity or spectral structure is localized via proximal-point regularization or frozen bases, and each resulting subproblem is solved inexactly by a fast inner routine before applying the subdifferential refinement of Subsection~\ref{sec:certification}:
\begin{enumerate}[label=(\roman*),leftmargin=1.8em]
  \item \emph{Layer~1: Penalty and multiplier stages.} Penalty, augmented Lagrangian, and staged proximal ADMM solvers update the penalty weight $c_s$ and dual anchor $\bar{p}_s$ in~\eqref{eq:moreau_alm}. Quadratic penalty methods (such as \texttt{QP-APD} and \texttt{QP-AIPP}) keep $\bar{p}_s \equiv 0$ and increase $c_{s+1} = \min(\gamma c_s, c_{\max})$; augmented Lagrangian methods (such as dampened Inexact ALM, \texttt{IALM}, and Proximal Augmented Lagrangian with Semismooth Newton, \texttt{QPALM}) update $\bar{p}_s$ and raise $c_s$ only when feasibility progress stalls; and staged dampened proximal ADMM (\texttt{DP.ADMM}) doubles $c_s = 2c_{s-1}$ between stages.
  \item \emph{Layer~2: Outer subproblem iterates.} Proximal-point, spectral, and saddle-point solvers construct locally regularized subproblems around an outer iterate $z_k$. Proximal-point methods (such as parameter-free Accelerated Proximal Descent, \texttt{APD}, and adaptive \texttt{AIPP}) regularize $f + h$ or $\mathcal{L}_{c_s}(\cdot; \bar{p}_s) + h$ with $\norm{x - z_k}_2^2/(2\lambda_k)$; spectral solvers (such as \texttt{DAICG} and \texttt{IAICG}) freeze one thin SVD per outer step via curvature redistribution; and anchored saddle solvers (such as \texttt{ProxPointMinMax}) add proximal anchors to both primal and dual blocks.
  \item \emph{Layer~3: Inner subproblem solves.} Each Layer-2 subproblem is solved to a relative residual tolerance using an inner method with local Lipschitz backtracking, such as parameter-free or known-curvature accelerated gradient (\texttt{PF.ACG}, \texttt{ACG}), L-BFGS-accelerated forward--backward splitting (\texttt{PANOC}), extragradient steps (\texttt{ExtraGradient}), or semismooth-Newton steps in \texttt{QPALM}.
\end{enumerate}

\begin{algorithm}[htb]
  \caption{Three-layer nested solver template (shown for constrained proximal ALM).}
  \label{alg:xla_three_layer}
  \normalsize
  \begin{enumerate}[label=\arabic*:, nosep, leftmargin=2.0em, itemsep=1.5pt, topsep=3pt]
    \item \algkw{Input:} $\mathsf{O}, x_0, \varepsilon_{\mathrm{opt}}, \varepsilon_{\mathrm{feas}}, \varepsilon_{\mathrm{stg}}, c_0, \gamma, c_{\max}, \theta_{\mathrm{d}}, \beta_{\mathrm{feas}}, \lambda_{\mathrm{init}}, S_{\max}, K_{\max}, T_{\max}, T_{\mathrm{wall}}$.
    \item Initialize $\bar{p}_0 \leftarrow 0$ and $(I^*, r_{\mathrm{feas}}^{(-1)}) \leftarrow (I_0, r_{\mathrm{feas}}^{\mathrm{init}})$ from initial refinement at $x_0$ ($I^*$ stores $(\hat{x}, \hat{p}, \hat{v}, r_{\mathrm{feas}})$)
    \item \algkw{if} $I^*$ meets $(\varepsilon_{\mathrm{opt}}, \varepsilon_{\mathrm{feas}})$ \algkw{then return} $I^*$
    \item \algkw{for} $s = 0, \dots, S_{\max} - 1$ \algkw{do} \hfill $\triangleright$ \emph{Layer~1}
    \item \quad $\mathsf{O}_s \leftarrow \texttt{PenalizedOracle}(\mathsf{O};\, c_s, \bar{p}_s)$; initialize stage-best $(\hat{x}_s, \hat{p}_s, w_s)$ from $(x_s, \bar{p}_s)$
    \item \quad $(z_0, \lambda_0) \leftarrow (x_s, \lambda_{\mathrm{init}})$
    \item \quad \algkw{for} $k = 0, \dots, K_{\max} - 1$ \algkw{do} \hfill $\triangleright$ \emph{Layer~2}
    \item \qquad $\mathsf{O}_{s,k} \leftarrow \texttt{ProximalOracle}(\mathsf{O}_s;\, z_k, \lambda_k)$
    \item \qquad $(x^+, L^+) \leftarrow \operatorname{InnerSolve}(\mathsf{O}_{s,k},\, T_{\max})$ \hfill $\triangleright$ \emph{Layer~3 ($L^+$ estimates $\mathsf{O}_s$ curvature)}
    \item \qquad $(\hat{x}, \hat{p}, w, \hat{v}) \leftarrow \operatorname{Refine}(\mathsf{O}_s, x^+, L^+)$ via Prop.~\ref{prop:refine} (backtracking if needed) and~\eqref{eq:alm_iterates}; $r_{\mathrm{feas}} \leftarrow \norm{\mathcal{A}(\hat{x}) - w}$
    \item \qquad Update stage-best $(\hat{x}_s, \hat{p}_s, w_s)$ (min $\norm{\hat{v}}$; $r_{\mathrm{feas}}^{(s)} := \norm{\mathcal{A}(\hat{x}_s) - w_s}$), incumbent $I^*$ (min $\max(\norm{\hat{v}}/\varepsilon_{\mathrm{opt}}, r_{\mathrm{feas}}/\varepsilon_{\mathrm{feas}})$), and $(z_{k+1}, \lambda_{k+1})$
    \item \qquad \algkw{if} $\norm{\hat{v}} \le \varepsilon_{\mathrm{stg}}$, global $(\varepsilon_{\mathrm{opt}}, \varepsilon_{\mathrm{feas}})$, or $T_{\mathrm{wall}}$ met \algkw{then break}
    \item \quad \algkw{end for}
    \item \quad \algkw{if} $I^*$ meets $(\varepsilon_{\mathrm{opt}}, \varepsilon_{\mathrm{feas}})$ or $T_{\mathrm{wall}}$ \algkw{then break}
    \item \quad $(x_{s+1}, \bar{p}_{s+1}) \leftarrow (\hat{x}_s, (1 - \theta_{\mathrm{d}})\hat{p}_s)$
    \item \quad $c_{s+1} \leftarrow \min(\gamma c_s, c_{\max})$ \algkw{if} $r_{\mathrm{feas}}^{(s)} > \max(\varepsilon_{\mathrm{feas}}, \beta_{\mathrm{feas}} r_{\mathrm{feas}}^{(s-1)})$ \algkw{else} $c_s$
    \item \algkw{end for}
    \item \algkw{return} $I^*$
  \end{enumerate}
\end{algorithm}

Algorithm~\ref{alg:xla_three_layer} illustrates this three-layer template for a constrained proximal augmented Lagrangian solver, wrapping a base problem oracle $\mathsf{O}$ into a stage oracle $\mathsf{O}_s$ and a proximal subproblem oracle $\mathsf{O}_{s,k}$. Before stage~$0$, an initial refinement at $x_0$ initializes both the global incumbent $I^*$ (storing $(\hat{x}, \hat{p}, \hat{v}, r_{\mathrm{feas}})$) and the baseline feasibility residual $r_{\mathrm{feas}}^{(-1)} := r_{\mathrm{feas}}^{\mathrm{init}}$, exiting immediately if $x_0$ already satisfies $(\varepsilon_{\mathrm{opt}}, \varepsilon_{\mathrm{feas}})$ and ensuring a well-defined return value if later steps encounter non-finite values. In each outer iteration, the inner routine returns a candidate iterate $x^+$ and its local upper-curvature estimate $L^+$ for $\mathsf{O}_s$, which \texttt{Refine} passes to Proposition~\ref{prop:refine} (backtracking from $L^+$ when needed per Subsection~\ref{app:sharp_bits}). Layer~2 tracks its best finite refined stage iterate $(\hat{x}_s, \hat{p}_s, w_s)$ by smallest stage stationarity residual $\norm{\hat{v}}$ (with stage feasibility $r_{\mathrm{feas}}^{(s)} := \norm{\mathcal{A}(\hat{x}_s) - w_s}$, falling back to $(x_s, \bar{p}_s)$ if all stage trials are non-finite), while the global incumbent $I^*$ retains the finite refined iterate minimizing the normalized KKT score $\max(\norm{\hat{v}} / \varepsilon_{\mathrm{opt}},\, r_{\mathrm{feas}} / \varepsilon_{\mathrm{feas}})$ using current-iterate $r_{\mathrm{feas}} := \norm{\mathcal{A}(\hat{x}) - w}$. Layer~2 exits early once the stage stationarity tolerance $\norm{\hat{v}} \le \varepsilon_{\mathrm{stg}}$ (fixed at $\varepsilon_{\mathrm{opt}}$ by default or user-configured), global $(\varepsilon_{\mathrm{opt}}, \varepsilon_{\mathrm{feas}})$ tolerance, or wall-clock limit $T_{\mathrm{wall}}$ is reached; Layer~1 then advances from stage~$s$'s best refined iterate $(\hat{x}_s, \hat{p}_s)$ and scales $c_s$ whenever $r_{\mathrm{feas}}^{(s)} > \max(\varepsilon_{\mathrm{feas}}, \beta_{\mathrm{feas}} r_{\mathrm{feas}}^{(s-1)})$ (default $\beta_{\mathrm{feas}} = 0.5$). To keep compiled inner loops free of host callbacks, optional wall-clock $T_{\mathrm{wall}}$ (\texttt{time\_limit}) checks are evaluated at outer or stage boundaries.

Not every algorithm requires all three loops. Unconstrained proximal-point, spectral, and anchored saddle solvers (\texttt{APD}, \texttt{DAICG}, \texttt{ProxPointMinMax}) omit Layer~1 (\texttt{L2/3}), while single-loop methods---including \texttt{PANOC}, adaptive accelerated proximal gradient (\texttt{AdapAPG}), smoothed proximal ALM (\texttt{SProxALM}), \texttt{ADMM}, and primal--dual hybrid gradient (\texttt{PDHG})---omit both Layer~1 stages and Layer~3 inner loops to perform direct updates at Layer~2 (\texttt{L2}). Full three-layer schemes (\texttt{L1--3}) include staged methods such as \texttt{IALM} and \texttt{DP.ADMM} as well as interleaved schemes such as Inner-Accelerated Inexact Proximal ALM (\texttt{IAIPAL}), which performs a single outer proximal step per multiplier check. The \emph{Lyr.} column of Tables~\ref{tab:solvers_unconstrained}--\ref{tab:solvers_structured} records the active layers of every solver, and Table~\ref{tab:solver_families} provides a compact roadmap of the main solver families by problem class.

\begin{table}[htb]
  \centering
  \setlength{\tabcolsep}{4.5pt}
  \renewcommand{\arraystretch}{1.12}
  \caption{High-level roadmap of solver families in \proxax{} grouped by problem class and active loop layers ($^*$ marks default dispatch in \texttt{px.solve}, selecting \texttt{ProxPointMinMax} when weak-convexity constants are supplied; complete catalog and complexity bounds appear in Tables~\ref{tab:solvers_unconstrained}--\ref{tab:solvers_structured} of Subsection~\ref{app:solvers}).}
  \label{tab:solver_families}
  \scriptsize
  \begin{tabularx}{\textwidth}{@{} l l >{\raggedright\arraybackslash}p{3.65cm} >{\raggedright\arraybackslash}X @{}}
    \toprule
    \textbf{Problem Class} & \textbf{Layers} & \textbf{Representative Solvers} & \textbf{Primary Algorithmic Mechanism} \\
    \midrule
    \begin{tabular}[t]{@{}l@{}}\texttt{CompositeProblem}\\[-1pt](unconstrained)\end{tabular} & L2/3 & \texttt{AIPP}$^*$, \texttt{APD} & Accelerated inexact proximal-point methods. \\
     & L2 & \texttt{PANOC}, \texttt{AdapAPG} & Forward--backward L-BFGS (\texttt{PANOC}) or adaptive restarted gradient. \\
    \rowrule
    \begin{tabular}[t]{@{}l@{}}\texttt{CompositeProblem}\\[-1pt](constrained)\end{tabular} & L1--3 & \texttt{QP-AIPP}$^*$, \texttt{IALM}, \texttt{PANOC-ALM}, \texttt{IAIPAL}, \texttt{QPALM} & Dampened ALM, quadratic penalty, or active-set semismooth-Newton (\texttt{QPALM}). \\
     & L2 & \texttt{SProxALM} & Single-loop smoothed proximal ALM for linear/polyhedral constraints. \\
    \rowrule
    \texttt{SpectralProblem} & L2/3 & \texttt{IAICG}$^*$, \texttt{DAICG} & Curvature redistribution (one thin SVD/outer step) with SVD-free 1D inner ACG. \\
    \rowrule
    \texttt{BlockProblem} & L2 & \texttt{ADMM}$^*$ & Linearized multi-block ADMM for separable convex couplings. \\
     & L1--3 & \texttt{DP.ADMM}, \texttt{PAdaptADMM} & Dampened Gauss--Seidel or parallel Jacobi proximal ADMM for nonconvex couplings. \\
    \rowrule
    \texttt{MinMaxProblem} & L2 & \texttt{ExtraGradient}$^*$, \texttt{PDHG} & Adaptive mirror-prox or over-relaxed primal--dual splitting (\texttt{PDHG}). \\
     & L2/3 & \texttt{ProxPointMinMax}$^*$ & Outer proximal-point anchoring for weakly nonconvex--concave games. \\
    \bottomrule
  \end{tabularx}
\end{table}

\subsection{Preconditioning, Batching, Implicit Layers, and Scope}
\label{subsec:sharp_bits}

Having detailed the three-layer solver core inside \texttt{px.solve}, we conclude Section~\ref{sec:architecture} with the certification scope and three outer wrappers shown in Figure~\ref{fig:arch_pipeline}---preconditioning (\texttt{px.\allowbreak solve\_\allowbreak preconditioned}), batched execution (\texttt{px.\allowbreak batch\_\allowbreak solve}), and implicit differentiation (\texttt{px.\allowbreak implicit\_\allowbreak solve})---that are exercised throughout Section~\ref{sec:benchmarks}; low-level clipping details, regularity conditions, and finite-precision safeguards appear in Subsection~\ref{app:sharp_bits}.

\paragraph{Stopping criteria and certification scope.}
By default, \proxax{} evaluates unscaled $\ell_2$ stationarity and feasibility residuals from Proposition~\ref{prop:refine} (with relative tolerance factors set to zero) so that termination directly enforces~\eqref{eq:kkt_cert}--\eqref{eq:cert_block}. Solvers report finite-budget termination statuses without infeasibility or unboundedness detection. Note also that the \emph{a~priori} complexity bounds listed in Subsection~\ref{app:solvers} assume convex $h$, whereas Proposition~\ref{prop:refine} provides an \emph{a~posteriori} limiting-subdifferential certificate even for discontinuous penalties (up to numerical precision when proximal operators are evaluated iteratively).

\paragraph{Preconditioning.}
Because first-order methods are sensitive to variable and constraint scaling, \texttt{px.\allowbreak solve\_\allowbreak preconditioned} applies ten clamped $\ell_\infty$ sweeps of Modified Ruiz Equilibration~\cite{ruiz2001scaling,stellato2020osqp} to vector-valued ($x \in \R^n$) problems with separable proximal terms and dense or \texttt{BCOO} elementwise linear constraints (because diagonal scaling preserves closed-form projections on $D_y\mathcal{C}$ only for separable sets, leaving coupled cones unscaled as detailed in Subsection~\ref{app:sharp_bits}). With positive diagonal scaling matrices $D_x := \Diag(d_x)$ ($d_x \in \R_{++}^n$), $D_y := \Diag(d_y)$ ($d_y \in \R_{++}^m$), and objective scale $\gamma_c > 0$, equilibration transforms $x = D_x\tilde{x}$, $\tilde{\mathcal{A}} = D_y\mathcal{A}D_x$, $\tilde{\mathcal{C}} := D_y\mathcal{C}$, $\tilde{f}(\tilde{x}) = \gamma_c f(D_x\tilde{x})$, and $\tilde{h}(\tilde{x}) = \gamma_c h(D_x\tilde{x})$ (where $D_x, D_y \succ 0$ guarantee invertibility). After solving the scaled problem under tightened internal tolerances to obtain a certified tuple $(\tilde{x}, \tilde{p}, \tilde{v})$ and scaled projection $\tilde{w} \in \tilde{\mathcal{C}}$ (for which $\tilde{p} \in N_{\tilde{\mathcal{C}}}(\tilde{w}) \iff \gamma_c^{-1} D_y \tilde{p} \in N_{\mathcal{C}}(D_y^{-1}\tilde{w})$), \texttt{.unscale()} maps the solution, auxiliary projection $w := D_y^{-1}\tilde{w} \in \mathcal{C}$, and residuals back to original coordinates via
\begin{equation}
\label{eq:ruiz_unscale}
  (\hat{x},\, \hat{p},\, \hat{v},\, \mathcal{A}\hat{x} - w)
  = \big(D_x\tilde{x},\; \gamma_c^{-1} D_y \tilde{p},\; \gamma_c^{-1} D_x^{-1}\tilde{v},\; D_y^{-1}(\tilde{\mathcal{A}}\tilde{x} - \tilde{w})\big),
\end{equation}
preserving~\eqref{eq:kkt_cert} in unscaled form (per-sweep update formulas appear in Subsection~\ref{app:sharp_bits}).

\paragraph{Batched execution.}
Vectorizing an iterative solver across a batch of problems via \texttt{jax.vmap} executes all instances in lockstep until the slowest instance terminates. Lockstep vectorization works well on GPUs and on homogeneous batches with uniform iteration counts, but wastes work on CPUs when problem difficulty varies widely across instances. To handle both regimes, \texttt{px.\allowbreak batch\_\allowbreak solve} supports GPU/SIMD vectorization alongside a persistent early-exit CPU thread pool. The thread pool dispatches instances in configurable chunks (controlled by \texttt{chunk\_size} in Listing~\ref{lst:e2e_usage}): \texttt{chunk\_size=1} assigns one problem per worker for immediate early exit on heterogeneous batches, while larger chunks reduce thread-scheduling overhead on homogeneous batches. Its default automatic mode selects the thread pool for multi-instance CPU batches ($B > 1$) and vectorization for GPUs or single solves ($B = 1$) so that single instances incur no threading overhead.

\paragraph{Implicit differentiation layers.}
Many parameter-estimation and machine-learning workflows---such as hyperparameter tuning, inverse optimization, and decision-focused neural-network layers~\cite{agrawal2019differentiable,blondel2022efficient}---lead to bilevel problems of the form $\min_{\theta} L(\hat{z}(\theta))$, where an outer loss $L$ depends on the solution $\hat{z}(\theta)$ of a parameterized inner optimization problem~\eqref{eq:composite}, \eqref{eq:minmax}, or~\eqref{eq:block} (\texttt{SpectralProblem} is not currently wrapped by \texttt{px.implicit\_solve}; examples include the equality-constrained quadratic-programming helper \texttt{QPLayer} evaluated in Table~\ref{tab:xla_ablation}, which differentiates with respect to $(c, A, b)$, alongside the inequality-constrained layers in Tables~\ref{tab:diff_vjp}--\ref{tab:diff_adam}). Differentiating directly through the solver iterations is unsupported by \texttt{jax.lax.while\_loop} and memory-prohibitive over long unrolled loops; instead, \texttt{px.\allowbreak implicit\_\allowbreak solve} differentiates through the certified solution $\hat{z}$ (where $\hat{z} = \hat{x}$ when unconstrained, $\hat{z} = (\hat{x}, \hat{p})$ on constrained or block problems, and $\hat{z} = (\hat{x}, \hat{y})$ on saddle problems) by applying the implicit function theorem to the proximal-gradient fixed-point residual $F(\hat{z}, \theta) = 0$. For set- and cone-constrained problems with step size $\tau > 0$ ($\tau = 1$ by default, user-configurable),
\begin{equation}
\label{eq:implicit_fp}
  F((x,p),\theta) = \Big(x - \prox_{\tau h_\theta}\!\big(x - \tau(\nabla f_\theta(x) + \mathcal{A}_\theta^*(p))\big),\; \mathcal{A}_\theta(x) - \Pi_{\mathcal{C}_\theta}(\mathcal{A}_\theta(x) + p)\Big),
\end{equation}
which simplifies to $\mathcal{A}_\theta(x) - b_\theta$ in the second block for equalities $\mathcal{C}_\theta = \{b_\theta\}$ (the dual block omits $\tau$ because the normal-cone condition $p \in N_{\mathcal{C}}(w)$ is positively homogeneous; unconstrained and \texttt{BlockProblem} instances use analogous blockwise maps), while \texttt{MinMaxProblem} uses the shared-stepsize saddle fixed-point map
\[
  F((x,y),\theta) = \Big(x - \prox_{\tau h_{x,\theta}}\!\big(x - \tau\nabla_x \Phi_\theta(x,y)\big),\; y - \prox_{\tau h_{y,\theta}}\!\big(y + \tau\nabla_y \Phi_\theta(x,y)\big)\Big).
\]
Given the outer-loss sensitivity $\zeta := \nabla_z L(\hat{z})$ supplied by reverse-mode automatic differentiation, \proxax{} solves the damped adjoint linear system
\begin{equation}
\label{eq:implicit_adjoint}
  \big(J_z F(\hat{z},\theta) + \operatorname{reg}(\delta)\big)^\top u = \zeta, \qquad
  \nabla_\theta L = -J_\theta F(\hat{z}, \theta)^\top u,
\end{equation}
via matrix-free Krylov iterations (GMRES or BiCGSTAB; $\delta = 10^{-6}$ by default), evaluating $v \mapsto J_z F(\hat{z}, \theta)^\top v$ and $u \mapsto J_\theta F(\hat{z}, \theta)^\top u$ through reverse-mode vector--Jacobian products (\texttt{jax.vjp}) without forming explicit Jacobians, and returns $\hat{x}$ by default (in which case the dual block of $\zeta$ in~\eqref{eq:implicit_adjoint} is zero). Choosing the regularization sign is critical for stability: letting $D\Pi_{\mathcal{C}}$ denote the active-face directional Jacobian of $\Pi_{\mathcal{C}}$, constrained $(x,p)$ KKT and block systems satisfy $\partial F_p / \partial p = -D\Pi_{\mathcal{C}} \preceq 0$, so \proxax{} applies opposite-signed saddle damping $\operatorname{reg}(\delta) = \Diag(+\delta I_x, -\delta I_p)$; on \texttt{MinMaxProblem} maps, $\partial F_y / \partial y$ has nonnegative real spectrum (reducing to $-\tau \nabla_{yy}^2\Phi \succeq 0$ at interior points), so \proxax{} applies positive primal--dual damping $+\delta I$ (relying on local second-order sufficiency on the active primal subspace in nonconvex--concave problems). On heterogeneous CPU batches, \texttt{px.\allowbreak batch\_\allowbreak implicit\_\allowbreak solve} dispatches each differentiable solve on an independent CPU thread so fast instances exit without waiting for stragglers. Regularity assumptions and supported operators are detailed in Subsection~\ref{app:sharp_bits}.

\section{XLA Compilation}
\label{sec:xla}

This section examines how whole-program XLA compilation accelerates \proxax{} and where its structural limits lie. Subsection~\ref{subsec:xla_overview} gives a concise overview of XLA compilation for optimization readers, Subsection~\ref{subsec:xla_design} explains how \proxax{} compiles nested solver loops compared with host-bound solver stacks, Subsection~\ref{subsec:xla_ablation} isolates compilation gains and break-even counts through single-host ablation benchmarks, and Subsection~\ref{subsec:xla_qpalm_limits} illustrates XLA's limitations through active-set quadratic programming with \texttt{QPALM}.

\subsection{Overview of XLA}
\label{subsec:xla_overview}

XLA~\cite{jax2018github} is a domain-specific compiler for array computations whose tensor shapes are known at compile time. When a solver is decorated with just-in-time compilation (\texttt{jax.jit}), JAX symbolically traces the array operations for given input shapes and floating-point precisions into an intermediate computation graph (called a \texttt{jaxpr}) and translates it into XLA's high-level graph representation (HLO), which natively expresses array primitives, reductions, fast Fourier transforms (FFTs), and structured loops.

From this graph, XLA performs three optimizations that matter directly for iterative first-order methods:
\begin{enumerate}[label=(\roman*),leftmargin=1.8em,itemsep=1.5pt,topsep=3pt]
  \item \emph{Operator fusion:} chains of vector additions, scalings, proximal steps, and inner-product reductions are fused into single memory-efficient kernels instead of launching separate routines for each operation.
  \item \emph{In-place buffer reuse:} iterate arrays are overwritten in place via automatic buffer aliasing (and explicit buffer donation, allowing XLA to overwrite caller-supplied input buffers in place where requested) rather than allocating fresh heap memory on every iteration.
  \item \emph{Whole-loop compilation:} entire \texttt{while} and \texttt{scan} loops are compiled into native CPU (LLVM) or GPU (CUDA / Parallel Thread Execution, PTX) machine code cached by array shape and precision.
\end{enumerate}
Once compiled, thousands of solver iterations execute natively without returning to the Python interpreter.

\subsection{Compiling Nested Solver Loops}
\label{subsec:xla_design}

Applying these XLA optimizations to Algorithm~\ref{alg:xla_three_layer}, \proxax{} under default compilation (\texttt{jit=True}) lowers all three loop layers into a single fixed-shape computation graph. Because the entire solver resides inside one compiled graph, it composes directly with compiled sequential rollouts (\texttt{jax.lax.scan}), batched vectorization (\texttt{jax.vmap}), and reverse-mode implicit differentiation. Gradient evaluations, proximal maps, residual norms, and matrix-free transforms such as 2D FFTs fuse inside native loop bodies while reusing working buffers across repeated solves. To keep compilation clean, host wall-clock checks are omitted when no time limit is specified; when a time limit is active, checks occur at outer or stage boundaries so inner loops stay compiled (hence a single long compiled stage can noticeably overrun a wall-clock cap, up to $112.7\text{\,s}$ under a $60\text{\,s}$ cap in Table~\ref{tab:lit_rep_2d}). Optional iterate logging streams through \texttt{jax.debug.callback} when supported under \texttt{jit=True} (incurring host--device callback dispatch and therefore disabled in all timed benchmarks).

\begin{table}[htb]
  \centering
  \setlength{\tabcolsep}{3.5pt}
  \renewcommand{\arraystretch}{1.12}
  \caption{Execution backends, whole-program XLA loop and automatic-differentiation (AD) fusion, linear-operator abstractions, and stationarity certificates across optimization packages (\proxax{} row in bold). Here HLO denotes XLA's high-level graph representation and VJP denotes reverse-mode vector--Jacobian products (``None'' for \texttt{CVXPY}/\texttt{Clar.}/\texttt{SCS} refers to XLA fusion; host-bound VJP is available via \texttt{cvxpylayers}); \proxax{}'s optional CPU FFI (\texttt{qdldl\_ffi}, Subsection~\ref{subsec:xla_qpalm_limits}) invokes sparse $LDL^\top$ solves inside compiled XLA outer loops.}
  \label{tab:arch_comparison}
  \scriptsize
  \begin{tabular}{@{} l l l l l @{}}
    \toprule
    \textbf{Software Stack} & \textbf{Execution Backend} & \textbf{Loop / AD Fusion} & \textbf{Linear Operators} & \textbf{Certificates} \\
    \midrule
    \texttt{CVXPY}/\texttt{Clar.}/\texttt{SCS} & C/\CC{}/Rust FFI & None & Host CSC & Convex KKT \\
    \rowrule
    \texttt{OSQP} & C FFI & None & Host CSC & Convex QP \\
    \rowrule
    \texttt{alpaqa} & \CC{} FFI & None & \CC{} fn.\ ptrs / Py (\texttt{0.0.1}) & NC PANOC/ALM \\
    \rowrule
    \texttt{Optax} & Per-step HLO & \texttt{scan}, \texttt{vmap} (per-step) & Dense PyTrees & None \\
    \rowrule
    \texttt{JAXopt} & XLA HLO & \texttt{scan}, \texttt{vmap}, VJP & Dense, matvec & Fixed-pt., Cvx KKT \\
    \rowrule
    \texttt{MPAX} & XLA HLO & \texttt{scan}, \texttt{vmap} (no implicit VJP) & Dense, sparse & Cvx LP/QP \\
    \rowrule
    \textbf{\proxax{}} & \begin{tabular}[t]{@{}l@{}}\textbf{XLA HLO}\\[-1pt]\textbf{(+ CPU FFI)}\end{tabular} & \textbf{\texttt{scan}, \texttt{vmap}, VJP} & \begin{tabular}[t]{@{}l@{}}\textbf{\texttt{LinearOperator},}\\[-1pt]\textbf{\texttt{BCOO}}\end{tabular} & \begin{tabular}[t]{@{}l@{}}\textbf{Cvx/NC KKT}\\[-1pt]\textbf{\eqref{eq:kkt_cert}, \eqref{eq:cert_spectral}, \eqref{eq:cert_minmax}, \eqref{eq:cert_block}}\end{tabular} \\
    \bottomrule
  \end{tabular}
\end{table}

By contrast, running JAX loops eagerly in Python (\texttt{jit=False}) avoids external solver boundaries but suffers severe per-operation Python dispatch overhead, while traditional modeling stacks such as \texttt{CVXPY}~\cite{diamond2016cvxpy} canonicalize problems in Python or \CC{} before calling external solvers such as \texttt{Clarabel}~\cite{goulart2024clarabel} or \texttt{SCS}~\cite{odonoghue2016scs}. Even when symbolic canonicalization is cached across solves, external C/\CC{} or Rust solvers face two structural bottlenecks:
\begin{enumerate}[label=(\roman*),leftmargin=1.8em,itemsep=1.5pt,topsep=3pt]
  \item \emph{Host-boundary breaks:} crossing from Python into an external solver via a foreign function interface (FFI) prevents whole-program compilation across outer loops, forcing receding-horizon rollouts, parameter sweeps, and differentiable layers to re-enter Python on every solve.
  \item \emph{Explicit matrix formats:} standard conic interfaces expect constraints as explicit compressed sparse column (CSC) matrices rather than functional operators $\mathcal{A}(x)$, which either sacrifices $\mathcal{O}(n\log n)$ FFT or stencil structure or forces expensive $\mathcal{O}(n^2)$ matrix materialization.
\end{enumerate}
Table~\ref{tab:arch_comparison} summarizes how these compilation properties compare across existing optimization packages.

\subsection{JIT Ablation Benchmarks}
\label{subsec:xla_ablation}

To separate the effect of whole-program XLA compilation from eager Python execution and external solvers, Table~\ref{tab:xla_ablation} evaluates five double-precision CPU task families (nine problem configurations) from Subsection~\ref{app:formulations}~\eqref{eq:form_qp}, \eqref{eq:form_lasso}, \eqref{eq:form_diff_layers}: box-constrained QPs (\texttt{BoxQP}, solved with \texttt{PANOC} at $\text{tol}=10^{-6}$), equality- and box-constrained QPs (\texttt{EqBoxQP}, solved with \texttt{IALM} at $10^{-5}$), 1D FFT deconvolution (\texttt{FFTDeblur}, solved with \texttt{PANOC} at $10^{-5}$), a compiled 50-step parameter sweep over \texttt{BoxQP} at $10^{-6}$, and a differentiable QP layer (\texttt{QPLayer}, solved with \texttt{PANOC-ALM} and implicit vector--Jacobian products at $10^{-5}$). We compare against cached \texttt{CVXPY} calling \texttt{Clarabel} or \texttt{SCS}, as well as matrix-free \texttt{JAXopt} using the identical FFT operator.

Alongside smooth gradient evaluations $g$ and one-time compile time $T_{\mathrm{compile}} := T_{\mathrm{cold}} - T_{\mathrm{jit}}$, we report unrounded steady-state speedup ratios and (whenever the steady-state savings in the denominator are positive) break-even solve counts, substituting $T_{\mathrm{Clar.}}$ when \texttt{SCS} is unavailable:
\begin{align*}
  r_{\mathrm{jit}} &:= \frac{T_{\mathrm{eager}}}{T_{\mathrm{jit}}}, &
  r_T &:= \frac{\min\{T_{\mathrm{Clar.}}, T_{\mathrm{SCS}}\}}{T_{\mathrm{jit}}}, \\
  B^* &:= \left\lceil \frac{T_{\mathrm{compile}}}{\min\{T_{\mathrm{Clar.}}, T_{\mathrm{SCS}}\} - T_{\mathrm{jit}}} \right\rceil, &
  B^*_{\mathrm{diff}} &:= \left\lceil \frac{T_{\mathrm{compile}} - T_{\mathrm{comp,JX}}}{T_{\mathrm{JX}} - T_{\mathrm{jit}}} \right\rceil.
\end{align*}
Here $r_{\mathrm{jit}}$ measures the speedup over eager Python, $r_T > 1$ favors compiled \proxax{} over the fastest external baseline (using $T_{\mathrm{JX}}/T_{\mathrm{jit}}$ on the \texttt{JAXopt} rows), and $B^*$ (respectively, $B^*_{\mathrm{diff}}$) gives the number of repeated solves required for steady-state runtime savings to pay back the upfront compilation cost (or the differential compile time relative to \texttt{JAXopt}).

Three conclusions emerge from Table~\ref{tab:xla_ablation}:

\paragraph{Eliminating Python dispatch dominates runtime.}
After a one-time compile of $0.24\text{--}1.49\text{\,s}$, whole-program compilation cuts runtimes by nearly three to five orders of magnitude relative to eager Python: $r_{\mathrm{jit}}$ ranges from $919\times$ to $24{,}109\times$ on single solves and reaches $2{,}374\times$ on fused forward-and-backward differentiation passes. Fusing a 50-step parameter sweep inside a single compiled scan removes host reentry between consecutive QPs, cutting per-QP runtime $4.8\times$ (from $157\,\mu\text{s}$ to $32.6\,\mu\text{s}$) and raising $r_{\mathrm{jit}}$ to $113{,}762\times$.

\paragraph{Operator structure and loop fusion outperform external baselines.}
Matching \texttt{CVXPY} objectives within $10^{-8}\text{--}10^{-5}$, \proxax{} runs $6.2\text{--}10.5\times$ faster on box-constrained QPs, $46.2\times$ faster on 50-step parameter sweeps (breaking even in $B^* = 9$ sweeps), and $875.0\times$ faster on $n=1{,}024$ \texttt{FFTDeblur} (breaking even on the very first solve, $B^* = 1$); dense convolution materialization forces \texttt{CVXPY} to skip $n=4{,}096$. Against compiled matrix-free \texttt{JAXopt} (accelerated \texttt{ProximalGradient}) using the same FFT operator, compiled \proxax{} (\texttt{PANOC}) runs $1.70\text{--}3.04\times$ faster---reflecting both algorithmic (quasi-Newton vs.\ accelerated proximal gradient) and implementation differences, while \texttt{JAXopt} compiles faster ($128\text{--}168\text{\,ms}$ vs.\ $242\text{--}258\text{\,ms}$).

\paragraph{One-off unstructured constrained solves amortize slowly.}
On small equality-constrained QPs without exploitable operator structure (\texttt{EqBoxQP}), compilation overhead takes thousands of solves to amortize at $(64,16)$ and steady-state runtime trails \texttt{SCS} at $r_T = 0.72\times$ for $(128,32)$. Additional verification details appear in Subsection~\ref{app:exp_audits}.

\begin{table}[htb]
  \centering
  \setlength{\tabcolsep}{4.0pt}
  \renewcommand{\arraystretch}{1.05}
  \caption{Single-host CPU (\texttt{float64}) XLA compilation ablation reporting gradient evaluations ($g$), eager \proxax{} ($T_{\mathrm{eager}}$), compiled \proxax{} ($T_{\mathrm{jit}}$), compile time ($T_{\mathrm{compile}}$), and cached \texttt{CVXPY} (\texttt{Clarabel}/\texttt{SCS}) or \texttt{JAXopt} ($r_T = T_{\mathrm{JX}}/T_{\mathrm{jit}}$ and $^\dagger$differential $B^*_{\mathrm{diff}}$ vs.\ \texttt{JAXopt}; $B^*=9$ on \texttt{50-Step Sweep} counts $9$ full 50-step sweeps, i.e., $450$ QPs). Bold marks fastest runtime, $r_T > 1$, and $B^* < 10$; em-dashes (---) mark non-applicable entries or \texttt{SCS} omitted on dense-materialized \texttt{FFTDeblur}.}
  \label{tab:xla_ablation}
  \scriptsize
  \begin{tabular}{@{} l r r r r r r r r r @{}}
    \toprule
    \textbf{Benchmark Problem} & $g$ & \multicolumn{5}{c}{\textbf{Runtimes (ms)}} & \multicolumn{3}{c}{\textbf{Ratios \& Break-Even}} \\
    \cmidrule(lr){3-7}\cmidrule(lr){8-10}
    & & $T_{\mathrm{eager}}$ & $T_{\mathrm{compile}}$ & $T_{\mathrm{jit}}$ & $T_{\mathrm{Clar.}}$ & $T_{\mathrm{SCS}}$ & $r_{\mathrm{jit}}$ & $r_T$ & $B^*$ \\
    \midrule
    \texttt{BoxQP} ($n=64$) & 98 & 3,795.82 & 454 & \textbf{0.157} & 1.38 & 0.98 & 24,109$\times$ & \textbf{6.2$\times$} & 552 \\
    \texttt{BoxQP} ($n=256$) & 106 & 4,496.09 & 587 & \textbf{0.861} & 21.62 & 9.07 & 5,223$\times$ & \textbf{10.5$\times$} & 72 \\
    \texttt{BoxQP} ($n=512$) & 110 & 4,864.79 & 716 & \textbf{4.311} & 117.56 & 37.21 & 1,129$\times$ & \textbf{8.6$\times$} & 22 \\
    \texttt{EqBoxQP} ($64,16$) & 1,579 & 4,812.97 & 959 & \textbf{1.17} & 1.64 & 1.28 & 4,118$\times$ & \textbf{1.1$\times$} & 8,719 \\
    \texttt{EqBoxQP} ($128,32$) & 1,681 & 5,310.75 & 1,284 & 4.86 & 7.56 & \textbf{3.48} & 1,093$\times$ & 0.72$\times$ & --- \\
    \texttt{FFTDeblur} ($n=1{,}024$) & 430 & 20,808.49 & 258 & \textbf{7.97} & 6,973.81 & --- & 2,610$\times$ & \textbf{875.0$\times$} & \textbf{1} \\
    \texttt{FFTDeblur} ($n=4{,}096$) & 449 & 22,391.80 & 242 & \textbf{24.36} & \multicolumn{2}{c}{Skipped} & 919$\times$ & --- & --- \\
    50-Step Sweep ($n=64$, \texttt{scan}) & --- & 185,251.03 & 647 & \textbf{1.63} & 75.37 & 78.90 & 113,762$\times$ & \textbf{46.2$\times$} & \textbf{9} \\
    \texttt{QPLayer} Fwd+VJP ($50,16$) & --- & 1,674.77 & 1,493 & \textbf{0.71} & --- & --- & 2,374$\times$ & --- & --- \\
    \midrule
    \multicolumn{10}{@{}l}{\emph{Matrix-free \texttt{JAXopt 0.8.5} comparison on \texttt{FFTDeblur}} (acc.\ \texttt{ProximalGradient}, same FFT operator, $\text{tol}=10^{-5}$)} \\
    \cmidrule(lr){3-7}
     & $g$ & \multicolumn{1}{r}{---} & $T_{\mathrm{comp,JX}}$ & $T_{\mathrm{jit}}$ & \multicolumn{2}{c}{$T_{\mathrm{JX}}$ (iters)} & --- & $r_T$ & $B^*_{\mathrm{diff}}$ \\
    \texttt{FFTDeblur} ($n=1{,}024$, vs.\ \texttt{JAXopt}) & 430 & --- & 128 & \textbf{7.97} & \multicolumn{2}{c}{13.51 ($419$ it.)} & --- & \textbf{1.70$\times$} & 24$^\dagger$ \\
    \texttt{FFTDeblur} ($n=4{,}096$, vs.\ \texttt{JAXopt}) & 449 & --- & 168 & \textbf{24.36} & \multicolumn{2}{c}{74.16 ($971$ it.)} & --- & \textbf{3.04$\times$} & \textbf{2}$^\dagger$ \\
    \bottomrule
  \end{tabular}
\end{table}

\subsection{Limitations of XLA Compilation}
\label{subsec:xla_qpalm_limits}

The slow amortization on unstructured \texttt{EqBoxQP} in Table~\ref{tab:xla_ablation} reflects a broader set of trade-offs: beyond upfront compile time, whole-program XLA compilation imposes four structural bottlenecks for mathematical programming:
\begin{enumerate}[label=(\roman*),leftmargin=1.8em,itemsep=2pt,topsep=3pt]
  \item \emph{Compilation overhead.} One-time compilation takes $0.24\text{--}1.38\text{\,s}$ for sparse and matrix-free problem structures (and up to $1.49\text{\,s}$ across Table~\ref{tab:xla_ablation}, with sparse compile times in Tables~\ref{tab:mf_fft} and~\ref{tab:bcoo_sparse}), versus up to $18.82\text{\,s}$ for dense constraints (Table~\ref{tab:bcoo_sparse}). This upfront cost must be amortized over repeated solves unless single-solve speedups dominate immediately, as on \texttt{FFTDeblur} ($B^*=1$). Moreover, tracing second-order derivatives (such as \texttt{jax.hessian}) through generic sparse quadratic forms evaluates $n$ basis tangents via sparse gather/scatter operations without sparse-Hessian coloring, expanding intermediate compiler buffers to $\mathcal{O}(n \cdot \mathrm{nnz}(Q))$ memory.
  \item \emph{Static array shapes.} Because XLA requires fixed dimensions and sparse-matrix index patterns at compile time, solvers cannot dynamically resize linear systems as active constraint sets grow or shrink.
  \item \emph{Lockstep vectorization.} When a data-dependent iterative loop is vectorized across a batch via \texttt{jax.vmap}, every problem instance continues running masked iterations until the slowest instance finishes, motivating our early-exit CPU thread pool for heterogeneous batches.
  \item \emph{No native sparse direct solvers.} XLA lacks fill-reducing orderings, elimination trees, and sparse triangular solves, so pure-XLA algorithms must rely on dense factorizations or matrix-free iterations. External compiled CPU routines invoked through XLA's foreign-function interface preserve outer loop compilation, but run only on CPUs and cannot be differentiated automatically unless custom derivative rules are registered.
\end{enumerate}

\medskip\noindent\textbf{Case study: active-set \textmd{\texttt{QPALM}}.} Active-set quadratic programming with \texttt{QPALM}~\cite{hermans2022qpalm} exposes three of these bottlenecks at once: compilation overhead, static shapes, and the lack of sparse direct solvers. First, because \texttt{QPALM} currently accepts a generic smooth callable $f(x)$ rather than ingesting sparse quadratic Hessians directly (Section~\ref{sec:conclusion}), automatic \texttt{jax.hessian} tracing triggers the $\mathcal{O}(n \cdot \mathrm{nnz}(Q))$ compiler buffer blowup of bottleneck~(i), causing an out-of-memory failure on the largest sparse Maros--M\'esz\'aros QP (\texttt{EXDATA}) in the extended audit of Subsection~\ref{sec:sparse_mf} (Table~\ref{tab:mm_audit_summary}). Second, because pure XLA cannot resize active-set KKT systems dynamically, \proxax{}'s dense \texttt{QPALM} path eliminates the active constraints $\mathcal{I}_k \subseteq \{1,\dots,m\}$ into a fixed $n\times n$ dense normal-equation matrix,
\[
  M_k := H_f + \gamma_k^{-1}I + \Diag(w_x) + A_{\mathcal{I}_k}^\top \Diag(w_{c,\mathcal{I}_k}) A_{\mathcal{I}_k},
\]
where $H_f := \nabla^2 f(x)$ is the objective Hessian ($H_f = Q$ on quadratic objectives), $\gamma_k > 0$ is the proximal step size, and $w_x \in \R_+^n$, $w_c \in \R_+^m$ are active bound and linear-constraint weights. Forming the explicit Gram product $A_{\mathcal{I}_k}^\top \Diag(w_{c,\mathcal{I}_k}) A_{\mathcal{I}_k}$ squares the active-constraint singular values---worsening the active-constraint condition number from $\mathcal{O}(\kappa)$ to $\mathcal{O}(\kappa^2)$---while requiring $\mathcal{O}(n^2)$ memory and $\mathcal{O}(n^3)$ operations. On the large Maros--M\'esz\'aros benchmark \texttt{CONT-100} ($n=10{,}197$; evaluated in Subsection~\ref{sec:sparse_mf}), the dense workspace exceeds $1.6\text{\,GB}$, and average compile time across the 23 medium Maros--M\'esz\'aros QPs reaches $1.27\text{\,s}$.

To avoid dense normal equations while keeping array shapes fixed, \proxax{} delegates each Newton solve to \texttt{qdldl\_ffi}, a compiled CPU sparse $LDL^\top$ routine built on QDLDL~\cite{stellato2020osqp,stellato2020qdldl} (detailed in Subsection~\ref{app:qdldl_ffi} and Algorithm~\ref{alg:qdldl_ffi}). Factoring the uneliminated KKT system directly restores $\mathcal{O}(\kappa)$ active-constraint conditioning, solves all $46/46$ core Maros--M\'esz\'aros QPs evaluated in Subsection~\ref{sec:sparse_mf}, reduces average medium-QP compile time to $0.37\text{\,s}$, and cuts medium-QP shifted geometric mean runtime by an order of magnitude. The trade-offs reflect bottleneck~(iv): because \texttt{qdldl\_ffi} runs only on CPUs and lacks custom derivative rules, GPU execution is unavailable and implicit differentiation still relies on the general matrix-free adjoint layer (\texttt{px.implicit\_solve} / \texttt{QPLayer}). Moreover, refactoring from scratch at each Newton step rather than performing rank-1 updates leaves \texttt{QPALM (FFI)} slower than native \CC{} \texttt{qpalm} on large QPs.

\section{Numerical Experiments}
\label{sec:benchmarks}

This section evaluates \proxax{} (\texttt{v0.4.3}) with three goals: validating theoretical convergence scaling against published literature benchmarks, comparing single-instance and batched runtime against external CPU and GPU solvers under matched KKT tolerances, and clarifying where compiled first-order methods outperform sparse direct solvers and where direct factorizations remain preferable.

In total, our study covers 304 problem configurations organized across five summary tables: 224 core configurations spanning literature replications (Subsection~\ref{sec:lit_rep}, including the quadratic SDP trajectory in Figure~\ref{fig:qsd_traj}), external CPU benchmarks (Subsection~\ref{sec:external_cpu}), sparse and matrix-free regimes (Subsection~\ref{sec:sparse_mf}), batched, differentiable, and GPU workloads (Subsection~\ref{sec:batch_gpu}, counting CPU and GPU min--max runs separately by device), and internal solver comparisons (Subsection~\ref{sec:internal_profiles}), together with an 80-QP extended Maros--M\'esz\'aros audit~\cite{maros1999repository} (Tables~\ref{tab:sum_sparse_mf} and~\ref{tab:mm_audit_summary}). Subsection~\ref{sec:internal_profiles} also synthesizes the full study through global performance profiles.

Every summary table links directly to detailed per-instance tables of oracle counts, wall times, and 20 Dolan--Mor\'e performance profiles in Appendix~\ref{app:tables} (26 per-instance tables and 1 aggregate 80-QP audit table), accompanied by canonical problem formulations in Subsection~\ref{app:formulations} and practitioner guidelines in Subsection~\ref{app:recommendations}. To keep the appendix concise, per-instance rows for the 38 small and medium core Maros--M\'esz\'aros QPs and 14 internal oracle tasks are archived in the public repository alongside their performance profiles in Figures~\ref{fig:all_profiles_1}--\ref{fig:all_profiles_2}.

\paragraph{Hardware, precision, and tolerances.}
All experiments ran on a 16-core Intel Core i7-13700K CPU and an NVIDIA RTX~3060 GPU under Windows~11 Subsystem for Linux (WSL2); complete hardware specifications, package versions, repeat counts, time/iteration caps, and post-hoc residual audits appear in Appendix~\ref{app:exp_specs}. Unless stated otherwise, benchmarks run in double precision (\texttt{float64}). Default \proxax{} runs enforce unscaled $\ell_2$ KKT tolerances (zero relative scaling) with implicit-differentiation damping $\delta=10^{-6}$. Preconditioned suites apply Modified Ruiz Equilibration from Subsection~\ref{subsec:sharp_bits}, whereas the 46 core Maros--M\'esz\'aros \texttt{QPALM} runs in Table~\ref{tab:sum_sparse_mf} run unscaled. External solvers receive matching nominal tolerances \texttt{tol}.

\paragraph{Timing protocol and summary metrics.}
Timed benchmarks report post-warmup minimum wall times over repeated trials, excluding one-time XLA compilation. Compile times are reported separately in Tables~\ref{tab:xla_ablation}, \ref{tab:mf_fft}, and~\ref{tab:bcoo_sparse}, and medians (along with interquartile ranges on the discontinuous and batched \texttt{alpaqa} suites) appear in the higher-variance appendix tables (Tables~\ref{tab:ext_nonconvex_prox}, \ref{tab:alpaqa_batch}, \ref{tab:mpc_rollout}, and~\ref{tab:gpu_mpax}). Suite runtimes for each solver $s$ are aggregated via the \emph{shifted geometric mean} (SGM),
\[
  \mathrm{SGM}_s := \left(\prod_{p=1}^{N} (t_{p,s} + k)\right)^{\!1/N} - k, \qquad
  r_{\mathrm{SGM}} := \frac{\mathrm{SGM}_{\text{Ext.}}}{\mathrm{SGM}_{\proxax{}}}, \qquad
  r_E := \frac{E_{\text{Base}}}{E_{\proxax{}}},
\]
using shift $k=1\text{\,ms}$ on Table~\ref{tab:sum_ext_cpu}, small Maros--M\'esz\'aros QPs, and single-instance nonconvex QPs, and $k=10\text{\,ms}$ elsewhere. Each summary row in Tables~\ref{tab:sum_ext_cpu}--\ref{tab:sum_batch_gpu} fixes one \proxax{} solver per problem class and one execution backend against the strongest external baseline (rows pooling two distinct problem classes list both class-specific solvers). Ratios above $1$ favor \proxax{}; all reported ratios are computed from unrounded measurements. For oracle-count comparisons, $E_{\mathrm{tot}} := \text{smooth} + \text{grad} + \text{prox}$ sums smooth function, gradient, and proximal evaluations (Tables~\ref{tab:sum_lit_rep} and~\ref{tab:lit_rep_1a}--\ref{tab:lit_rep_2c}), whereas $E_{\mathrm{gp}} := \text{grad} + \text{prox}$ omits smooth function calls on internal comparisons (Table~\ref{tab:sum_internal} and Panels~1--3 of Figure~\ref{fig:all_profiles_1}); $r_g$ replaces $r_E$ when comparing gradient evaluations $g$ alone. Throughout this section, $B$ denotes the number of blocks in multi-block problems (as in Section~\ref{sec:background} and Tables~\ref{tab:lit_rep_2d}, \ref{tab:ext_cpu_2c}, and~\ref{tab:gpu_padapt}) and batch size elsewhere (with $N_{\mathrm{b}}$ denoting batch size in Table~\ref{tab:gpu_padapt} to avoid colliding with block count $B$).

\paragraph{Protocol caveats.}
Several cross-solver differences should be kept in mind when interpreting the tables:
\begin{itemize}[leftmargin=1.6em,itemsep=1.5pt,topsep=2pt]
  \item \emph{Timeouts and iteration caps:} Timed-out runs on the $10\text{\,s}$-capped suites (Tables~\ref{tab:sum_sparse_mf}, \ref{tab:mf_factor}, \ref{tab:mm_large}, and~\ref{tab:mm_audit_summary})---and all non-converged runs in Table~\ref{tab:mm_audit_summary}---are assigned the $10\text{\,s}$ time cap (distinct from the $60\text{\,s}$ distributed-QP cap in Table~\ref{tab:lit_rep_2d} and iteration-capped draws in Table~\ref{tab:gpu_padapt}). By contrast, Table~\ref{tab:sum_ext_cpu} retains the raw wall time on \texttt{Optax} projected gradient descent--ascent (\texttt{Optax GDA})'s single iteration-cap run as a conservative baseline.
  \item \emph{Setup and symbolic caching:} External \texttt{Clarabel} and \texttt{SCS} timings include solver construction and factorization, whereas \texttt{QPALM (FFI)} reuses its cached sparsity ordering and elimination tree after warmup.
  \item \emph{Stopping norms and baseline interfaces:} \texttt{Clarabel}, \texttt{OSQP}, and \texttt{qpalm} check $\ell_\infty$ or relative residuals by default (see the parity audit in Subsection~\ref{app:exp_audits}). In addition, \texttt{alpaqa 0.0.1} executes sequentially through Python callbacks rather than the \CC{}/CasADi code generation introduced in \texttt{alpaqa 1.0} prereleases.
  \item \emph{Unconstrained \texttt{Optax} baselines:} On the discontinuous sparse problems in Table~\ref{tab:ext_nonconvex_prox}, \texttt{Optax} fixed-step proximal gradient (\texttt{Optax PG}) runs $2{,}000$ steps with no stopping test, whereas \texttt{Optax GDA} on min--max games evaluates a compiled projected-gradient residual inside its loop.
  \item \emph{Platform characteristics:} WSL2 introduces minor timing jitter on short sub-millisecond runs, and the consumer RTX~3060 throttles double-precision (\texttt{float64}) throughput to $1/64$ of single-precision speed.
\end{itemize}

\subsection{Literature Replications}
\label{sec:lit_rep}

\begin{figure}[htb]
  \centering
  \includegraphics[width=0.95\textwidth]{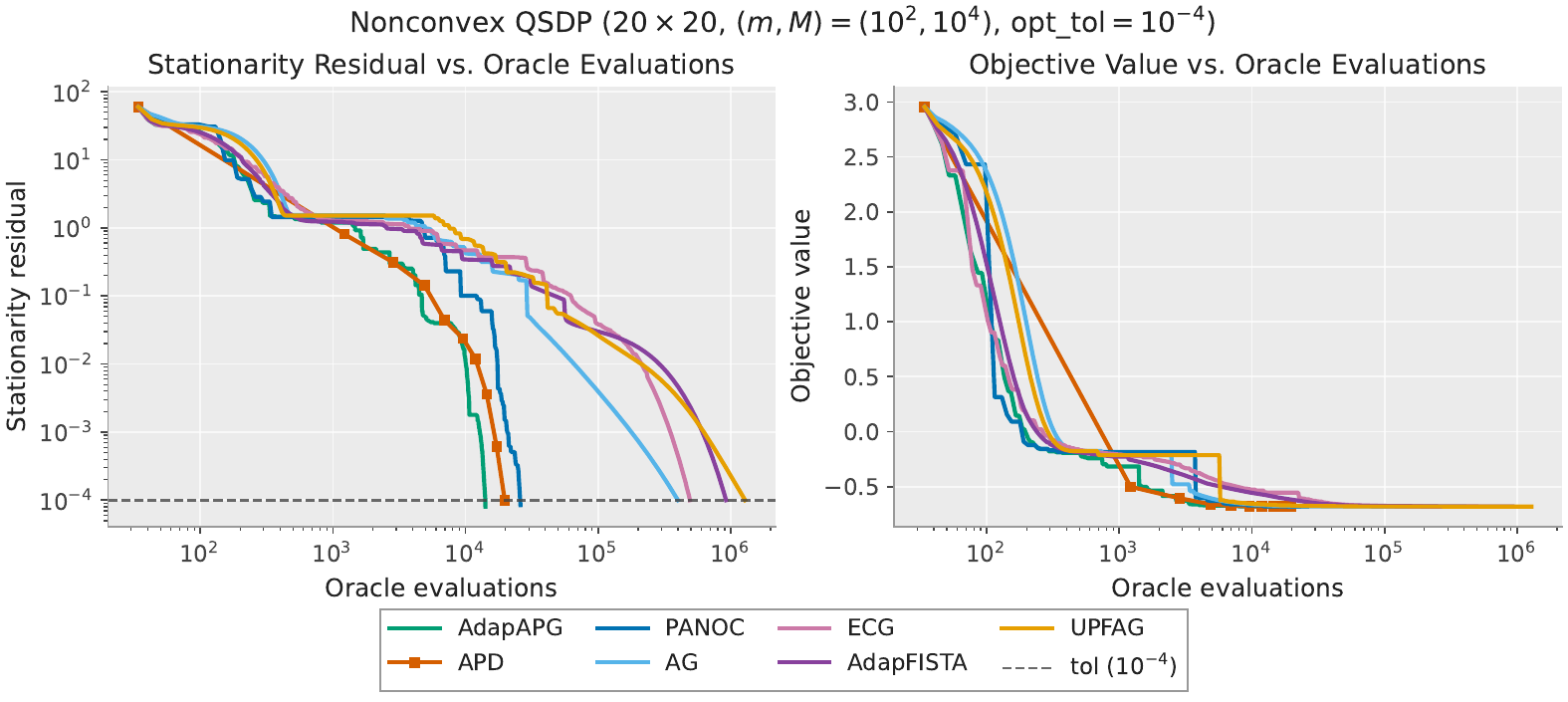}
  \caption{Unconstrained composite solver trajectories to convergence on the $20\times 20$ nonconvex quadratic SDP (\texttt{QSD})~\eqref{eq:form_lit_qsd} from~\cite[Section~6.1]{kong2024spectrahedron} ($(m, M) = (10^2, 10^4)$, $\text{opt\_tol}=10^{-4}$, \texttt{float64}): stationarity residual (left) and objective value (right) versus cumulative total oracle evaluations $E_{\mathrm{tot}}$; square markers on \texttt{APD} mark outer proximal-point iterates (exact per-solver final counts underlying Table~\ref{tab:sum_lit_rep}'s $15\text{--}91\times$ ratios are archived in the public benchmark repository).}
  \label{fig:qsd_traj}
\end{figure}

To verify that \proxax{} reproduces theoretical complexity scaling under uniform KKT certificates, Table~\ref{tab:sum_lit_rep} replicates six published benchmark suites~\eqref{eq:form_qp}, \eqref{eq:form_matrix_sdp}--\eqref{eq:form_lit_specmc}, \eqref{eq:form_minmax}--\eqref{eq:form_multiblock}. Per-instance oracle counts appear in Tables~\ref{tab:lit_rep_1a}--\ref{tab:lit_rep_2d}, and convergence trajectories for an unconstrained nonconvex quadratic SDP appear in Figure~\ref{fig:qsd_traj}.

\paragraph{Unconstrained nonconvex composite problems.}
On the ten unconstrained nonconvex QPs in Table~\ref{tab:lit_rep_1a}, adaptive and restarted solvers (\texttt{PANOC} and \texttt{AdapAPG}) require the fewest total evaluations on $9/10$ instances. Across the same suite, known-curvature \texttt{AIPP} overtakes parameter-free \texttt{APD} at high condition numbers ($\kappa \ge 250$ on spectrahedron QPs and $\kappa = 500$ on simplex QPs). When global curvature bounds $(m, M)$ are conservative---as on the $20\times 20$ nonconvex quadratic SDP in Figure~\ref{fig:qsd_traj}---all seven tested solvers converge to the same objective value ($-0.6812$), while restarted \texttt{AdapAPG}, \texttt{APD}, and \texttt{PANOC} reduce oracle calls by $15\text{--}91\times$ relative to fixed-curvature nonconvex accelerated gradient (\texttt{AG}) and non-restarted parameter-free methods---Adaptive Nonconvex FISTA (\texttt{AdapFISTA}), Unified Problem-Parameter-Free Accelerated Gradient (\texttt{UPFAG}), and Exact Composite Gradient (\texttt{ECG}).

\begin{table}[htb]
  \centering
  \caption{Summary of literature replications across six published studies (seven suites, 38 tabled configurations plus Figure~\ref{fig:qsd_traj}; formulations in Subsection~\ref{app:formulations}). Columns $\min r_E$ and $\max r_E$ report total-oracle ratios $E_{\mathrm{tot},\text{Base}} / E_{\mathrm{tot},\text{Featured\,\proxax{}}}$ over mutually converged instances (bold marks $>1$). Notes: Row~1 reports the virtual-best per-instance minimum across \texttt{PANOC}/\texttt{AdapAPG}/\texttt{AG} (single-solver \texttt{PANOC} spans $0.97\text{--}4.32\times$); Row~2 spans all 12 fast-vs.-baseline pairs ($29\text{--}91\times$ for \texttt{AdapAPG}); Row~3 uses \texttt{SProxALM} on \texttt{Lin.\ Box QP} and \texttt{IALM} on $k$-Fantope SPCA (since \texttt{SProxALM}'s guarantee~\cite{zhang2020proximal} targets polyhedral/box domains rather than the non-polyhedral $k$-Fantope); Row~4 ($^\dagger$) reflects the single mutually converged instance ($p=0.75$); Row~6 compares theoretically guaranteed \texttt{DP.ADMM}~\cite{kong2024dpadmm} against fixed-$\rho$ \texttt{ADMM}; Row~7 reports gradient ratio $r_g$ over the four converged $B\le 4$ pairs.}
  \label{tab:sum_lit_rep}
  \scriptsize
  \setlength{\tabcolsep}{3.6pt}
  \renewcommand{\arraystretch}{1.12}
  \begin{tabular}{@{} l r l l l r r l @{}}
    \toprule
    \textbf{Suite / Problem} & \textbf{Inst.} & \textbf{Prec.} & \textbf{Featured \proxax{}} & \textbf{Ref.\ Base.} & \textbf{$\min r_E$} & \textbf{$\max r_E$} & \textbf{App.} \\
    \midrule
    Spectrahedron \& Simplex QP~\cite{kong2024spectrahedron} & 10 & \texttt{f32} & \texttt{PANOC}, \texttt{AdapAPG}, \texttt{AG} & \texttt{AIPP} & $\mathbf{1.26\times}$ & $\mathbf{4.32\times}$ & \ref{tab:lit_rep_1a} \\
    \rowrule
    $20\times 20$ Nonconvex \texttt{QSD}~\cite{kong2024spectrahedron} & 1 & \texttt{f64} & \texttt{AdapAPG}, \texttt{APD}, \texttt{PANOC} & \begin{tabular}[t]{@{}l@{}}\texttt{AG}, \texttt{ECG},\\[-1pt]\texttt{AdapFISTA}, \texttt{UPFAG}\end{tabular} & $\mathbf{15\times}$ & $\mathbf{91\times}$ & Fig.~\ref{fig:qsd_traj} \\
    \rowrule
    Lin.\ Box QP \& SPCA ($\varepsilon\downarrow$)~\cite{kong2023alm} & 8 & \texttt{f32} & \texttt{SProxALM}, \texttt{IALM} & \texttt{QP-AIPP} & $\mathbf{2.64\times}$ & $\mathbf{270.6\times}$ & \ref{tab:lit_rep_1b} \\
    \rowrule
    Spectral Matrix Compl.~\cite{kong2022spectral} & 4$^\dagger$ & \texttt{f32} & \texttt{DAICG} & \texttt{IAICG} & $\mathbf{2.81\times}$ & $\mathbf{2.81\times}$ & \ref{tab:lit_rep_2a} \\
    \rowrule
    $16\times 16$ NC--C Min--Max~\cite{kong2021minmax} & 4 & \texttt{f32} & \texttt{PDHG} & \texttt{ProxPointMinMax} & $\mathbf{10.6\times}$ & $\mathbf{12.4\times}$ & \ref{tab:lit_rep_2b} \\
    \rowrule
    3-Block Rank-Def.\ QP~\cite{kong2024dpadmm} & 4 & \texttt{f32} & \texttt{DP.ADMM} & Fixed-$\rho$ \texttt{ADMM} & $0.00015\times$ & $0.00034\times$ & \ref{tab:lit_rep_2c} \\
    \rowrule
    Distributed Nonconvex QP~\cite{maia2026dqp} & 8 & \texttt{f64} & \texttt{PAdapt-prac} & \texttt{PAdapt-theo} & $\mathbf{2.53\times}$ & $\mathbf{19.7\times}$ & \ref{tab:lit_rep_2d} \\
    \bottomrule
  \end{tabular}
\end{table}

\paragraph{Constrained tolerance scaling.}
On linearly constrained box QPs and $k$-Fantope sparse PCA (Table~\ref{tab:lit_rep_1b}), augmented Lagrangian multiplier updates prevent the penalty blowup seen in pure penalty methods. As tolerances tighten from $\varepsilon = 10^{-2}$ to $3\times 10^{-4}$, total oracle counts $E_{\mathrm{tot}}$ for dampened augmented Lagrangian solvers (\texttt{IALM}, \texttt{PANOC-ALM}, and \texttt{SProxALM}) increase by only $1.5\text{--}4.2\times$, whereas pure quadratic-penalty methods (\texttt{QP-APD} and \texttt{QP-AIPP}) either reach iteration limits or increase by $160\times$.

\paragraph{Spectral and min--max problems.}
In nonconvex spectral matrix completion (Table~\ref{tab:lit_rep_2a}), curvature redistribution enables doubly accelerated \texttt{DAICG} to solve $3/4$ instances ($p \ge 0.45$), with nonmonotone (accepting extrapolated iterates directly) and monotone (safeguarding nonincreasing outer composite objectives) variants outperforming \texttt{IAICG} by $2.81\times$ and $2.67\times$, respectively, at $p=0.75$. On $16\times 16$ nonconvex--concave min--max games (Table~\ref{tab:lit_rep_2b}), single-loop \texttt{PDHG} cuts oracle evaluations by $10.6\text{--}12.4\times$ compared with anchored \texttt{ProxPointMinMax}, although \texttt{ProxPointMinMax} reaches lower stationary objectives ($-8.97$ to $-9.07$ versus $-8.36$ to $-8.52$; because $-\Phi(x,\cdot)$ is strongly concave in $y$, $\Phi(\hat{x},\hat{y}) \approx \max_y \Phi(\hat{x},y)$ at stationary points, making lower values genuinely better primal stationary points).

\paragraph{Multi-block splitting trade-offs.}
Multi-block benchmarks highlight a sharp trade-off between worst-case robustness and iteration count. On rank-deficient 3-block QPs (Table~\ref{tab:lit_rep_2c}), both \texttt{DP.ADMM} and tuned fixed-penalty \texttt{ADMM} solve all $4/4$ instances while parallel \texttt{PAdaptADMM} fails. However, \texttt{DP.ADMM}'s conservative theoretical dampening inflates evaluations to $18.8\text{M}\text{--}33.5\text{M}$ versus $2.8\text{k}\text{--}11.3\text{k}$ for \texttt{ADMM}. On the harder distributed QP ladder under a $60\text{\,s}$ limit (Table~\ref{tab:lit_rep_2d}), robustness wins out: \texttt{DP.ADMM} solves $7/8$ instances compared with $3/8$ for \texttt{ADMM}. Meanwhile, adaptive step-size bisection (\texttt{PAdapt-prac}) cuts gradient evaluations by $2.53\text{--}19.7\times$ relative to fixed geometric steps (\texttt{PAdapt-theo}).

\subsection{External CPU Benchmarks}
\label{sec:external_cpu}

Table~\ref{tab:sum_ext_cpu} (with per-instance breakdowns in Tables~\ref{tab:ext_cpu_1a}--\ref{tab:ext_nonconvex_prox}) compares single-instance CPU runtimes against external baselines across 32 tasks spanning convex conic programs, matrix completion, multi-block sharing QPs, convex--concave and nonconvex--concave saddle games, and discontinuous sparse optimization~\eqref{eq:form_qp}, \eqref{eq:form_matrix_sdp}, \eqref{eq:form_expcone}--\eqref{eq:form_sparse_l0}. The uniform \proxax{} solver selected for each family converges on all $32/32$ instances. (On sharing QPs, convex \texttt{ADMM} converges directly while general-purpose nonconvex \texttt{DP.ADMM} and \texttt{PAdaptADMM} reach stage caps; on min--max games, \texttt{Optax GDA} reaches its iteration limit at $n=256$ and solves $4/5$.)

\paragraph{Convex conic, matrix, and saddle problems.}
Because \proxax{} represents matrix, block, and product structures directly rather than lifting them into large standard cones, it achieves a $1.22\text{--}22.1\times$ SGM speedup over \texttt{Clarabel} across all four convex families, including $12.9\times$ on the $n=48$ spectrahedron SDP and $22.1\times$ on nuclear-norm matrix completion. Against the C splitting solver \texttt{SCS} (direct mode, \texttt{SCS(d)}), native C execution remains faster on small single conic and matrix-completion problems, while \proxax{} pulls ahead by $2.0\text{--}2.2\times$ on larger $256\times 256$ saddle games and by $2.53\times$ on linearly coupled sharing QPs. Consistent with the break-even counts $B^*$ in Subsection~\ref{subsec:xla_ablation}, including one-time XLA compilation ($0.37\text{--}1.5\text{\,s}$) still favors native C and Rust solvers for isolated single solves unless array shapes repeat across batches, sweeps, or rollouts.

\paragraph{Nonconvex and discontinuous problems.}
Outside the scope of convex conic solvers, \proxax{} certifies KKT points---and approximate $L$-stationary points per Remark~\ref{rem:discont_sparsity}---on every nonconvex and discontinuous task. Across the four mutually converged nonconvex--concave min--max games, \texttt{PDHG} outperforms \texttt{Optax GDA} by $1.33\times$ SGM. On discontinuous $\ell_0$- and cardinality-constrained regression, online refinement checks via Proposition~\ref{prop:refine} stop \texttt{ECG} in $30\text{--}46$ gradient calls, attaining strictly lower objectives and a $20.9\times$ SGM speedup ($19.7\times$ on median runtime) over fixed-step \texttt{Optax PG(1/L)}. Consistent with Remark~\ref{rem:discont_sparsity}, \texttt{Optax PG(1/L)} drives active-support gradients down to $10^{-15}$ yet stalls at markedly worse discrete supports ($3.5644$ versus $1.9327$ on \texttt{L0Reg\_n200} and $1.4867$ versus $0.4327$ on \texttt{CardReg\_n200\_K15} in Table~\ref{tab:ext_nonconvex_prox}). Finally, on the two constrained cardinality-portfolio problems (\texttt{CardPort}), where none of the external baselines apply, both \texttt{PANOC-ALM} and \texttt{IALM (APD)} converge reliably.

\begin{table}[htb]
  \centering
  \caption{External CPU and discontinuous proximal benchmarks (32 instances, \texttt{float64}, $k=1\text{\,ms}$ SGM). Column \emph{SGM} reports $\mathrm{SGM}_{\proxax{}} / \mathrm{SGM}_{\text{Ext.}}$ in ms for a uniform solver per family; in the final row, \texttt{6 (4+2)} denotes $4$ unconstrained tasks aggregated against \texttt{Optax PG} plus $2$ constrained \texttt{CardPort} tasks without external baselines. $^\dagger$\texttt{Optax GDA} hits \texttt{MAX\_ITER\_REACHED} at $n=256$ ($322.2\text{\,ms}$ raw; $22.96\text{\,ms}$ if capped at $10\text{\,s}$, vs.\ $3.24 / 4.30\text{\,ms}$ on the $4$ mutually converged games). Bold marks $r_{\mathrm{SGM}} > 1$ against stopping-matched, fully converged baselines.}
  \label{tab:sum_ext_cpu}
  \scriptsize
  \setlength{\tabcolsep}{4.0pt}
  \renewcommand{\arraystretch}{1.12}
  \begin{tabular}{@{} l r l l l r r l @{}}
    \toprule
    \textbf{Problem Family} & \textbf{Inst.} & \textbf{Tol.} & \textbf{\proxax{} Solver} & \textbf{Best Ext.} & \textbf{SGM (ms)} & \textbf{$r_{\mathrm{SGM}}$} & \textbf{App.} \\
    \midrule
    Conic (\texttt{SOC}, \texttt{Exp}, \texttt{SDP}) & 9 & $10^{-4}$ & \texttt{IALM (APD)} & \texttt{SCS(d)} & $8.16 / 3.13$ & $0.38\times$ & \ref{tab:ext_cpu_1a} \\
    \rowrule
    Matrix \& Bilinear Saddle & 6 & $10^{-4}$ & \texttt{PDHG} & \texttt{SCS(d)} & $10.09 / 6.53$ & $0.65\times$ & \ref{tab:ext_cpu_1b} \\
    \rowrule
    NC--C Min--Max Games & 5 & $10^{-4}$ & \texttt{PDHG} & \texttt{Optax GDA}$^\dagger$ & $6.86 / 11.06$ & $1.61\times$ & \ref{tab:ext_cpu_2a} \\
    \rowrule
    Nuclear-Norm Matrix Compl. & 3 & $10^{-4}$ & \texttt{DAICG (mono)} & \texttt{SCS(d)} & $38.63 / 8.51$ & $0.22\times$ & \ref{tab:ext_cpu_2b} \\
    \rowrule
    Linearly Coupled Sharing QP & 3 & $10^{-3}$ & \texttt{ADMM} & \texttt{SCS(d)} & $0.79 / 2.01$ & $\mathbf{2.53\times}$ & \ref{tab:ext_cpu_2c} \\
    \rowrule
    Discontinuous \texttt{L0} \& \texttt{CardBall} & 6 (4+2) & $10^{-5}$ & \texttt{ECG}, \texttt{PANOC-ALM} & \texttt{Optax PG} & $1.99 / 41.45$ & $20.9\times$ & \ref{tab:ext_nonconvex_prox} \\
    \bottomrule
  \end{tabular}
\end{table}

\subsection{Sparse and Matrix-Free Benchmarks}
\label{sec:sparse_mf}

To contrast operator-based first-order methods with sparse direct factorizations, Table~\ref{tab:sum_sparse_mf} and Tables~\ref{tab:mf_fft}--\ref{tab:mm_audit_summary} evaluate 148 matrix-free, unstructured sparse (\texttt{BCOO}), and Maros--M\'esz\'aros QP benchmarks~\eqref{eq:form_qp}--\eqref{eq:form_logreg} at tolerance $10^{-6}$.

\paragraph{Matrix-free and sparse operator problems.}
When conic interfaces must densify structured operators or lift nonlinearities into large cones, matrix-free first-order solvers scale dramatically better. On 1D and 2D FFT deconvolution, \texttt{PANOC} solves all $8/8$ problems, achieving a $105.4\times$ SGM speedup over \texttt{Clarabel} on the $5$ mutually solved instances (\texttt{Clarabel} exceeds $225\text{\,s}$ on 2D deblurring at $n=16{,}384$ and is omitted at $n=65{,}536$). On low-rank factor-model QPs and logistic regression, \texttt{IALM} outperforms standard \texttt{Clarabel} by $14.3\times$ across all six tasks, and \texttt{IAIPAL} beats an auxiliary-slack \texttt{Clarabel} reformulation by $5.93\times$ on the three factor-model QPs (comparing main-sweep \texttt{IAIPAL} against isolated-run slack \texttt{Clarabel}; in matched isolated single-problem timing, \texttt{IAIPAL} runs up to $3.3\times$ faster at $2.19$ versus $7.23\text{\,ms}$ and leads by $12.0\times$ SGM, Table~\ref{tab:mf_factor}). With unstructured $1\%$-dense sparse constraints (\texttt{BCOO}), \texttt{IALM} solves all $6/6$ instances, cuts compilation time by up to $13.6\times$ relative to dense arrays, and beats \texttt{Clarabel} by $2.64\times$ SGM---breaking even in $1\text{--}5$ solves on four of the six tasks, though trailing \texttt{Clarabel} on the two smaller sparse QPs ($n \in \{1{,}000, 2{,}000\}$). Without sparsity or fast-transform structure, \texttt{IAIPAL} beats \texttt{Clarabel} on dense QPs at $n=1{,}000$ before hitting the $10\text{\,s}$ cap at $n=1{,}500$.

\begin{table}[htb]
  \centering
  \caption{Matrix-free, \texttt{BCOO} sparse, and Maros--M\'esz\'aros QP benchmarks (148 unique instances, \texttt{float64} CPU, $\text{tol}=10^{-6}$; $^*$subset of prior row). Runtimes report SGM ($k=10\text{\,ms}$, or $k=1\text{\,ms}$ on MM Small; $10\text{\,s}$ timeout cap; \texttt{8 (5 mut.)} on FFT denotes $8$ tasks total, with $5$ mutually solved and $3$ \proxax{}-only tasks where \texttt{Clarabel} timed out or was skipped; main-sweep \texttt{IAIPAL} vs.\ isolated-run slack \texttt{Clarabel} on \texttt{FactorQP}; bold marks $r_{\mathrm{SGM}} > 1$). Core MM Small/Med.\ logs are archived with Panels~12--15 (P.\,12--15) of Figure~\ref{fig:all_profiles_2} (\texttt{Clarabel}: $0.39$, $2.04$, and $265.3\text{\,ms}$ across Small/Med./Large; dense \texttt{QPALM}: $45.88\text{\,ms}$ on Med.).}
  \label{tab:sum_sparse_mf}
  \scriptsize
  \setlength{\tabcolsep}{4.0pt}
  \renewcommand{\arraystretch}{1.12}
  \begin{tabular}{@{} l r l l r r l @{}}
    \toprule
    \textbf{Regime / Suite} & \textbf{Inst.} & \textbf{\proxax{} Solver} & \textbf{Best Ext.} & \textbf{SGM (ms)} & \textbf{$r_{\mathrm{SGM}}$} & \textbf{App.} \\
    \midrule
    FFT \& 2D Deconv. & 8 (5 mut.) & \texttt{PANOC} & \texttt{Clarabel} & $26.02 / 2{,}744$ & $\mathbf{105.4\times}$ & \ref{tab:mf_fft} \\
    \rowrule
    Factor \& LogReg & 6 & \texttt{IALM} & \texttt{Clarabel} & $63.17 / 902.6$ & $\mathbf{14.3\times}$ & \ref{tab:mf_factor} \\
    \rowrule
    FactorQP (slack \texttt{Clar.}) & 3$^*$ & \texttt{IAIPAL} & \texttt{Clarabel (slack)} & $9.92 / 58.82$ & $\mathbf{5.93\times}$ & \ref{tab:mf_factor} \\
    \rowrule
    DenseQP ($n\le 1.5\text{k}$) & 2 & \texttt{IAIPAL} & \texttt{Clarabel} & $1{,}109 / 720.9$ & $0.65\times$ & \ref{tab:mf_factor} \\
    \rowrule
    Unstructured $1\%$ \texttt{BCOO} & 6 & \texttt{IALM} & \texttt{Clarabel} & $153.7 / 405.9$ & $\mathbf{2.64\times}$ & \ref{tab:bcoo_sparse} \\
    \midrule
    MM Small ($n \le 111$) & 15 & \texttt{QPALM (FFI)} & \texttt{qpalm} (\CC{}) & $0.79 / 0.30$ & $0.38\times$ & P.\,12--13 \\
    \rowrule
    MM Med.\ ($n \le 900$) & 23 & \texttt{QPALM (FFI)} & \texttt{qpalm} (\CC{}) & $3.16 / 1.76$ & $0.56\times$ & P.\,14--15 \\
    \rowrule
    MM Large ($n \le 10.2\text{k}$) & 8 & \texttt{QPALM (FFI)} & \texttt{qpalm} (\CC{}) & $503.2 / 88.2$ & $0.18\times$ & \ref{tab:mm_large} \\
    \rowrule
    MM Ext.\ ($n \le 10.2\text{k}$) & 80 & \texttt{QPALM (FFI+Ruiz)} & \texttt{Clarabel} & $1{,}377 / 50.1$ & $0.04\times$ & \ref{tab:mm_audit_summary} \\
    \bottomrule
  \end{tabular}
\end{table}

\paragraph{Core Maros--M\'esz\'aros QPs.}
The Maros--M\'esz\'aros QP repository~\cite{maros1999repository} illustrates the complementary regime where sparse direct factorizations retain a clear edge. On the 46 core QPs, unscaled \texttt{QPALM} using our sparse $LDL^\top$ kernel (\texttt{qdldl\_ffi}) solves all $46/46$ problems: $15/15$ small, $23/23$ medium (versus $19/23$ for \texttt{OSQP}), and $8/8$ large in Table~\ref{tab:mm_large} (versus $5/8$ for dense \texttt{QPALM}). On the 23 medium QPs, switching from dense normal equations to \texttt{qdldl\_ffi} cuts SGM runtime by $14.5\times$ (from $45.88\text{\,ms}$ to $3.16\text{\,ms}$). Across all three core tiers, however, \texttt{QPALM (FFI)} still trails native \CC{} \texttt{qpalm} ($r_{\mathrm{SGM}} = 0.18\text{--}0.56\times$). Native \texttt{qpalm} is also the fastest external baseline by SGM across all three tiers ($0.30$, $1.76$, and $88.2\text{\,ms}$ versus $0.39$, $2.04$, and $265.3\text{\,ms}$ for \texttt{Clarabel}). Although \texttt{Clarabel} wins 11 tiny sub-millisecond \texttt{HS} instances (leading Panel~12 of Figure~\ref{fig:all_profiles_2} at $\tau=1$), the $k=1\text{\,ms}$ shift weights \texttt{qpalm}'s speed on the four larger \texttt{DUAL} QPs.

\paragraph{Extended 80-QP Maros--M\'esz\'aros audit.}
Across the remaining 80 parseable extended models under uniform sparse \texttt{QPALM} with Ruiz scaling (\texttt{FFI+Ruiz}), \proxax{} solves $46/80$ instances ($90/126$ overall including $44/46$ core QPs). This exceeds \texttt{OSQP} ($40/80$) but falls well short of \texttt{Clarabel} ($76/80$) and native \texttt{qpalm} ($71/80$), primarily due to full per-step refactorizations and the absence of dynamic inertia repair; Subsection~\ref{app:exp_audits} breaks down all 34 non-converged instances by failure mode.

\subsection{Batching, Layers, and GPU Benchmarks}
\label{sec:batch_gpu}

The 71 repeated-solve workloads in Table~\ref{tab:sum_batch_gpu} (detailed in Tables~\ref{tab:diff_vjp}--\ref{tab:gpu_padapt}) evaluate the regime where upfront XLA compilation amortizes across repeated solves: differentiable optimization layers, closed-loop model predictive control (MPC) rollouts, CPU batches, and GPU vectorization~\eqref{eq:form_qp}, \eqref{eq:form_logreg}, \eqref{eq:form_minmax}--\eqref{eq:form_multiblock}, \eqref{eq:form_diff_layers}--\eqref{eq:form_mpc}. \proxax{} converges on all 65 non-\texttt{PAdaptADMM} workloads and on $71/82$ batch draws across the six \texttt{PAdaptADMM} configurations; post-hoc double-precision audits confirm that every batched single-precision GPU solve achieves residuals within $9.64\times 10^{-5}$ in \texttt{float64} (Subsection~\ref{app:exp_audits}).

\paragraph{Differentiable optimization layers.}
Keeping both forward solves and implicit adjoints inside a single compiled graph eliminates host canonicalization overhead, outperforming \texttt{cvxpylayers} by $8.56\times$ on forward-plus-gradient sweeps and by $18.7\times$ on 50-step Adam training loops (optimizing $\theta \in \R^n$ in~\eqref{eq:form_diff_layers}). Against vectorized \texttt{JAXopt}, the headline $1.52\times$ and $4.22\times$ speedups stem from our early-exit CPU thread pool (which could likewise wrap \texttt{JAXopt}); under matched vectorized and scan execution, the two libraries sit near parity ($0.97\times$ and $1.19\times$). More importantly for numerical stability, across $B=256$ random problem draws, \texttt{JAXopt}'s unregularized box-constrained QP solver (\texttt{BoxOSQP}) incurs up to $1.42\times 10^{-2}$ relative gradient error against \texttt{cvxpylayers} ($\text{tol}=10^{-6}$) on near-degenerate active sets, whereas primal--dual damping at $\delta=10^{-6}$ keeps \proxax{} within $1.07\times 10^{-5}$.

\paragraph{Closed-loop MPC rollouts.}
In closed-loop model predictive control (MPC) rollouts~\eqref{eq:form_mpc}, the solver optimizes a finite-horizon linear-quadratic control sequence at each of 20 consecutive time steps, applies the first control input to advance the system state, and solves the updated QP at the next step (warm-starting from the previous control plan inside a compiled \texttt{jax.lax.scan} loop). Performance depends sharply on whether state constraints are active. On input-box-constrained rollouts (\texttt{mpc\_box}), compiled \texttt{PANOC} solves single-trajectory ($B=1$) steps in $12.5\text{--}56\,\mu\text{s}$ and beats the best \texttt{OSQP} mode by $3.43\text{--}4.56\times$ at $B=1$ and by $4.74\text{--}15.5\times$ at $B=16$ (up to $18.4\times$ over threaded \texttt{OSQP}). On state-constrained rollouts (\texttt{mpc\_state}), persistent \texttt{OSQP} reuses cached sparse $LDL^\top$ factorizations and outperforms first-order \texttt{IAIPAL} on all four configurations (pure-XLA dense \texttt{QPALM} inside a compiled rollout was not benchmarked here). Aggregated across all eight rollouts, \proxax{} outperforms \texttt{Clarabel} by $6.33\times$ and trails \texttt{OSQP} at $0.82\times$.

\paragraph{Heterogeneous CPU batches.}
When iteration counts vary across batch members, early-exit CPU threading avoids lockstep waiting and cuts 50-step QP training time at batch size $B=64$ by $8.4\times$ relative to vectorized scans. On batched convex problems, threaded \proxax{} beats thread-pooled \texttt{Clarabel} by $84.2\times$ SGM on dense-$Q$ factor-model QP and simplex logistic-regression batches (lifted into exponential cones by \texttt{Clarabel}) and by $5.55\times$ on slack-reformulated factor-model QPs. Against sequential Python-callback \texttt{alpaqa}, threaded batching achieves $4.39\times$ SGM on nonconvex QPs, whereas single-instance nonconvex QPs slightly favor \texttt{alpaqa} ($0.92\times$).

\begin{table}[htb]
  \centering
  \caption{Differentiable layers, MPC rollouts, CPU batching, and GPU benchmarks (71 unique workloads in Tables~\ref{tab:diff_vjp}--\ref{tab:gpu_padapt}; $^*$subset of prior row; $c{=}1$ denotes \texttt{chunk\_size=1}). Runtimes report uniform-solver SGM ($k=10\text{\,ms}$, except $k=1\text{\,ms}$ on Single-Inst.\ NC QPs). $^\ddagger$\texttt{Clarabel} runs via unpinned \texttt{ThreadPoolExecutor} constructing fresh \texttt{DefaultSolver} instances per item without \texttt{update\_q} (Subsection~\ref{app:exp_env}). Bold marks $r_{\mathrm{SGM}} > 1$ on fully execution- and accuracy-matched baselines.}
  \label{tab:sum_batch_gpu}
  \scriptsize
  \setlength{\tabcolsep}{2.7pt}
  \renewcommand{\arraystretch}{1.06}
  \begin{tabular}{@{} l r l l l r r l @{}}
    \toprule
    \textbf{Workload} & \textbf{Inst.} & \textbf{Prec.} & \textbf{\proxax{} Solver / Mode} & \textbf{Best Ext.} & \textbf{SGM (ms)} & \textbf{$r_{\mathrm{SGM}}$} & \textbf{App.} \\
    \midrule
    Diff.\ Layers (Fwd+VJP) & 12 & \texttt{f64} & \texttt{implicit\_solve} (\texttt{thr}) & \texttt{JAXopt} & $21.21 / 32.32$ & $1.52\times$ & \ref{tab:diff_vjp} \\
    \rowrule
    50-Step Adam Training & 4 & \texttt{f64} & \texttt{implicit\_solve} (\texttt{thr}) & \texttt{JAXopt} & $338.3 / 1{,}426$ & $4.22\times$ & \ref{tab:diff_adam} \\
    \rowrule
    CPU Batches ($B\le 64$) & 6 & \texttt{f64} & \texttt{PANOC}, \texttt{IAIPAL} (\texttt{thr}) & \texttt{Clarabel}$^\ddagger$ & $11.02 / 927.2$ & $84.2\times$ & \ref{tab:batch_clarabel} \\
    \rowrule
    FactorQP (slack \texttt{Clar.}) & 3$^*$ & \texttt{f64} & \texttt{IAIPAL} (\texttt{thr}) & \texttt{Clarabel (slack)}$^\ddagger$ & $8.82 / 49.00$ & $5.55\times$ & \ref{tab:batch_clarabel} \\
    \rowrule
    Batched NC QPs ($B\le 64$) & 9 & \texttt{f64} & \texttt{PANOC}, \texttt{IALM} (\texttt{thr}, $c{=}1$) & \texttt{alpaqa(seq)} & $7.00 / 30.70$ & $4.39\times$ & \ref{tab:alpaqa_batch} \\
    \rowrule
    Single-Inst.\ NC QPs & 7 & \texttt{f64} & \texttt{PANOC}, \texttt{IALM (APD)} & \texttt{alpaqa} & $4.65 / 4.27$ & $0.92\times$ & \ref{tab:alpaqa_single} \\
    \rowrule
    20-Step MPC (\texttt{scan}/\texttt{thr}) & 8 & \texttt{f64} & \texttt{PANOC}, \texttt{IAIPAL} & \texttt{OSQP} & $14.64 / 12.05$ & $0.82\times$ & \ref{tab:mpc_rollout} \\
    \rowrule
    RTX~3060 Conic/Saddle & 10 & \texttt{f64} & \texttt{PDHG}, \texttt{IALM} (\texttt{vmap}) & \texttt{SCS} (CPU) & $176.7 / 24.64$ & $0.14\times$ & \ref{tab:gpu_batched} \\
    \rowrule
    GPU \texttt{BoxIneqQP} ($n=128$) & 4 & \texttt{f32} & \texttt{PDHG} (\texttt{vmap}) & \begin{tabular}[t]{@{}l@{}}\texttt{MPAX} ($10^{-4}$)\\[-1pt]\texttt{MPAX} ($10^{-7}$)\end{tabular} & \begin{tabular}[t]{@{}r@{}}$23.29 / 12.87$\\[-1pt]$23.29 / 593.8$\end{tabular} & \begin{tabular}[t]{@{}r@{}}$0.55\times$\\[-1pt]$25.5\times$\end{tabular} & \ref{tab:gpu_mpax} \\
    \rowrule
    RTX~3060 NC--C Min--Max & 5 & \texttt{f32} & \texttt{PDHG} & \texttt{Optax GDA} & $39.49 / 120.9$ & $\mathbf{3.06\times}$ & \ref{tab:gpu_minmax} \\
    \rowrule
    GPU Box-DQP Stragglers & 6 & \texttt{f32} & \texttt{PAdaptADMM} (CPU) & --- (GPU \texttt{vmap}) & $327.1 / 21{,}172$ & --- & \ref{tab:gpu_padapt} \\
    \bottomrule
  \end{tabular}
\end{table}

\paragraph{Consumer GPU scaling.}
On our RTX~3060 GPU, the $1/64$ hardware throttling of double-precision arithmetic makes CPU threads faster than GPU vectorization for \texttt{float64} workloads. In single precision (\texttt{float32}), however, GPU vectorization overtakes CPU \proxax{} at $B\ge 64$ and CPU \texttt{SCS} at $B\ge 256$ on saddle QPs, sitting near parity with \texttt{SCS} overall ($29.72$ versus $28.91\text{\,ms}$ SGM at $k=10\text{\,ms}$). On nonconvex--concave min--max games, GPU \texttt{float32} \texttt{PDHG} beats GPU \texttt{Optax GDA} by $3.06\times$ SGM ($39.49$ versus $120.9\text{\,ms}$). CPU \texttt{float64} \texttt{PDHG} ($9.96\text{\,ms}$ SGM at $k=10\text{\,ms}$, versus $6.86\text{\,ms}$ at $k=1\text{\,ms}$ in Table~\ref{tab:sum_ext_cpu}) remains faster on the four smaller instances ($n \le 64$), while GPU \texttt{float32} logs a lower total time at $n=256$ ($65.19$ versus $91.90\text{\,ms}$, a $1.41\times$ wall-time reduction) primarily because \texttt{float32} rounding shifts adaptive $L_{\mathrm{est}}$ step-size triggers and cuts gradient evaluations from $3{,}298$ to $1{,}282$ (per gradient evaluation, GPU \texttt{float32} remains slower at $50.9$ versus $27.9\,\mu\text{s}/g$; Table~\ref{tab:gpu_minmax}).

\paragraph{Comparison with \texttt{MPAX} and batch stragglers.}
On batched box- and inequality-constrained QPs (\texttt{BoxIneqQP}, formulated as a Lagrangian \texttt{MinMaxProblem} $\min_{x\in[-1,1]^n}\max_{y\in\R_+^m} \frac{1}{2}x^\top Q x + c^\top x + y^\top(Ax - b)$ so that \texttt{PDHG}'s saddle certificate~\eqref{eq:cert_minmax} directly enforces primal stationarity, primal/dual feasibility, and complementarity), \texttt{float32} \texttt{PDHG} certifies all batches within $9.09\times 10^{-5}$ in post-hoc \texttt{float64} audits. Default \texttt{MPAX} at relative tolerance $10^{-4}$ runs $1.81\times$ faster but stops at looser residuals ($4.56\text{--}5.41\times 10^{-3}$ for $B\ge 16$), while tightening \texttt{MPAX} to $10^{-7}$ stalls below \texttt{float32} machine epsilon and runs $25.5\times$ slower (intermediate tolerances were not tested). Finally, batched \texttt{PAdaptADMM} (Table~\ref{tab:gpu_padapt}) exposes two compounding penalties for lockstep GPU vectorization on small nested loops. First, sequential CUDA kernel-launch latency---driven by thousands of tiny per-iteration launches and host-synchronized stage boundaries whose microsecond dispatch latency overwhelms small $(16, 32)$ arithmetic---already leaves \texttt{GPU vmap} $42.9\text{--}155.5\times$ slower than sequential CPU execution at $N_{\mathrm{b}}=1$ using unrounded per-instance CPU times ($213$ versus $1.37\text{\,ms}$ at $(16,32)$, and $366$ versus $8.54\text{\,ms}$ at $(64,128)$; $41\text{--}213\times$ against $1\text{\,ms}$-rounded totals) with zero batch variance. Second, extreme iteration-count variance across batch draws adds an $11.8\text{--}23.1\times$ lockstep straggler overhead (isolated on CPU by \texttt{CPU vmap} versus \texttt{CPU seq} at $N_{\mathrm{b}}=32$). Together, these effects make sequential CPU execution $64.7\times$ faster than \texttt{GPU vmap} by SGM---and up to $228.3\times$ faster at batch size $N_{\mathrm{b}}=32$ ($B=2$ blocks, $n=32$).

\subsection{Internal Solver Comparisons and Global Performance Profiles}
\label{sec:internal_profiles}

Before synthesizing results across all external suites, Table~\ref{tab:sum_internal} (with profiles in Panels~1--3 of Figure~\ref{fig:all_profiles_1} and archived per-instance logs) compares \proxax{}'s own solvers across 14 internal composite and conic benchmarks. \texttt{PANOC} and \texttt{PANOC-ALM} converge on all 14 tasks and serve as strong practical defaults. On conic constraints, augmented Lagrangian methods (\texttt{PANOC-ALM} and \texttt{IALM (APD)}) cut oracle calls by $5.71\text{--}138.8\times$ relative to \texttt{QP-APD} and by $133.1\text{--}10{,}796\times$ relative to \texttt{QP-AIPP}. Both $1.00\times$ minima in Table~\ref{tab:sum_internal} occur on two-gradient-call sanity checks (one-step projection on the spectrahedron SDP and zero-optimality detection on constrained sparse logistic regression), while nontrivial minima are $1.43\times$ on \texttt{OSCAR} and $1.06\times$ on the sector portfolio task.

\begin{table}[htb]
  \centering
  \caption{Internal composite and conic oracle benchmarks (14 instances, \texttt{float32} CPU; profiles in Panels~1--3 of Figure~\ref{fig:all_profiles_1}, per-instance logs in the public repository). Columns $\min r_E$ and $\max r_E$ report gradient+prox oracle ratios $E_{\mathrm{gp},\text{Base}} / E_{\mathrm{gp},\text{Best\,\proxax{}}}$ over mutually converged runs ($3/4$ for \texttt{QP-APD}, $2/4$ for \texttt{QP-AIPP} on the conic suite); bold marks $>1$.}
  \label{tab:sum_internal}
  \scriptsize
  \setlength{\tabcolsep}{4.0pt}
  \renewcommand{\arraystretch}{1.04}
  \begin{tabular}{@{} l r l l l r r l @{}}
    \toprule
    \textbf{Internal Suite} & \textbf{Inst.} & \textbf{Prec.} & \textbf{Best \proxax{}} & \textbf{Ref.\ Base.} & \textbf{$\min r_E$} & \textbf{$\max r_E$} & \textbf{Prof.} \\
    \midrule
    Unconstrained Composite~\eqref{eq:form_qp}--\eqref{eq:form_matrix_sdp} & 6 & \texttt{f32} & \texttt{PANOC}, \texttt{AdapFISTA} & \texttt{APD} & $1.00\times$ & $\mathbf{6.89\times}$ & P.\,1 \\
    \rowrule
    Constrained Composite~\eqref{eq:form_qp}--\eqref{eq:form_logreg} & 4 & \texttt{f32} & \texttt{PANOC-ALM}, \texttt{IAIPAL} & \texttt{IALM (APD)} & $1.00\times$ & $\mathbf{4.79\times}$ & P.\,2 \\
    \rowrule
    Conic \& Matrix-Cone~\eqref{eq:form_qp}, \eqref{eq:form_matrix_sdp}, \eqref{eq:form_expcone} & 4 & \texttt{f32} & \texttt{PANOC-ALM}, \texttt{IALM} & \begin{tabular}[t]{@{}l@{}}\texttt{QP-APD}\\[-1pt]\texttt{QP-AIPP}\end{tabular} & \begin{tabular}[t]{@{}r@{}}$\mathbf{5.71\times}$\\[-1pt]$\mathbf{133.1\times}$\end{tabular} & \begin{tabular}[t]{@{}r@{}}$\mathbf{138.8\times}$\\[-1pt]$\mathbf{10{,}796\times}$\end{tabular} & P.\,3 \\
    \bottomrule
  \end{tabular}
\end{table}

\paragraph{Global performance profiles.}
To synthesize the entire experimental study across all 17 benchmark suites, Figures~\ref{fig:all_profiles_1}--\ref{fig:all_profiles_2} compile 20 Dolan--Mor\'e performance profiles~\cite{dolan2002benchmarking} (panels with 4--6 instances serve as visual companions to the appendix tables; Panels~16 and~18 include the automatic backend curve \texttt{px(auto)}, and Panels~5 and~19 include the best-of-modes reference \texttt{px(best)}). Three consistent regimes emerge across the profiles:
\begin{itemize}[leftmargin=1.6em,itemsep=1.5pt,topsep=2pt]
  \item \emph{Single-instance operator and nonconvex suites:} \proxax{} leads at $\tau=1$ on internal constrained ALM (Panels~2--3, where \texttt{PANOC-ALM} solves all instances within $\tau \le 1.19$), nonconvex--concave min--max games (\texttt{PDHG} in wall time, Panel~8; \texttt{ExtraGradient} in gradient count, Panel~9), matrix-free FFT tasks (Panel~10), and unstructured sparse \texttt{BCOO} problems (Panel~11).
  \item \emph{Batched, differentiable, and rollout suites:} On differentiable layers, training loops, and batched CPU suites (Panels~16--19), early-exit CPU threading (\texttt{px(thr)}, tracked closely by \texttt{px(auto)}) leads all external baselines and clearly beats lockstep vectorization (\texttt{px(vmap)} and \texttt{px(scan)}). On MPC rollouts (Panel~20), warm-started threaded \proxax{} ties the best \texttt{OSQP} mode at $\rho_s(1)=0.50$ and reaches full convergence earlier.
  \item \emph{Unstructured conic and stiff QP suites:} Native C and Rust solvers (\texttt{SCS(d)}, \texttt{qpalm}, and \texttt{Clarabel}) hold the $\tau=1$ lead on isolated unstructured conic programs (Panel~6) and on core Maros--M\'esz\'aros QPs (Panels~12 and~14).
\end{itemize}

\section{Concluding Remarks}
\label{sec:conclusion}

The \proxax{} library unifies proximal, augmented Lagrangian, spectral, saddle-point, and multi-block solvers inside fixed-shape XLA computation graphs with \emph{a~posteriori} KKT certification. The benchmarks in Section~\ref{sec:benchmarks}---distilled into practical selection guidelines in Subsection~\ref{app:recommendations}---delineate where each solver family excels: compiled first-order methods shine on structured matrix-free or sparse operators, differentiable optimization layers, and batched or closed-loop workloads, whereas native sparse direct solvers such as \texttt{Clarabel}, \texttt{qpalm}, and \texttt{OSQP} remain preferable for isolated, stiff unstructured QPs.

Our extended benchmarks also point to four concrete engineering upgrades for future releases: (i) direct ingestion of sparse quadratic Hessians in \texttt{QPALM} to avoid compiler memory blowup during automatic Hessian tracing, (ii) rank-1 $LDL^\top$ updates with dynamic inertia repair in the sparse linear solver kernel (\texttt{qdldl\_ffi}), (iii) online unscaled residual checks inside preconditioned solves (\texttt{px.solve\_preconditioned}), and (iv) dual-ray infeasibility certificates.


\section*{Statements and Declarations}
\noindent\textbf{Funding.} No external funding was received for conducting this study.

\medskip
\noindent\textbf{Competing Interests.} The author is employed by Google LLC, which develops JAX and Optax; \proxax{} is released independently under the MIT license with no commercial restrictions.

\medskip
\noindent\textbf{Code and Data Availability.} Source code (git tag \texttt{v0.4.3}), documentation, \texttt{float32}/\texttt{float64} unit tests, benchmark scripts, and archived per-instance logs are publicly available under the MIT license at \url{https://github.com/wwkong/proxax}, \url{https://proxax.readthedocs.io/}, and PyPI (\texttt{proxax}).

\medskip
\noindent\textbf{Use of Generative AI.} The \emph{Gemini~4 Neon} model assisted with copyediting and improving the \proxax{} codebase. The author reviewed, verified, and takes full responsibility for all mathematical statements, software implementations, and computational results in this manuscript.

\bibliographystyle{abbrvnat}
\bibliography{references}

\appendix
\numberwithin{equation}{section}
\numberwithin{figure}{section}
\numberwithin{table}{section}
\numberwithin{algorithm}{section}

\section{Technical Details, Selection Guidelines, and Solver Catalog}
\label{app:tech_notes}

This appendix presents low-level technical details, practitioner solver-selection guidelines, and the complete solver catalog referenced from Sections~\ref{sec:background}--\ref{sec:conclusion}. It contains five subsections. Subsection~\ref{app:discont_sparsity} presents $L$-stationarity for discontinuous sparsity penalties, Subsection~\ref{app:sharp_bits} presents stopping safeguards, Modified Ruiz Equilibration, and implicit differentiation, Subsection~\ref{app:qdldl_ffi} presents the hybrid sparse $LDL^\top$ kernel \texttt{qdldl\_ffi}, Subsection~\ref{app:recommendations} summarizes practical solver-selection guidelines, while Subsection~\ref{app:solvers} catalogs all solver classes, layer mappings, and complexity bounds.

\subsection{Discontinuous Sparsity Penalties and \texorpdfstring{$L$}{L}-Stationarity}
\label{app:discont_sparsity}

\begin{remark}[Discontinuous sparsity penalties and $L$-stationarity]
\label{rem:discont_sparsity}
For $\psi(x) = \lambda\norm{x}_0$, the limiting subdifferential satisfies $(\partial\psi(x))_i = \R$ whenever $x_i = 0$. The same holds for $\psi(x) = \iota_{\{\norm{x}_0 \le K\}}$ ($K \le n$) at cardinality-saturated points ($\norm{x}_0 = K$), whereas for $\norm{x}_0 < K$ the limiting normal cone requires every element of $\partial\psi(x)$ to vanish on at least $K - \norm{x}_0$ zero coordinates in addition to the active support. On saturated supports, the raw inclusion $0 \in \nabla\phi(\hat{x}) + \partial\psi(\hat{x})$ therefore checks only active-support stationarity ($\nabla_S\phi(\hat{x}) = 0$) and holds trivially at poor sparse fixed points.

When $\prox_{\psi/L}$ computes a global minimizer, Proposition~\ref{prop:refine} enforces a stronger approximate $L$-stationarity condition~\cite{beck2013sparsity} on all coordinates. Specifically, globally minimizing~\eqref{eq:refine} yields the off-support threshold at every zero coordinate $\hat{x}_i = 0$:
\begin{itemize}[nosep,leftmargin=1.6em,itemsep=0.5pt,topsep=1pt]
  \item For $\psi(x) = \lambda\norm{x}_0$: $|Ly_i - \nabla_i\phi(y)| \le \sqrt{2\lambda L}$.
  \item For $\psi(x) = \iota_{\{\norm{x}_0 \le K\}}$: since active coordinates satisfy $\hat{x}_j = y_j - \nabla_j\phi(y)/L$, global minimization gives $|Ly_i - \nabla_i\phi(y)| \le \min_{j:\hat{x}_j\neq 0}|Ly_j - \nabla_j\phi(y)| = L\min_{j:\hat{x}_j\neq 0}|\hat{x}_j|$ when $\norm{\hat{x}}_0 = K$, and $Ly_i - \nabla_i\phi(y) = 0$ when $\norm{\hat{x}}_0 < K$.
\end{itemize}
Because $\hat{u}_i - \nabla_i\phi(\hat{x}) = Ly_i - \nabla_i\phi(y)$ whenever $\hat{x}_i = 0$, Proposition~\ref{prop:refine} unconditionally bounds off-support $|\nabla_i\phi(\hat{x})|$ within $|\hat{u}_i| \le \varepsilon_{\mathrm{opt}}$ of these $L$-proximal thresholds once $\norm{\hat{u}} \le \varepsilon_{\mathrm{opt}}$. This bound is tightest when local curvature $L$ is small; under constrained augmented Lagrangians~\eqref{eq:moreau_alm} such as \texttt{CardPort}, large penalty parameters $c$ increase $L$ and loosen the off-support threshold accordingly.
\end{remark}

\vspace{-4pt}
\subsection{Numerical Safeguards, Ruiz Equilibration, and Implicit Differentiation}
\label{app:sharp_bits}
\vspace{-2pt}
\paragraph{Stopping checks and safeguards.}
When a global upper curvature bound is known, \texttt{px.\allowbreak certificates.\allowbreak refine} applies Proposition~\ref{prop:refine} at fixed $L$; otherwise, starting from the caller's estimate $L_0$, it doubles $L$ (up to $40$ backtracking trials) until the trial iterate $x_t := \prox_{\psi/L}(y - \frac{1}{L}\nabla\phi(y))$ satisfies the quadratic upper-bound test $\phi(x_t) \le \phi(y) + \ip{\nabla\phi(y)}{x_t - y} + \frac{L}{2}\norm{x_t - y}_2^2 + 10 \cdot \varepsilon_{\mathrm{mach}}(1 + |\phi(y)|)$, where $\phi$ is the smooth oracle objective ($f$ when unconstrained, $\mathcal{L}_c(\cdot; \bar{p})$ when constrained) and $\varepsilon_{\mathrm{mach}}$ denotes floating-point machine epsilon (preventing \texttt{float32} backtracking stalls). Although Proposition~\ref{prop:refine}'s subdifferential inclusion holds for any $L > 1/\lambda_\psi$, backtracking to a locally valid quadratic upper bound keeps $\norm{\hat{u}}$ tight (avoiding artificially inflated $L(y - \hat{x})$ steps) and tightens the off-support $L$-stationarity bound of Remark~\ref{rem:discont_sparsity} on discontinuous regularizers. Termination checks (configured via \texttt{StoppingConfig}) verify $\norm{\hat{v}} \le \varepsilon_{\mathrm{opt}} + \texttt{rel\_opt\_tol}\cdot r_{\mathrm{opt}}^{(0)}$ and $\norm{\mathcal{A}(\hat{x}) - w} \le \varepsilon_{\mathrm{feas}} + \texttt{rel\_feas\_tol}\cdot r_{\mathrm{feas}}^{(0)}$ relative to initial residual norms $r^{(0)}$, defaulting to unscaled tolerances ($\texttt{rel\_opt\_tol} = \texttt{rel\_feas\_tol} = 0.0$). Throughout each run, the solver tracks the best finite iterate seen so far and returns one of five termination statuses---\texttt{CONVERGED}, \texttt{MAX\_\allowbreak ITER\_\allowbreak REACHED}, \texttt{TIME\_\allowbreak LIMIT\_\allowbreak REACHED}, \texttt{LINE\_\allowbreak SEARCH\_\allowbreak FAILED}, or \texttt{NON\_\allowbreak FINITE}---without infeasibility or unboundedness detection.

\vspace{-3pt}
\paragraph{Preconditioning boundaries.}
Modified Ruiz equilibration (\texttt{ruiz\_\allowbreak equilibrate}) applies to vector-valued (\texttt{1D}) \texttt{Composite\allowbreak Problem} instances and runs $10$ $\ell_\infty$ scaling sweeps with each per-sweep update factor clamped to $[10^{-4}, 10^4]$ (cumulative scaling factors are products across sweeps and are not separately clamped). It rescales separable diagonal proximal terms (such as box bounds and $\ell_1$ penalties) together with elementwise constraints backed by dense or batched coordinate (\texttt{BCOO}) matrices. Matrix-free operators retain unit dual scaling ($d_y = \mathbf{1}$), and coupled cones or sets (including the simplex, second-order cone, positive semidefinite cone, and spectrahedron) remain unscaled.

{\setlength{\abovedisplayskip}{5pt}\setlength{\belowdisplayskip}{5pt}
Using the scaling map and unscaling identity~\eqref{eq:ruiz_unscale} of Subsection~\ref{subsec:sharp_bits} across $q$ stacked linear constraint blocks $A_1, \dots, A_q$ (so $\mathcal{A}(x) = (A_1 x, \dots, A_q x)$ and $d_y = (d_{y,1}, \dots, d_{y,q})$), let $\tilde{x}_0 := D_x^{-1} x_0$ and, for quadratic objectives with Hessian $Q$, define the running-scaled Hessian $\tilde{Q} = \gamma_c D_x Q D_x$. Each sweep applies three sequential multiplicative updates (following~\cite{stellato2020osqp})---first updating $d_x$ and rescaling $\tilde{Q}, \tilde{A}_l, \nabla\tilde{f}$, next updating $d_{y,l}$ and rescaling $\tilde{A}_l$, and finally updating $\gamma_c$ and rescaling $\tilde{Q}, \nabla\tilde{f}$---clamping each per-sweep factor $(s_x, s_{y,l}, s_c)$ to $[10^{-4}, 10^4]$ and substituting $1$ whenever a denominator norm is $\le 10^{-12}$:
\begin{align*}
  (s_x)_i &= \operatorname{clip}_{[10^{-4},10^4]}\!\left(\max\{\|\tilde{Q}_{i,:}\|_\infty, \max_l \|(\tilde{A}_l)_{:,i}\|_\infty\}^{-1/2}\right), \\
  (s_{y,l})_j &= \operatorname{clip}_{[10^{-4},10^4]}\!\left(\|(\tilde{A}_l)_{j,:}\|_\infty^{-1/2}\right), \qquad
  s_c = \operatorname{clip}_{[10^{-4},10^4]}\!\left(1 / \max\{\mu_{\tilde{Q}}, \|\nabla\tilde{f}(\tilde{x}_0)\|_\infty\}\right),
\end{align*}
where $\mu_{\tilde{Q}}$ is the mean row $\ell_\infty$ norm across all $n$ rows of $\tilde{Q}$, both $\|\tilde{Q}_{i,:}\|_\infty$ and $\mu_{\tilde{Q}}$ are omitted (treated as $0$) for black-box smooth $f$, and $\nabla\tilde{f}(\tilde{x}_0) = \gamma_c D_x \nabla f(x_0)$ rescales the fixed initial gradient across sweeps without re-evaluating $\nabla f$. Multiplying internal tolerances $\varepsilon_{\mathrm{opt}}$ and $\varepsilon_{\mathrm{feas}}$ by $\min\{1,\allowbreak \gamma_c \min_i (d_x)_i\}$ and $\min\{1,\allowbreak \min_{l,j} (d_{y,l})_j\}$, respectively, guarantees~\eqref{eq:kkt_cert} after unscaling via~\eqref{eq:ruiz_unscale} under default unscaled tolerances ($\texttt{rel\_opt\_tol}=\texttt{rel\_feas\_tol}=0$), although scalar tightening can over-solve strongly rescaled variables as observed in Subsection~\ref{app:exp_audits}.}

\vspace{-3pt}
\paragraph{Implicit-layer differentiation details.}
For the fixed-point maps of Subsection~\ref{subsec:sharp_bits} (Eq.~\eqref{eq:implicit_fp}, the shared-stepsize \texttt{MinMaxProblem} map, and the unconstrained map $F(x, \theta) = x - \prox_{\tau h_\theta}(x - \tau\nabla f_\theta(x))$ with proximal-gradient fixed-point step size $\tau > 0$) and damped adjoint system~\eqref{eq:implicit_adjoint}, let $D\prox_{\tau h}$ and $D\Pi_{\mathcal{C}}$ denote the active-face directional Jacobians of the proximal and projection operators. Conjugate gradients apply only to unconstrained smooth symmetric positive-definite systems, because $J_x F = I - D\prox_{\tau h}(I - \tau\nabla^2 f)$ is generally nonsymmetric whenever $h \not\equiv 0$; \proxax{} therefore solves~\eqref{eq:implicit_adjoint} with matrix-free GMRES or BiCGSTAB. On \texttt{MinMaxProblem} maps, using shared step size $\tau$ across both blocks balances the off-diagonal coupling while $\partial F_y / \partial y$ retains nonnegative real spectrum for any $\tau > 0$. All adjoint solves disable reduced-precision TensorFloat-32 (TF32, which truncates \texttt{float32} mantissas to $10$ bits on NVIDIA Ampere+ GPUs and degrades Krylov accuracy) via full matrix-multiplication precision (JAX's \texttt{highest} precision mode).

Exact implicit differentiation requires $\hat{z}$ to satisfy second-order sufficiency, the linear independence constraint qualification (LICQ), and strict complementarity so that $J_z F$ is locally invertible on the active face; the damping term $\operatorname{reg}(\delta)$ stabilizes near-singular systems at the cost of an $\mathcal{O}(\delta)$ gradient bias. In Subsection~\ref{sec:batch_gpu}, all differentiable-layer benchmarks are strictly convex QPs or $\ell_2$-ball QCQPs, where second-order sufficiency holds everywhere and LICQ and strict complementarity hold generically for continuous random data. More generally, active-face linearization assumes piecewise-smooth projections and proximal maps (such as box, simplex, and QP layers); multi-step exponential-cone bisections and piecewise-flat sparse regularizers ($\ell_0$ and cardinality balls) do not propagate reliable hypergradients.

\vspace{-3pt}
\subsection{Hybrid Sparse \texorpdfstring{$LDL^\top$}{LDL\^{}T} Kernel (\texttt{qdldl\_ffi})}
\label{app:qdldl_ffi}
\vspace{-2pt}

{\setlength{\abovedisplayskip}{5pt}\setlength{\belowdisplayskip}{5pt}
To keep array shapes fixed inside XLA without dense normal equations, \texttt{QPALM} delegates each Newton solve to \texttt{qdldl\_ffi}, a compiled CPU sparse $LDL^\top$ routine via XLA's FFI built on QDLDL~\cite{stellato2020osqp,stellato2020qdldl} (Algorithm~\ref{alg:qdldl_ffi}), factoring the symmetric quasi-definite KKT matrix
\[
  K = \begin{bmatrix} H_f + \gamma_k^{-1} I + \Diag(w_x) & \tilde{A}_k^\top \\ \tilde{A}_k & D_k \end{bmatrix},
\]
where $\tilde{A}_k$ zeros inactive rows of $A$ ($w_{c,i}=0$), $D_k \prec 0$ is diagonal, and $H_f + \gamma_k^{-1} I + \Diag(w_x) \succ 0$ holds for convex QPs ($H_f \succeq 0$) or sufficiently small $\gamma_k$ on nonconvex QPs, solving $K(\Delta x_k, \Delta p_k) = (r_k, 0)$ for the primal Newton right-hand side $r_k \in \R^n$ (negative subproblem gradient). One union sparsity pattern (retaining all structural nonzeros of $H_f$ and $A$ so the symbolic structure stays static across active-set changes) and Greedy Minimum Degree elimination tree (on primal indices $1,\dots,n$ when $n > 64$, else natural order, with duals $n+1,\dots,n+m$ appended in order) are cached per structure across CPU threads, scattering active weights into a thread-local buffer at each step; pivot clamping in line~11 preserves the sign of $d_i$ rather than enforcing structural primal/dual signs, omitting dynamic inertia repair.}

{\setlength{\intextsep}{5pt}
\begin{algorithm}[H]
  \caption{Static-shape sparse $LDL^\top$ Newton solve (\texttt{qdldl\_ffi}).}
  \label{alg:qdldl_ffi}
  \footnotesize
  \begin{enumerate}[label=\arabic*:, nosep, leftmargin=1.9em, itemsep=0pt, topsep=1pt]
    \item \algkw{Input:} Sparse $H_f, A$; weights $w_c \in \R_+^m$, $w_x \in \R_+^n$; $\gamma_k > 0$; Newton RHS $r_k \in \R^n$.
    \item \algkw{if} pattern $(H_f, A)$ not cached \algkw{then} \hfill $\triangleright$ \emph{shared symbolic cache}
    \item \quad Order primal $1,\dots,n$ by Greedy Minimum Degree ($n > 64$, else natural), then duals $n{+}1,\dots,n{+}m$
    \item \quad Cache union sparsity pattern and elimination tree
    \item \algkw{end if}
    \item Scatter $H_f + \gamma_k^{-1} I + \Diag(w_x)$ into thread-local primal block of $K$
    \item \algkw{for} $i = 1, \dots, m$ \algkw{do}
    \item \quad \algkw{if} $w_{c,i} > 0$ \algkw{then} assemble row/col $n+i$ with $(D_k)_{ii} \leftarrow -w_{c,i}^{-1}$
    \item \quad \algkw{else} set $(D_k)_{ii} \leftarrow -1$ and zero off-diagonals on row/col $n+i$
    \item \algkw{end for}
    \item Factor $K = L D L^\top$ without pivoting, clamping $|d_i| < 10^{-14}$ to $+10^{-14}$ if $d_i \ge 0$ and $-10^{-14}$ if $d_i < 0$
    \item Solve $K(\Delta x_k, \Delta p_k) = (r_k, 0)$ for primal--dual step $(\Delta x_k, \Delta p_k)$ by triangular substitution
    \item \algkw{return} $\Delta x_k$
  \end{enumerate}
\end{algorithm}}

\vspace{-6pt}
\subsection{Practitioner Solver-Selection Guidelines}
\label{app:recommendations}
\vspace{-4pt}
Based on Section~\ref{sec:benchmarks}, we recommend the following solver, operator, and execution-mode choices:
\begin{itemize}[nosep,leftmargin=1.4em,itemsep=0.5pt,topsep=1pt]
  \item \emph{Composite problems.} Use \texttt{PANOC} or \texttt{AdapAPG} on unconstrained and simple-set problems, and \texttt{PANOC-ALM} for speed on linear and conic constraints. Switch to \texttt{IALM (APD)} or \texttt{IAIPAL} when nonasymptotic guarantees without curvature estimates $(m, M)$ are required.
  \item \emph{Multi-block, spectral, and min--max problems.} Use \texttt{ADMM} on separable QPs, \texttt{DP.ADMM} for rank-deficient couplings, \texttt{PAdaptADMM} with adaptive $\tau$-bisection for parallel updates, \texttt{DAICG} or \texttt{IAICG} on spectral problems, and \texttt{PDHG} on saddle games (or \texttt{ProxPointMinMax} for tighter stationarity).
  \item \emph{Operators and sparse QPs.} Encode FFT, convolution, and low-rank maps as matrix-free \texttt{LinearOperator} objects and unstructured sparsity in \texttt{BCOO} format, checking compilation amortization via $B^*$ in Table~\ref{tab:xla_ablation}. On single stiff QPs at $10^{-6}$, use \texttt{QPALM} with \texttt{qdldl\_ffi} and \texttt{BCOO}, or defer to native \texttt{qpalm} and \texttt{Clarabel} on stiff Netlib-derived models ($n \ge 2{,}500$).
  \item \emph{Batching, layers, and safeguards.} Fuse sequential rollouts inside compiled scans (\texttt{jax.lax.scan}), wrap \texttt{batch\_\allowbreak implicit\_\allowbreak solve} in compiled gradient steps, and prefer CPU thread batching (\texttt{backend="threads"}) on heterogeneous CPU batches versus GPU vectorization (\texttt{vmap}) on uniform \texttt{float32} batches. Audit \texttt{float32} solutions in \texttt{float64}, and screen potentially infeasible models with \texttt{Clarabel} or \texttt{SCS}.
\end{itemize}

\begin{landscape}
\addtolength{\footskip}{16pt}
\vspace*{-14pt}
\subsection{Solver Catalog}
\label{app:solvers}
\vspace*{-6pt}
\captionsetup{font=scriptsize}
\setlength{\floatsep}{2pt}
\setlength{\intextsep}{2pt}
\setlength{\abovecaptionskip}{1.5pt}
\setlength{\belowcaptionskip}{1pt}

\begin{table}[H]
  \centering
  \setlength{\tabcolsep}{2.4pt}
  \renewcommand{\arraystretch}{0.80}
  \caption{Unconstrained \texttt{CompositeProblem} catalog (\emph{Lyr.}: Subsection~\ref{subsec:solver_layers} layers; $\varepsilon_{\mathrm{opt}}$: stationarity, $\varepsilon_f$: objective gap, $\Delta_0$: initial gap, $d_0$: initial distance, $\mu$: strong convexity; $m>0$ in $\sqrt{mM}$ bounds; $(m, M)/M$: nonconvex/convex curvature input; PP: proximal point, \texttt{R-AIPP}: Restarted Adaptive Inexact PP, FBE: forward--backward envelope, \texttt{bb}: Barzilai--Borwein; \texttt{ECG}: Exact Composite Gradient; \texttt{ACACG}/\texttt{NCFISTA} are public API/tested, not benchmarked in Section~\ref{sec:benchmarks}).}
  \label{tab:solvers_unconstrained}
  \scriptsize
  \begin{tabularx}{\linewidth}{@{} l l l l l >{\raggedright\arraybackslash}X l @{}}
    \toprule
    \textbf{Solver} & \textbf{Lyr.} & \textbf{Curv.} & \textbf{Nonconvex Bound ($\varepsilon_{\mathrm{opt}}$)} & \textbf{Convex / Special Rate} & \textbf{Algorithmic Mechanism} & \textbf{Ref.} \\
    \midrule
    \texttt{APD} & L2/3 & None & $\tilde{\mathcal{O}}(\sqrt{m M}\Delta_0/\varepsilon_{\mathrm{opt}}^2)$ & $\tilde{\mathcal{O}}(\sqrt{M}\min\{\sqrt{\Delta_0}/\varepsilon_{\mathrm{opt}},\, \sqrt{d_0/\varepsilon_{\mathrm{opt}}}\})$ & Parameter-free PP (\texttt{PF.APD}+\texttt{PF.ACG}), adaptive $\hat{m}_k$ & \cite{kong2024spectrahedron} \\
    \texttt{AIPP} & L2/3 & Opt.\ $m$ & $\tilde{\mathcal{O}}(\sqrt{m M}\Delta_0/\varepsilon_{\mathrm{opt}}^2)$ & $\tilde{\mathcal{O}}(\sqrt{M d_0/\varepsilon_{\mathrm{opt}}})$ ($m{=}0$) & Adaptive inexact PP (\texttt{R-AIPP}) w/ ACG inner solver & \cite{kong2019qp,kong2020efficient} \\
    \texttt{ACACG} & L2 & Opt.\ $M$ & Adaptive avg.\ curv. & $\mathcal{O}(\sqrt{M}d_0/\sqrt{\varepsilon_f})$ & Average-curvature ACG (\texttt{AC-ACG}) & \cite{liang2021average} \\
    \texttt{AdapFISTA} & L2 & None & $\tilde{\mathcal{O}}(\sqrt{m M}\Delta_0/\varepsilon_{\mathrm{opt}}^2)$ & $\mathcal{O}(\sqrt{M}d_0/\sqrt{\varepsilon_f})$ & Parameter-free FISTA-type accelerated gradient & \cite{liang2022fista} \\
    \texttt{NCFISTA} & L2 & $(m, M)$/$M$ & $\mathcal{O}(\sqrt{m M}\Delta_0/\varepsilon_{\mathrm{opt}}^2)$ & $\mathcal{O}(\sqrt{M}d_0/\sqrt{\varepsilon_f})$ & Known-curvature nonconvex FISTA (\texttt{NC-FISTA}) & \cite{liang2022fista} \\
    \texttt{AdapAPG} & L2 & None (opt.\ $\mu$) & Backtracking / relax. & $\mathcal{O}(\sqrt{M/\mu}\log(1/\varepsilon_f))$ / $\mathcal{O}(\sqrt{M}d_0/\sqrt{\varepsilon_f})$ & Adaptive APG w/ restart and local Lipschitz & \cite{lin2014adaptive} \\
    \texttt{UPFAG} & L2 & None & $\mathcal{O}(M\Delta_0/\varepsilon_{\mathrm{opt}}^2)$ & $\mathcal{O}(\sqrt{M} d_0/\sqrt{\varepsilon_f})$ & Dual cvx/NC line search (\texttt{monotonic} or \texttt{bb}) & \cite{ghadimi2019generalized} \\
    \texttt{AG} & L2 & Opt.\ $M$ & $\mathcal{O}(M\Delta_0/\varepsilon_{\mathrm{opt}}^2)$ & $\mathcal{O}(\sqrt{M} d_0/\sqrt{\varepsilon_f})$ & Nonconvex accelerated gradient w/ extrapolation & \cite{ghadimi2016accelerated} \\
    \texttt{ECG} & L2 & None & $\mathcal{O}(M\Delta_0/\varepsilon_{\mathrm{opt}}^2)$ & $\mathcal{O}(M d_0/\varepsilon_{\mathrm{opt}})$ / $\mathcal{O}(M d_0^2/\varepsilon_f)$ & Composite proximal gradient w/ backtracking & \cite{beck2017first} \\
    \texttt{PANOC} & L2 & None & FBE backtracking & Local $R$-linear (L-BFGS) & Forward--backward envelope + L-BFGS directions & \cite{stella2017simple,themelis2018forward,pas2022alpaqa} \\
    \bottomrule
  \end{tabularx}
\end{table}

\vspace*{2pt}
\begin{table}[H]
  \centering
  \setlength{\tabcolsep}{2.4pt}
  \renewcommand{\arraystretch}{0.80}
  \caption{Structured solver catalog (\emph{Lyr.}: Subsection~\ref{subsec:solver_layers}; $\varepsilon_{\mathrm{opt}}$: stationarity, $\varepsilon_{\mathrm{feas}}$: feasibility, $\varepsilon = \min\{\varepsilon_{\mathrm{opt}},\varepsilon_{\mathrm{feas}}\}$, $\varepsilon_{\mathrm{gap}}$: ergodic gap; reg.: constraint regularity; LS: line search, SS-Newton: semismooth Newton, DP1: dampened proximal ADMM variant~1 of~\cite{kong2024dpadmm}, w-NC--C/NC--SC: weakly nonconvex--concave / nonconvex--strongly concave, erg./cvx.--conc.: ergodic / convex--concave; $(m_1,M_1),(m_2,M_2)$: lower/upper curvatures of $f_1, f_2^{\mathcal{V}}$ in~\eqref{eq:spectral}; $L, L_{xy}, \theta_{\mathrm{d}}, \theta$: Lipschitz, coupling, dual dampening, and over-relaxation; \texttt{nl\_iapial}/\texttt{aidal} specialize~\cite{kong2023nonlinear,kong2023alm} undampened/dampened schedules to linear-conic \texttt{CompositeProblem}; public aliases: \texttt{QPAPD}/\texttt{QPAIPP}/\texttt{DPADMM}).}
  \label{tab:solvers_structured}
  \scriptsize
  \begin{tabularx}{\linewidth}{@{} l@{\hspace{5.5pt}} l l@{\hspace{6pt}} l l >{\raggedright\arraybackslash}X l @{}}
    \toprule
    \textbf{Solver} & \textbf{Lyr.} & \textbf{Curv.} & \textbf{Nonconvex / General Bound} & \textbf{Convex / Special Rate} & \textbf{Algorithmic Mechanism} & \textbf{Ref.} \\
    \midrule
    \multicolumn{7}{@{}l}{\textbf{Set- and Cone-Constrained \texttt{CompositeProblem} (\texttt{IALM} provides preset constructors \texttt{ialm}, \texttt{nl\_iapial}, \texttt{aidal}, \texttt{panoc\_alm})}} \\
    \texttt{IALM} & L1--3 & None (\texttt{APD}) & $\tilde{\mathcal{O}}(\varepsilon^{-3})$ ($\tilde{\mathcal{O}}(\varepsilon^{-2.5})$ reg.) & Faster w/ warm mult. & Dampened ALM ($\bar{p}_{s+1}=(1-\theta_{\mathrm{d}})\hat{p}$) w/ \texttt{APD}/\texttt{AIPP}/\texttt{PANOC} & \cite{kong2023alm,kong2023nonlinear} \\
    \texttt{IAIPAL} & L1--3 & Opt.\ $(m, M)$ & $\tilde{\mathcal{O}}(\varepsilon^{-3})$ ($\tilde{\mathcal{O}}(\varepsilon^{-2.5})$ reg.) & Tight QP/conic tracking & Inner-accelerated inexact ALM ($1$ ACG / outer iter) & \cite{kong2023alm} \\
    \texttt{SProxALM} & L2 & Opt.\ $(L,\|\mathcal{A}\|)$ & $\mathcal{O}(\varepsilon^{-2})$ (lin.\ constr., polyh./box) & Single-loop primal--dual & Single-loop smoothed ALM w/ anchor $z_k$ & \cite{zhang2020proximal} \\
    \texttt{QP-APD} & L1--3 & None & $\tilde{\mathcal{O}}(\varepsilon^{-3})$ & $\tilde{\mathcal{O}}(\varepsilon^{-1.5})$ (feas.\ start) & Pure quadratic penalty solved via \texttt{APD} stages & \cite{kong2024spectrahedron} \\
    \texttt{QP-AIPP} & L1--3 & Opt.\ $m$ & $\tilde{\mathcal{O}}(\varepsilon^{-3})$ & Penalty + \texttt{AIPP} & Pure quadratic penalty solved via \texttt{R-AIPP} stages & \cite{kong2019qp,kong2020efficient} \\
    \texttt{QPALM} & L1--3 & None (exact $H$) & Local $R$-linear (box/lin.\ NC QP) & Exact LS + SS-Newton & Prox.\ ALM w/ SS-Newton (\texttt{dense}/\texttt{qdldl\_ffi}; box/lin.\ only, no inertia repair) & \cite{hermans2022qpalm} \\
    \addlinespace[2.5pt]
    \multicolumn{7}{@{}l}{\textbf{Matrix \texttt{SpectralProblem}}} \\
    \texttt{DAICG} & L2/3 & $(m_1,m_2,M_1,M_2)$ & $\tilde{\mathcal{O}}(\varepsilon_{\mathrm{opt}}^{-2})$ ($1$ SVD/outer) & SVD-free 1D inner ACG & Outer FISTA + redistr.\ + 1D spectral ACG & \cite{kong2022spectral} \\
    \texttt{IAICG} & L2/3 & $(m_1,m_2,M_1,M_2)$ & $\tilde{\mathcal{O}}(\varepsilon_{\mathrm{opt}}^{-2})$ ($1$ SVD/outer) & SVD-free 1D inner ACG & Inexact ACG via spectral trace reduction & \cite{kong2022spectral} \\
    \addlinespace[3.0pt]
    \multicolumn{7}{@{}l}{\textbf{Multi-Block \texttt{BlockProblem}}} \\
    \texttt{ADMM} & L2 & Opt.\ $\rho$ & Cyclic Gauss--Seidel & Ergodic/linear convex & Linearized multi-block ADMM w/ balancing & \cite{boyd2011distributed} \\
    \texttt{DP.ADMM} & L1--3 & Opt.\ $(m, M)$ & $\tilde{\mathcal{O}}(\varepsilon^{-3})$ & Rank-deficient coupling & Dampened multi-block prox.\ ADMM (\texttt{DP1}) & \cite{kong2024dpadmm} \\
    \texttt{PAdaptADMM} & L1--3 & Opt.\ $(m, M)$ & $\tilde{\mathcal{O}}(\varepsilon^{-3})$ & Parallel Jacobi blocks & Parallel adaptive $\tau$-bisection multi-block ADMM & \cite{maia2026dqp} \\
    \addlinespace[3.0pt]
    \multicolumn{7}{@{}l}{\textbf{Saddle-Point \texttt{MinMaxProblem}}} \\
    \texttt{PDHG} & L2 & Opt.\ $(L_{xy}, \theta)$ & Empirical NC--C & $\mathcal{O}(1/\varepsilon_{\mathrm{gap}})$ (erg., cvx.--conc.) & Over-relaxed Chambolle--Pock PD splitting & \cite{chambolle2011first} \\
    \texttt{ExtraGradient} & L2 & Opt.\ $L$ & Adaptive line search & $\mathcal{O}(1/\varepsilon_{\mathrm{gap}})$ (erg., cvx.--conc.) & Adaptive Mirror-Prox w/ local Lipschitz checks & \cite{nemirovski2004prox} \\
    \texttt{ProxPointMinMax} & L2/3 & Weak conv.\ $m_x$ & $\tilde{\mathcal{O}}(\varepsilon_{\mathrm{opt}}^{-4})$ w-NC--C; $\tilde{\mathcal{O}}(\varepsilon_{\mathrm{opt}}^{-2})$ NC--SC & Tight minimax stationarity & Outer prox.\ anchor + \texttt{ExtraGradient} ($\tilde{\mathcal{O}}(\varepsilon_{\mathrm{opt}}^{-3})$ w/ \texttt{ACG}~\cite{kong2021minmax}) & \cite{kong2021minmax} \\
    \bottomrule
  \end{tabularx}
\end{table}
\end{landscape}

\section{Experimental Protocol and Benchmark Formulations}
\label{app:exp_specs}

This appendix presents the experimental protocol, residual audits, technical diagnostics, and canonical problem formulations for Sections~\ref{sec:xla} and~\ref{sec:benchmarks}. It contains three subsections. Subsection~\ref{app:exp_env} presents the hardware, software stack, and solver defaults, Subsection~\ref{app:exp_audits} presents post-hoc residual audits and suite diagnostics, while Subsection~\ref{app:formulations} presents the canonical benchmark problem formulations and instance specifications.

\subsection{Hardware, Software Stack, and Solver Defaults}
\label{app:exp_env}

All experiments ran on Ubuntu~20.04.5 LTS under Windows~11 WSL2, using an Intel Core i7-13700K CPU (16 physical cores across 8 performance and 8 efficiency cores, 24 hardware threads, and $15\text{\,GiB}$ of RAM) paired with an NVIDIA GeForce RTX~3060 GPU ($12\text{\,GiB}$ VRAM and $1/64$ native FP64-to-FP32 throughput). Steady-state in-process timings follow XLA warmup runs; double-precision GPU scaling on data-center accelerators with $1:2$ FP64/FP32 throughput and bare-metal Linux benchmarking are outside the scope of this study.

\paragraph{Threading and external solver dispatch.}
On this machine, the CPU thread pools for \proxax{} (\texttt{backend="threads"}) and threaded \texttt{OSQP} (\texttt{OSQP-t}) scale up to 24 hardware threads. On single-instance suites, XLA CPU, \texttt{Clarabel}, and \texttt{SCS} use their default multi-threaded library settings. On \texttt{batch\_vs\_clarabel} (Table~\ref{tab:batch_clarabel}) and \texttt{batch\_conic\_minmax} (Table~\ref{tab:gpu_batched}), \texttt{Clarabel} (and \texttt{SCS (direct)} in Table~\ref{tab:gpu_batched}) dispatches multi-instance batches ($B > 1$) through Python's \texttt{ThreadPoolExecutor} (default worker count in Table~\ref{tab:batch_clarabel}, up to $8$ workers in Table~\ref{tab:gpu_batched}; direct single-call execution at $B=1$) and constructs a fresh \texttt{DefaultSolver} per instance rather than calling \texttt{update\_q} to reuse symbolic structure (though interior-point numeric $LDL^\top$ factorizations still change at every iteration). Neither \proxax{} nor the \texttt{ThreadPoolExecutor} baselines pin per-worker BLAS, OpenMP, Rayon (\texttt{Clarabel}'s Rust thread pool), or XLA intra-op thread counts (e.g., \texttt{OMP\_NUM\_THREADS=1} or \texttt{Clarabel} \texttt{max\_threads=1}) during batched CPU runs, which may introduce thread oversubscription on multi-threaded external solvers. Cached \texttt{CVXPY} Disciplined Parametrized Programming (DPP) timings exclude canonicalization.

\paragraph{Timing repeats and summary statistics.}
Steady-state timings take $5\text{--}7$ post-warmup repeats in Table~\ref{tab:xla_ablation}, $2\text{--}5$ repeats on timed external suites (including $2$ on sparse \texttt{BCOO} and $5$ on higher-variance suites such as \texttt{alpaqa} and \texttt{mpc\_rollout}), and single post-warmup runs on deterministic oracle sweeps. Reporting post-warmup minimums filters isolated WSL2 scheduling and garbage-collection spikes, while higher-variance tables additionally report medians (Tables~\ref{tab:ext_nonconvex_prox}, \ref{tab:alpaqa_batch}, \ref{tab:mpc_rollout}, and~\ref{tab:gpu_mpax}) and interquartile ranges (Tables~\ref{tab:ext_nonconvex_prox} and~\ref{tab:alpaqa_batch}).

\paragraph{Precision, caps, and reproduction.}
Literature replications (Tables~\ref{tab:lit_rep_1a}--\ref{tab:lit_rep_2c}) and internal oracle suites (Table~\ref{tab:sum_internal}) use JAX's default \texttt{float32} precision for oracle-count comparisons at tolerances $\ge 10^{-5}$, alongside the \texttt{float32} GPU sweeps in Tables~\ref{tab:gpu_batched}--\ref{tab:gpu_padapt}. All timed external CPU suites enforce \texttt{float64} via \texttt{JAX\_\allowbreak ENABLE\_\allowbreak X64=1}. Table~\ref{tab:software_stack} lists exact versions and stopping settings. Suite caps are $10\text{\,s}$ on Maros--M\'esz\'aros medium/large and \texttt{DenseQP}, $15\text{--}20\text{\,s}$ on external CPU suites, $60\text{\,s}$ on distributed QPs, $\texttt{max\_iters}=10{,}000$ on min--max games, and $\texttt{max\_iters}=2{,}000$ on MPC rollouts. All suites reproduce via \texttt{python -m benchmarks.\allowbreak papers.\allowbreak reproduce\_\allowbreak mpc}, \texttt{xla\_\allowbreak jit\_\allowbreak ablation.py}, \texttt{benchmarks.\allowbreak internal.\allowbreak run\_\allowbreak all}, and \texttt{benchmarks.\allowbreak external} modules.

\begin{table}[htb]
  \centering
  \caption{Software stack versions and solver tolerance configurations used in Section~\ref{sec:benchmarks} and Appendix~\ref{app:tables}.}
  \label{tab:software_stack}
  \footnotesize
  \setlength{\tabcolsep}{3.5pt}
  \renewcommand{\arraystretch}{1.06}
  \begin{tabularx}{\textwidth}{@{} l l >{\raggedright\arraybackslash}X @{}}
    \toprule
    \textbf{Component / Solver} & \textbf{Version} & \textbf{Configuration / Stopping Criteria} \\
    \midrule
    \proxax{} & \texttt{0.4.3} & Default unscaled $\ell_2$ KKT norm ($\texttt{rel\_opt\_tol}=\texttt{rel\_feas\_tol}=0.0$), Ruiz $10\times[10^{-4},10^4]$, implicit damping $\delta=10^{-6}$ \\
    \rowrule
    \texttt{Python} / \texttt{JAX} / \texttt{Optax} & \texttt{3.12.16} / \texttt{0.12.0.1} / \texttt{0.2.9} & Core runtime dependencies; \texttt{JAX\_ENABLE\_X64=1} (\texttt{float64} default; \texttt{float32} where noted) \\
    \rowrule
    \texttt{NumPy} / \texttt{SciPy} & \texttt{2.5.4} / \texttt{1.18.1} & Host array reference checks and CPU post-hoc $\ell_2$ residual verification \\
    \rowrule
    \texttt{Clarabel} / \texttt{CVXPY} & \texttt{0.11.1} / \texttt{1.9.3} & Direct CSC/conic API with $\texttt{tol\_gap\_abs}=\texttt{tol\_gap\_rel}=\texttt{tol\_feas}=\texttt{tol}$ ($\ell_\infty$ residuals; \textbf{CVXPY} in Tables~\ref{tab:ext_cpu_1a} and~\ref{tab:ext_cpu_2b} dispatches \texttt{SCS} at $\texttt{eps}=\text{tol}$; cached DPP sweeps) \\
    \rowrule
    \texttt{SCS} & \texttt{3.3.1} & Indirect/direct splitting with $\texttt{eps\_abs}=\texttt{eps\_rel}=\texttt{tol}$ \\
    \rowrule
    \texttt{OSQP} & \texttt{1.1.3} & $\texttt{eps\_abs}=\texttt{eps\_rel}=10^{-6}$ ($\ell_\infty$), polishing enabled, $\texttt{max\_iter}=100{,}000$ \\
    \rowrule
    \texttt{qpalm} (\CC{}) & \texttt{1.3.0} & Default \texttt{qpalm}: $\texttt{eps\_abs}=\texttt{tol}$, $\texttt{eps\_rel}=10^{-6}$ ($\ell_\infty$); $\texttt{eps\_rel}=0$ on the 23-QP parity check (Subsection~\ref{app:exp_audits}) and 80-QP extended audit (Table~\ref{tab:mm_audit_summary}, Subsection~\ref{app:exp_audits}) \\
    \rowrule
    \texttt{alpaqa} & \texttt{0.0.1} & Latest non-prerelease PyPI version evaluated via persistent in-process Python \texttt{f}/\texttt{grad\_f} callbacks at suite \texttt{tol} (\texttt{1.0} prereleases add \CC{}/CasADi codegen) \\
    \rowrule
    \texttt{JAXopt} / \texttt{Optax} (base.) & \texttt{0.8.5} / \texttt{0.2.9} & \texttt{JAXopt} layers (\texttt{BoxOSQP}, acc.\ PG) matching \texttt{tol}; \texttt{Optax GDA} checks projected-gradient residual $\sqrt{\|r_x\|_2^2+\|r_y\|_2^2}\le\text{tol}$ inside \texttt{while\_loop} (Tables~\ref{tab:ext_cpu_2a}, \ref{tab:gpu_minmax}); \texttt{Optax PG} runs $2{,}000$ fixed steps (Table~\ref{tab:ext_nonconvex_prox}) \\
    \rowrule
    \texttt{cvxpylayers} & \texttt{1.2.0} & Differentiable conic program solver (\texttt{diffcp}) / \texttt{SCS} backend matching target VJP tolerance $\texttt{tol}=10^{-6}$ \\
    \rowrule
    \texttt{MPAX} & \texttt{0.2.4} & \texttt{raPDHG} tested under $\texttt{eps\_rel}\in\{10^{-4}, 10^{-7}\}$ (Table~\ref{tab:gpu_mpax}) \\
    \bottomrule
  \end{tabularx}
\end{table}

\subsection{Residual Audits and Suite Diagnostics}
\label{app:exp_audits}

\paragraph{Cross-suite archive verification.}
Unlike \texttt{prob.evaluate\_residuals} (which checks the solver-returned witness $\hat{v}$), independent post-hoc \texttt{float64} audits recompute unscaled $\ell_2$ KKT stationarity and primal feasibility directly from returned primal--dual iterates $(\hat{x}, \hat{p})$ and raw problem data (without trusting solver-reported \texttt{sol.subgrad} or \texttt{sol.stats}): for convex $h$, stationarity uses the unit-stepsize proximal-gradient residual $r_{\mathrm{opt}}^{\mathrm{audit}} := \norm{\hat{x} - \prox_h(\hat{x} - (\nabla f(\hat{x}) + \mathcal{A}^*(\hat{p})))}_2$ (or its two-block saddle counterpart on \texttt{SaddleQP} and \texttt{BoxIneqQP}) alongside Euclidean primal violation $\sqrt{\dist(\mathcal{A}\hat{x}, \mathcal{C})^2 + \dist(\hat{x}, \dom h)^2}$ (with dual-cone projection of $\hat{p}$ where inequality multipliers apply; complementarity holds internally via Moreau refinement---guaranteeing $\norm{\mathcal{A}\hat{x} - \Pi_{\mathcal{C}}(\mathcal{A}\hat{x} + \hat{p})}_2 \le 2\varepsilon_{\mathrm{feas}}$ per Section~\ref{sec:background}---rather than being separately recomputed from $(\hat{x}, \hat{p})$ by the audit script), while discontinuous nonconvex $\ell_0$/cardinality regularizers (Table~\ref{tab:ext_nonconvex_prox}) are audited via active-support gradients (\textbf{SuppGrad}) together with Proposition~\ref{prop:refine}'s $L$-stationarity bound (Remark~\ref{rem:discont_sparsity}). Audits cover all $138$ converged external solver--instance pairs, including extra variants omitted from Appendix~\ref{app:tables}, together with all $1{,}361$ \texttt{SaddleQP} and $337$ \texttt{BoxIneqQP} \texttt{float32} GPU runs. Every run meets its target KKT tolerance, with all GPU batches certifying within $9.64\times 10^{-5}$ in \texttt{float64}.

\paragraph{Maros--M\'esz\'aros tolerance parity.}
On all $23$ medium QPs at $\text{tol}=10^{-6}$, both \proxax{} \texttt{QPALM (FFI)} and \texttt{Clarabel} satisfy strict unscaled $10^{-6}$ residuals across all $23/23$ instances, reaching worst-case stationarity and feasibility of $6.05\times 10^{-7}$ and $9.67\times 10^{-7}$ for \texttt{QPALM (FFI)} and $6.77\times 10^{-7}$ and $1.47\times 10^{-7}$ for \texttt{Clarabel}. In a standalone parity run on the same 23 QPs, native \CC{} \texttt{qpalm} at default $\texttt{eps\_rel}=10^{-6}$ logs $1.83\text{\,ms}$ SGM versus $1.76\text{\,ms}$ in Table~\ref{tab:sum_sparse_mf} and triggers objective-scaled early stops up to $3.27$ unscaled stationarity on large-objective instances. Enforcing $\texttt{eps\_rel}=0$ raises SGM slightly to $1.89\text{\,ms}$ while tightening worst-case unscaled residuals to $4.12\times 10^{-7}$ stationarity and $5.16\times 10^{-7}$ feasibility.

\paragraph{JIT and sparse diagnostics.}
For Table~\ref{tab:xla_ablation} from \texttt{benchmarks/\allowbreak papers/\allowbreak xla\_\allowbreak jit\_\allowbreak ablation.py}, uncached \texttt{CVXPY} with \texttt{Clarabel} build plus solve takes $3.50\text{\,ms}$ at $n=64$, $32.92\text{\,ms}$ at $n=256$, and $165.19\text{\,ms}$ at $n=512$ on \texttt{BoxQP}. On \texttt{BoxQP} and \texttt{EqBoxQP}, $|\text{obj}_{\proxax{}} - \text{obj}_{\text{Clarabel}}| \in \allowbreak [7.7\times 10^{-9},\allowbreak 1.8\times 10^{-5}]$. On \texttt{FFTDeblur}, matrix-free \texttt{JAXopt} matches \proxax{} \texttt{PANOC} objectives at $1.305768$ and $5.247149$ with residuals at most $8.06\times 10^{-6}$. On \texttt{QPLayer} using \texttt{PANOC-ALM} and \texttt{gmres}, eager and compiled \texttt{jax.\allowbreak value\_\allowbreak and\_\allowbreak grad} agree to $6.40\times 10^{-15}$ relative error. In Table~\ref{tab:ext_nonconvex_prox}, \texttt{PANOC} lands in higher-objective discrete basins on \texttt{L0Reg} than \texttt{AdapAPG} and \texttt{ECG}, while all \proxax{} runs certify $\ell_2$ stationarity and active-support gradient within $9.82\times 10^{-6}$.

\paragraph{Extended Maros--M\'esz\'aros screening.}
Of $138$ repository \texttt{.SIF} models screened for Table~\ref{tab:mm_audit_summary}, one model (\texttt{QFORPLAN}) fails strict fixed-width MPS parsing and $11$ exceed the $n \le 10{,}200$ compilation bound (spanning \texttt{DTOC3} at $n=14{,}999$ through \texttt{BOYD2} at $n=93{,}263$), leaving $126$ parseable models ($46$ core and $80$ extended QPs). Under uniform sparse \texttt{QPALM} with Ruiz scaling (\texttt{FFI+Ruiz}), \proxax{} solves $44/46$ core QPs (with \texttt{CVXQP1\_M} and \texttt{CVXQP3\_M} reaching the $10\text{\,s}$ limit under the scalar tolerance tightening of Subsection~\ref{app:sharp_bits}) plus $46/80$ extended QPs at worst-case unscaled residuals of $8.32\times 10^{-7}$ stationarity and $9.99\times 10^{-7}$ feasibility (including \texttt{AUG3D*}, \texttt{STADAT2/3}, \texttt{LISWET1--8/10/11}, and \texttt{CONT-101}).

Among the $34$ non-converged extended models, $23$ reach the time limit on stiff Netlib, \texttt{QSHIP*}, and \texttt{CVXQP*\_L} instances because each Newton step refactors from scratch, and $7$ reach the $1{,}000$-iteration outer cap (including \texttt{YAO} and \texttt{LISWET9/12} near $1.2\times 10^{-6}$ feasibility). The remaining four failures consist of $3$ non-finite runs (\texttt{QSCSD1/6} and \texttt{QSHIP12S}) caused by pivot clamping without dynamic inertia repair, plus $1$ out-of-memory failure on \texttt{EXDATA}, where automatic Hessian tracing (\texttt{jax.hessian}) over sparse \texttt{BCOO} with $\mathrm{nnz}(Q)=2.25\text{M}$ allocates a $108.1\text{\,GB}$ compiler buffer.

\subsection{Canonical Benchmark Formulations}
\label{app:formulations}

All benchmark suites in Sections~\ref{sec:xla} and~\ref{sec:benchmarks} instantiate twelve canonical templates below, with suite dimensions, domains, curvature parameters, and random seeds summarized in Table~\ref{tab:bench_specs}; exact matrix generators are provided in the public repository under \texttt{benchmarks/}. Throughout, $\mathcal{S}_n := \{X \in \mathbb{S}_+^n : \Tr(X) = 1\}$ denotes the spectrahedron, $\Delta_n := \{x \in \R_+^n : \mathbf{1}^\top x = 1\}$ the unit simplex, $\mathbb{B}_2(r) := \{x \in \R^n : \norm{x}_2 \le r\}$ the Euclidean ball of radius $r$ (with unit ball $\mathbb{B}_2 := \mathbb{B}_2(1)$), $\mathcal{F}_k^n := \{X \in \mathbb{S}^n : 0 \preceq X \preceq I,\, \Tr(X) = k\}$ the $k$-Fantope, $\mathcal{K}_{\mathrm{soc}}^n := \{(t, w) \in \R \times \R^{n-1} : \norm{w}_2 \le t\}$ the second-order cone, $\mathcal{K}_{\mathrm{exp}} := \{(u_1, u_2, u_3) \in \R^3 : u_2 > 0,\, u_2 e^{u_1/u_2} \le u_3\} \cup \{(u_1, 0, u_3) : u_1 \le 0,\, u_3 \ge 0\}$ the 3D exponential cone, and $\mathcal{P}_\Omega : \R^{m\times n} \to \R^{m\times n}$ the entrywise mask onto observed entries $\Omega$.

\paragraph{Quadratic, linear-inverse, and logistic templates.}
Standard, conic, factor-model, sparse, and nonconvex QPs, linear inverse/deconvolution/Lasso/OSCAR problems, and regularized logistic regression tasks take the forms
\begin{align}
  \texttt{QP}: \qquad & \min_{x \in \mathcal{D}} \;\frac{1}{2} x^\top Q x + c^\top x \quad\text{s.t.}\quad A x \in \mathcal{C},
  \label{eq:form_qp} \\[2pt]
  \texttt{LinInv}: \qquad & \min_{x \in \mathcal{D}} \;\frac{1}{2}\norm{\mathcal{B}(x) - y}_2^2 + r(x) \quad\text{s.t.}\quad C x = d,
  \label{eq:form_lasso} \\[2pt]
  \texttt{LogReg}: \qquad & \min_{x \in \mathcal{D}} \;\frac{1}{N}\sum_{i=1}^N \log\!\left(1 + e^{-y_i a_i^\top x}\right) + r(x) \quad\text{s.t.}\quad C x \in \mathcal{C},
  \label{eq:form_logreg}
\end{align}
where linear constraints are omitted on unconstrained suites and $A \in \R^{N\times n}$ denotes the row-stacked feature matrix with rows $a_i^\top$ and binary labels $y_i \in \{-1, +1\}$ in~\eqref{eq:form_logreg}. In~\eqref{eq:form_qp}, \texttt{FactorQP} sets $Q = F F^\top + I$ matrix-free via $F \in \R^{n\times 20}$, \texttt{sparse\_qp} and the internal \texttt{Robust SOCP} task use diagonal $Q = \Diag(\omega)$, and \texttt{Maros--M\'esz\'aros}~\cite{maros1999repository} uses $\mathcal{D}=[l_x, u_x]$ and $\mathcal{C}=[l_c, u_c]$ with optional infinite bounds. In~\eqref{eq:form_lasso}, \texttt{FFTDeblur}, \texttt{circ\_\allowbreak lasso}, and \texttt{deblur\_\allowbreak 2d} apply 1D or 2D periodic convolution $\mathcal{B}$ via 1D/2D real FFTs (\texttt{rfft}/\texttt{rfft2}), with $r(x) = \lambda\|x\|_1$ for Lasso and deconvolution, $r(X) = \frac{\lambda}{2}(\|D_1 X\|_F^2 + \|D_2 X\|_F^2)$ using periodic finite differences $D_1, D_2$ for \texttt{deblur\_2d}, and $r(x) = \alpha\|x\|_1 + \beta\sum_{i<j}\max(|x_i|, |x_j|)$ for \texttt{OSCAR}.

\paragraph{Matrix, spectral, and exponential-cone templates.}
Matrix programs on $\mathcal{S}_n$, $\mathcal{F}_k^n$, and $\R^{m\times n}$ solve
\begin{align}
  & \begin{aligned}
    \texttt{Spec.\ QP}: &\; \min_{X \in \mathcal{S}_{10}} \;\frac{1}{2}\ip{X}{\tfrac{\kappa}{10} A X A^\top - 1.5 B X B^\top}_F + \ip{C}{X}_F, \\
    \texttt{$k$-Fantope}: &\; \min_{X \in \mathcal{F}_k^n} \;-\ip{\Sigma}{X}_F + \nu\sum_{i,j=1}^n \sqrt{X_{ij}^2 + \delta_0^2} \quad\text{s.t.}\quad \mathcal{A}(X) = b, \\
    \texttt{Spec.\ SDP}: &\; \min_{X \in \mathcal{S}_n} \;\frac{1}{2}\norm{X - M}_F^2 \quad\text{s.t.}\quad X_{11} + X_{22} = 0.5, \\
    \texttt{Nuclear MC}: &\; \min_{X \in \R^{m\times n}} \;\frac{1}{2}\norm{\mathcal{P}_\Omega(X - M)}_F^2 + \lambda\norm{X}_*,
  \end{aligned}
  \label{eq:form_matrix_sdp} \\[3pt]
  & \texttt{QSD}: \quad \min_{X \in \mathcal{S}_{20}} \;\frac{1}{2}\norm{\mathcal{A}(X) - b}_2^2 - \frac{\alpha}{2}\norm{X}_F^2,
  \label{eq:form_lit_qsd} \\[2pt]
  & \begin{aligned}
    \texttt{Spectral MC}:\; \min_{\norm{X}_F \le R} \; &\frac{1}{2}\norm{\mathcal{P}_\Omega(X - M)}_F^2 + \alpha\beta\Big(1 - e^{-\norm{X}_F^2/(2\theta)}\Big) \\
    &+ \mu\beta\sum_{i=1}^{\min(m,n)} \log\!\left(1 + \frac{\sigma_i(X)}{\theta}\right),
  \end{aligned}
  \label{eq:form_lit_specmc} \\[2pt]
  & \texttt{ExpCone}: \quad \min_{\{x_j \in \mathcal{K}_{\mathrm{exp}}\}_{j=1}^k} \;\sum_{j=1}^k \left(\frac{1}{2}\norm{x_j - v_j}_2^2 + c_j^\top x_j\right) \quad\text{s.t.}\quad x_{j,1} + x_{j,2} = 2 \;\;\forall j.
  \label{eq:form_expcone}
\end{align}
To satisfy Assumptions~(A3)--(A4) in~\eqref{eq:form_lit_specmc}~\cite{kong2022spectral}, \proxax{} splits the singular-value penalty into the $C^1$ remainder $f_2^{\mathcal{V}}(s) = \mu\beta\sum_i [\log(1 + |s_i|/\theta) - |s_i|/\theta]$, whose derivative vanishes at $s_i=0$, and the convex nonsmooth term $h^{\mathcal{V}}(s) = (\mu\beta/\theta)\norm{s}_1 + \iota_{\{\norm{s}_2 \le R\}}(s)$. In~\eqref{eq:form_matrix_sdp}, the internal \texttt{Spectrahedron SDP} omits the equality constraint at $n=3$; in~\eqref{eq:form_lit_qsd}, $\mathcal{A} : \mathbb{S}^{20} \to \R^k$ applies $k=10$ linear measurements as in~\cite[Section~6.1]{kong2024spectrahedron}.

\paragraph{Saddle-point, multi-block, and discontinuous sparsity templates.}
Min--max games, linearly coupled multi-block QPs, and discontinuous $\ell_0$/cardinality-constrained tasks take the forms
\begin{align}
  \texttt{MinMax}: \qquad & \min_{x \in \mathcal{D}_x} \max_{y \in \Delta_m} \;\frac{1}{2} x^\top Q_x x + x^\top K y - \frac{1}{2} y^\top Q_y y + c_x^\top x - c_y^\top y,
  \label{eq:form_minmax} \\[2pt]
  \texttt{MultiBlock}: \qquad & \min_{\{x_j \in \mathcal{D}_j\}_{j=1}^B} \;\sum_{j=1}^B \left(\frac{1}{2} x_j^\top Q_j x_j + c_j^\top x_j\right) \quad\text{s.t.}\quad \sum_{j=1}^B A_j x_j = b,
  \label{eq:form_multiblock} \\[2pt]
  \texttt{SparseL0}: \qquad & \min_{x \in \R^n} \;f(x) + r_0(x) \quad\text{s.t.}\quad A_{\mathrm{eq}} x = b_{\mathrm{eq}}.
  \label{eq:form_sparse_l0}
\end{align}
In~\eqref{eq:form_minmax}, \texttt{Matrix Game} sets $Q_x = Q_y = 0$, $c_x = c_y = 0$, and $\mathcal{D}_x = \Delta_n$; \texttt{Bilinear QP} ($n = m \in \{32, 128, 256\}$) and \texttt{SaddleQP} ($n = m = 64$, with $(c_x, c_y)$ varying across batch draws) take $Q_x, Q_y \succ 0$ and $\mathcal{D}_x = [-1,1]^n$; and \texttt{NC--C QP} takes $\mathcal{D}_x = [-1,1]^n$ and indefinite $Q_x$ with $Q_y = V^\top V + m_y I \succeq m_y I$. In~\eqref{eq:form_sparse_l0}, $r_0(x) = \lambda\norm{x}_0$ in \texttt{L0Reg} and $r_0(x) = \iota_{\{\norm{x}_0 \le K\}}(x)$ in \texttt{CardReg} and \texttt{CardPort}, with ridge loss $f(x) = \frac{1}{2}\norm{Ax-y}_2^2 + \frac{\mu}{2}\norm{x}_2^2$ on unconstrained \texttt{L0Reg}/\texttt{CardReg} and Markowitz quadratic $\frac{1}{2}x^\top \Sigma x - \bar{\mu}^\top x$ with $A_{\mathrm{eq}} \in \R^{3\times n}$ on \texttt{CardPort}.

\paragraph{Differentiable-layer and MPC rollout templates.}
Implicit-differentiation layers, 50-step training loops, and condensed 20-step linear-quadratic MPC rollouts optimize
\begin{align}
  \texttt{DiffLayer}: \; & x^*(q) = \operatorname*{argmin}_{x \in \mathcal{C}} \;\frac{1}{2} x^\top Q x + s\,q^\top x, \quad L(\theta) = \frac{1}{2B}\sum_{b=1}^B \norm{x^*(q_b + \theta) - x_{\mathrm{tgt}, b}}_2^2,
  \label{eq:form_diff_layers} \\[3pt]
  \texttt{MPC}: \qquad & \min_{u_0,\dots,u_{N-1} \in \R^4} \;\frac{1}{2} x_N^\top Q_f x_N + \frac{1}{2}\sum_{k=0}^{N-1} \left(x_k^\top Q x_k + u_k^\top R u_k\right)
  \label{eq:form_mpc} \\[-2pt]
  & \text{s.t.}\quad x_0 = \bar{x}_t, \quad x_{k+1} = A_d x_k + B_d u_k, \quad \norm{u_k}_\infty \le u_{\max}, \quad \norm{x_{k+1}}_\infty \le x_{\max}. \nonumber
\end{align}
In~\eqref{eq:form_diff_layers}, $s = -1$ on \texttt{simplex\_layer} and $s = +1$ on \texttt{qp\_layer} and \texttt{l2ball\_layer}; single-pass VJP benchmarks evaluate $L(\mathbf{0})$ with respect to $\{q_b\}$ whereas 50-step Adam loops optimize $\theta \in \R^n$ (Table~\ref{tab:xla_ablation}'s equality-constrained \texttt{QPLayer} differentiates jointly with respect to $(c, A, b)$). In~\eqref{eq:form_mpc}, $(A_d, B_d)$ is a 2-step RK2 discretization at $\Delta t = 0.1$ of a 6-mass coupled spring-damper chain with four actuated masses, $Q = I_{12}$, $R = 0.1 I_4$, and $Q_f = 5Q$; the state bound is omitted in \texttt{mpc\_box} and active in \texttt{mpc\_state}.

\begin{table}[!htb]
  \centering
  \vspace{-4pt}
  \caption{Summary of benchmark suite formulations, domains, dimensions, key parameters, and RNG seeds matching the executable generators under \texttt{benchmarks/}.}
  \label{tab:bench_specs}
  \fontsize{6.6}{7.5}\selectfont
  \setlength{\tabcolsep}{3.6pt}
  \renewcommand{\arraystretch}{0.86}
  \newcommand{\specrule}{\arrayrulecolor{black!15}\specialrule{0.3pt}{1.1pt}{1.1pt}\arrayrulecolor{black}}
  \begin{tabularx}{\textwidth}{@{} >{\raggedright\arraybackslash}p{3.00cm} >{\raggedright\arraybackslash}p{1.85cm} >{\raggedright\arraybackslash}p{2.65cm} >{\raggedright\arraybackslash}X l @{}}
    \toprule
    \textbf{Suite / Task} & \textbf{Eq.} & \textbf{Domain / Constr.} & \textbf{Dimensions \& Key Parameters} & \textbf{Seed} \\
    \midrule
    \texttt{BoxQP}, \texttt{EqBoxQP}, \texttt{50-Step} & \eqref{eq:form_qp} & $[-1,1]^n$; $Ax=b$ & $n \in \{64,256,512\}$; $(n,m)\in\{(64,16),(128,32)\}$; $Q \succ 0$ & 0, 1, 7 \\
    \specrule
    \texttt{FFTDeblur}, \texttt{circ\_lasso}, \texttt{deblur\_2d} & \eqref{eq:form_lasso} & $\R^n$ / $[0,1]^{s\times s}$ & $n \in \{1\text{k}\text{--}65.5\text{k}\}$ ($s \in \{32\text{--}256\}$); $\lambda \in \{10^{-2}, 0.02\}$ & 2, 19 \\
    \specrule
    \texttt{Spec.\ QP}, \texttt{Simplex QP}, \texttt{QSD} & \eqref{eq:form_qp}, \eqref{eq:form_matrix_sdp}--\eqref{eq:form_lit_qsd} & $\mathcal{S}_{10}, \Delta_{40}, \mathcal{S}_{20}$ & $\kappa \in \{10\text{--}500\}$ indef.; \texttt{QSD} ($k=10$ as in~\cite[Sec.\,6.1]{kong2024spectrahedron}), $(m,M)=(10^2,10^4)$ & \cite{kong2024spectrahedron} \\
    \specrule
    \texttt{Lin.\ QP}, \texttt{$k$-Fantope SPCA} & \eqref{eq:form_qp}, \eqref{eq:form_matrix_sdp} & $[0,1]^{24}, \mathcal{F}_2^8$; eq. & $m=4$ (indef.\ $Q$, $\operatorname{eig}(Q) \subset [-5,25]$); $\mathcal{A}:\mathbb{S}^8\!\to\!\R^2$, $\nu=0.05, \delta_0^2=10^{-4}$ & \cite{kong2023alm} \\
    \specrule
    \texttt{Spectral MC} & \eqref{eq:form_lit_specmc} & $\|X\|_F \le 1.5\|M\|_F$ & $20\times 20$; $p \in \{0.30,0.45,0.60,0.75\}$; $\alpha=0.05,\mu=0.2,\beta=1,\theta=0.5$ & \cite{kong2022spectral} \\
    \specrule
    \texttt{NC--C}, \texttt{Matrix}, \texttt{Bilinear} & \eqref{eq:form_minmax} & $([-1,1]^n/\Delta_n) \times \Delta_m$ & $n=m \in \{16,32,64,128,256\}$; $m_y \in \{0.05,0.2,0.5,1.0\}$ & 33, 101, 202 \\
    \specrule
    \texttt{3-Block}, \texttt{DQP}, \texttt{Sharing}, \texttt{Box-DQP} & \eqref{eq:form_multiblock} & $[-1,1]^{n_b}$ / $\|\cdot\|_1 \le 100$ & $B \in \{2\text{--}16\}$; $\operatorname{rank}(A_3)\in\{1,2,4,6\}$; \texttt{Box-DQP} $N_{\mathrm{b}}\le 32$ & 0, 77, \cite{kong2024dpadmm,maia2026dqp} \\
    \specrule
    \texttt{SOC Port.}, \texttt{ExpCone}, \texttt{SDP}, \texttt{Nuc.\ MC} & \eqref{eq:form_qp}, \eqref{eq:form_matrix_sdp}, \eqref{eq:form_expcone} & $\mathcal{K}_{\mathrm{soc}}^n$ ($Ax{=}b$), $\mathcal{K}_{\mathrm{exp}}^k,$ $\mathcal{S}_n, \R^{n\times n}$ & $n\in\{32,128,512\}$ ($m{=}2$ on \texttt{SOC}); $k\in\{1,16,64\}$; $n\in\{8,24,48\}$; $n\in\{16,32,48\}$ (rank-3) & 7, 11, 22, 55 \\
    \specrule
    \texttt{L0Reg}, \texttt{CardReg}, \texttt{CardPort} & \eqref{eq:form_sparse_l0} & $\R^n$; $A_{\mathrm{eq}}x=b_{\mathrm{eq}}$ & $(n,K)\in\{(200,15),(1000,25)\}$; $(100,10),(300,20)$ & 7, 11, 21, 22 \\
    \specrule
    \texttt{FactorQP}, \texttt{DenseQP}, \texttt{sparse\_qp} & \eqref{eq:form_qp} & $\R_+^n$; $Ax \le b$ & \texttt{FactorQP} ($r=20, m=20, n\le 3\text{k}$); \texttt{DenseQP} ($n\le 1.5\text{k}, m=20$); \texttt{sparse\_qp} ($1\%$-dense $A, n\le 4\text{k}$) & 1--3, 7--8, 42 \\
    \specrule
    \texttt{LogReg} (\texttt{Simplex}) / \texttt{sparse\_logreg} & \eqref{eq:form_logreg} & $\R_+^n$ ($\mathbf{1}^\top x{=}1$) / $\Delta_n$ / $[-1,1]^n, Cx\le d$ & Dense $A$ on \texttt{LogReg} ($n \in \{200,300,600,1\text{k}\}$; eq.\ in Table~\ref{tab:mf_factor}, $\Delta_n$ prox in Table~\ref{tab:batch_clarabel}); $1\%$-dense $A, C$ on \texttt{sparse\_logreg} ($n\le 4\text{k}$); $r(x)=0.005\|x\|_2^2$ & 4--6, 7, 42 \\
    \specrule
    \texttt{Maros--M\'esz\'aros} & \eqref{eq:form_qp} & $[l_x,u_x]$; $l_c \le Ax \le u_c$ & $126$ parseable \texttt{.SIF} models ($n \le 10{,}200$, $Q \succeq 0$) & \cite{maros1999repository} \\
    \specrule
    \texttt{QPLayer}, \texttt{diff\_vjp}, \texttt{diff\_adam} & \eqref{eq:form_diff_layers} & $\{Ax{=}b\}$ / $\{Ax{\le}b\}$ / $\Delta_n$ / $\mathbb{B}_2$ & $n\in\{50,100\}$; eq.\ $m{=}16$ (\texttt{QPLayer}, Table~\ref{tab:xla_ablation}) or ineq.\ $m{=}25$ (Tables~\ref{tab:diff_vjp}--\ref{tab:diff_adam}); $B\in\{1,16,64,256\}$; $Q \succ 0$ & 11, 42 \\
    \specrule
    \texttt{alpaqa} NC QPs & \eqref{eq:form_qp} & $[0,1]^n$ / $\mathbb{B}_2(2)$; $Ax \le b$ & Indef.\ $Q$, $\operatorname{eig}(Q)\subset[-1,4]$ ($n\le 500, m\le 100$; varying $c$ across batches) & 42 \\
    \specrule
    GPU \texttt{BoxIneqQP} & \eqref{eq:form_qp} & $[-1,1]^n$; $Ax \le b$ & Convex $Q \succ 0$; $n=128, m=32, B \in \{1,16,64,256\}$ & 123 \\
    \specrule
    \texttt{GPU SOCP}, \texttt{SaddleQP} & \eqref{eq:form_qp}, \eqref{eq:form_minmax} & $\mathcal{K}_{\mathrm{soc}}^n$ ($Ax{=}b$); $[-1,1]^n\!\times\!\Delta_n$ & $n=m=64$ ($m_{\mathrm{eq}}{=}2$ on \texttt{SOCP}); $B \in \{1,16,64,256,1024\}$ (varying linear terms across batches) & 42, 101 \\
    \specrule
    \texttt{mpc\_box}, \texttt{mpc\_state} & \eqref{eq:form_mpc} & $\|u\|_\infty\le u_{\max},$ $\|x\|_\infty\le x_{\max}$ & $N\in\{10,20\}$, $20$ steps, $B\in\{1,16\}$; $u_{\max}\in\{0.5, 0.8\}$ (\texttt{box}/\texttt{state}), $x_{\max}=1.5$; Seed~7 draws $\bar{x}_0 \sim \mathrm{Unif}([-0.35, 0.35]^{12})$ & 7 \\
    \specrule
    Internal Composite \& Conic (14) & \eqref{eq:form_qp}--\eqref{eq:form_matrix_sdp}, \eqref{eq:form_expcone} & $\R^n, [0,u]^n, \mathcal{S}_n,$ $\mathcal{K}_{\mathrm{soc}}^8, \mathcal{K}_{\mathrm{exp}}$ & $n \in \{3\text{--}16\}$; 6 unc., 4 constr., 4 conic (\texttt{Lasso}, \texttt{OSCAR}, \texttt{LogReg}, \texttt{Port.}, \texttt{SDP}, \texttt{ExpCone}, \texttt{SOCP}) & 7, 11, 22, 42 \\
    \bottomrule
  \end{tabularx}
\end{table}

\clearpage
\section{Performance Profiles and Detailed Benchmark Tables}
\label{app:tables}

This appendix presents the 20 Dolan--Mor\'e~\cite{dolan2002benchmarking} profiles in Figures~\ref{fig:all_profiles_1}--\ref{fig:all_profiles_2}, 26 per-instance benchmark tables, and 1 aggregate 80-QP audit summary table in Tables~\ref{tab:lit_rep_1a}--\ref{tab:gpu_padapt} underlying Section~\ref{sec:benchmarks}. Tables~\ref{tab:lit_rep_1a}--\ref{tab:lit_rep_2c} report total evaluations $E_{\mathrm{tot}} = \text{smooth}+\text{grad}+\text{prox}$, whereas Panels~1--3 of Figure~\ref{fig:all_profiles_1} plot $E_{\mathrm{gp}} = \text{grad}+\text{prox}$ and omit smooth function evaluations. Per-instance tables for the 38 small and medium core Maros--M\'esz\'aros QPs, summarized in Tables~\ref{tab:sum_sparse_mf} and~\ref{tab:mm_audit_summary} and Panels~12--15, together with the 14 internal oracle tasks, summarized in Table~\ref{tab:sum_internal} and Panels~1--3, are archived in the public benchmark repository. Superscripts $(\cdot)^{\text{m}}$ and $(\cdot)^{\text{t}}$ mark \texttt{MAX\_ITER\_REACHED} and \texttt{TIME\_LIMIT\_REACHED} under the suite caps in Appendix~\ref{app:exp_specs}.

\begingroup
\makeatletter
\setlength{\@fpsep}{7pt}
\makeatother
\setlength{\floatsep}{5pt plus 1pt minus 1pt}
\setlength{\textfloatsep}{6pt plus 1pt minus 1pt}
\setlength{\intextsep}{5pt plus 1pt minus 1pt}
\setlength{\abovecaptionskip}{2pt}
\setlength{\belowcaptionskip}{1pt}
\renewcommand{\arraystretch}{0.95}

\begin{figure}[!htb]
  \centering
  \includegraphics[width=\textwidth,height=0.61\textheight,keepaspectratio]{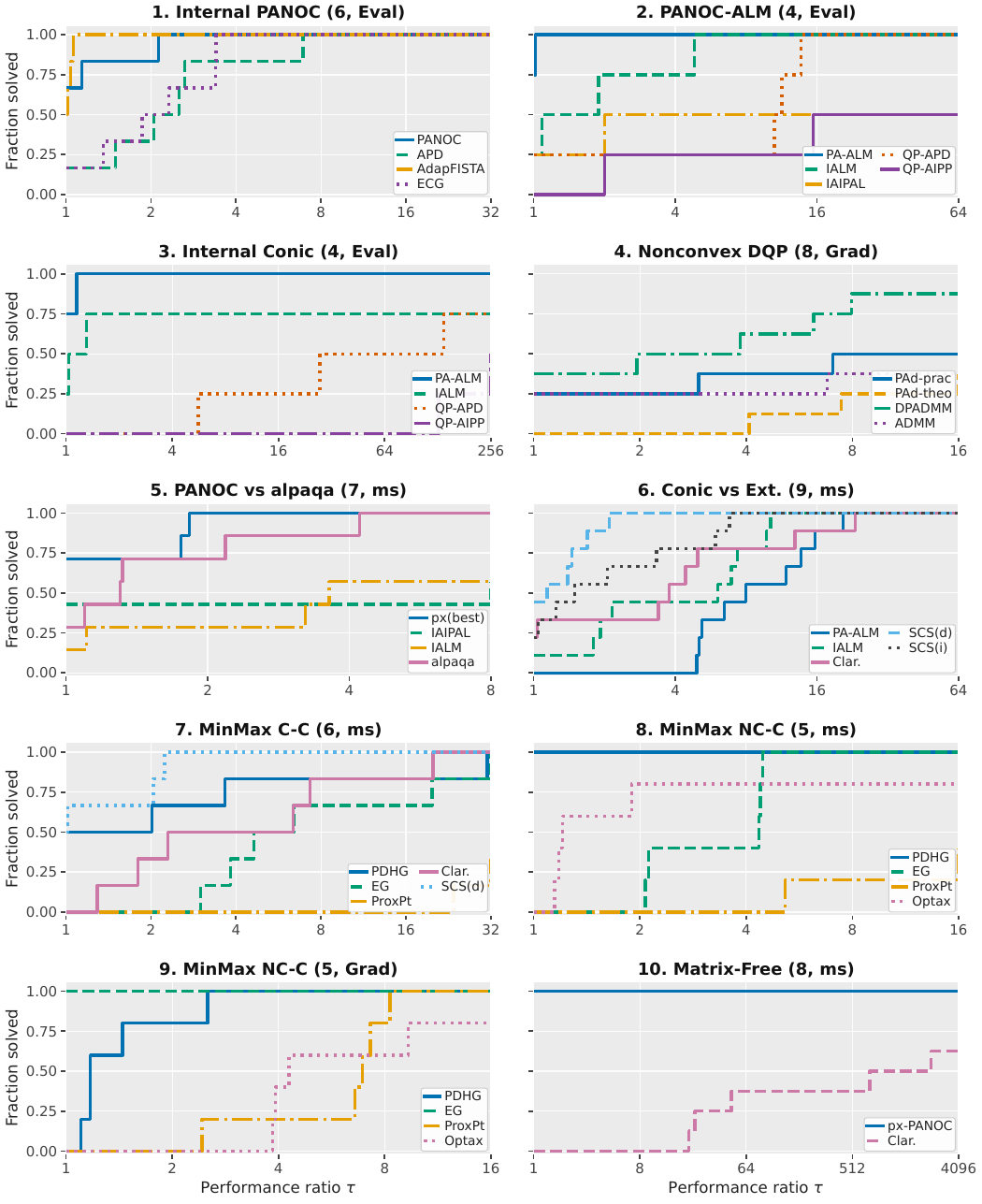}
  \caption{Dolan--Mor\'e performance profiles $\rho_s(\tau)$, Part~I (Panels~1--10). Axes plot oracle calls ($E_{\mathrm{gp}}$, Panels~1--3), gradients ($g$, Panels~4, 9), and wall time (\texttt{ms}, Panels~5--8, 10). Abbreviations: \texttt{PA-ALM} (\texttt{PANOC-ALM}), \texttt{PAd-prac}/\texttt{PAd-theo} (\texttt{PAdapt-prac}/\texttt{PAdapt-theo}), \texttt{DPADMM} (\texttt{DP.ADMM}), \texttt{EG} (\texttt{ExtraGradient}), and \texttt{ProxPt} (\texttt{ProxPointMinMax}). Right-border clipping maps only the first ratio above $x_{\max}$ to $x=x_{\max}$ (\texttt{QP-AIPP} Panel~3; \texttt{PAd-theo} Panel~4; \texttt{IAIPAL} Panel~5; \texttt{EG}/\texttt{ProxPt} Panel~7; \texttt{ProxPt} Panel~8); see tables below for full rates. Panel~5 (nonconvex QPs vs.\ \texttt{alpaqa}, Table~\ref{tab:alpaqa_single}) plots \texttt{px(best)} (\texttt{PANOC} on unconstrained box QPs and best of \texttt{IAIPAL}/\texttt{IALM} on constrained QPs) alongside constrained-only \texttt{IAIPAL}/\texttt{IALM} ($4/7$ rows).}
  \label{fig:all_profiles_1}
\end{figure}

\begin{figure}[p]
  \centering
  \includegraphics[width=\textwidth,height=0.79\textheight,keepaspectratio]{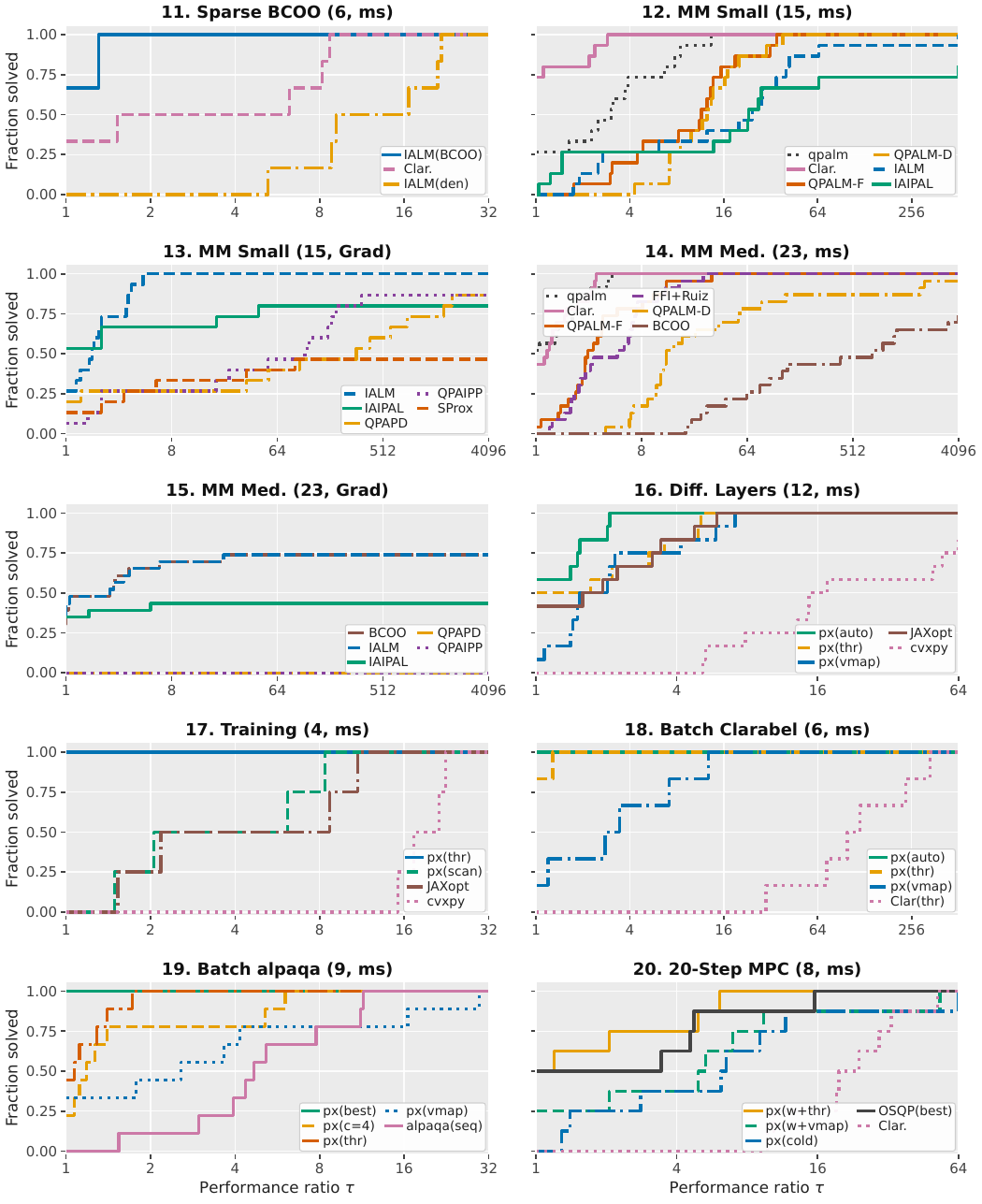}
  \caption{Dolan--Mor\'e performance profiles $\rho_s(\tau)$, Part~II (Panels~11--20). Axes plot gradients ($g$, Panels~13, 15) and wall time (\texttt{ms}, Panels~11--12, 14, 16--20). In Panels~12--15, \texttt{QPALM-F}, \texttt{QPALM-D}, and \texttt{FFI+Ruiz} denote unscaled \texttt{QPALM (FFI)}, dense \texttt{QPALM}, and Ruiz-scaled \texttt{QPALM (FFI+Ruiz)}; \texttt{BCOO} denotes sparse \texttt{IALM (BCOO)} (vs.\ dense \texttt{IALM}); and \texttt{SProx}, \texttt{QPAPD}, and \texttt{QPAIPP} abbreviate \texttt{SProxALM}, \texttt{QP-APD}, and \texttt{QP-AIPP}. Labels \texttt{px(...)} mark \proxax{} backends and warm/cold MPC modes; Panel~18's \texttt{Clar(thr)} plots dense \texttt{Clar.(d)} only, and Panel~19's \texttt{px(c=4)} falls back to $c=1$ on $B=1$ rows. Right-border clipping affects \texttt{IALM}/\texttt{IAIPAL} (Panel~12), \texttt{BCOO} (Panel~14), \texttt{cvxpy} (Panel~16), and \texttt{px(cold)} (Panel~20); see tables below for exact rates.}
  \label{fig:all_profiles_2}
\end{figure}

\begin{table}[htb]
\centering
\caption{Literature replication I-A: unconstrained curvature-free nonconvex QPs~\cite{kong2024spectrahedron} ($\text{opt\_tol}=10^{-4}$, \texttt{float32} CPU). Each solver reports smooth gradients ($g$) and total oracle evaluations ($E_{\mathrm{tot}}=\text{smooth}+\text{grad}+\text{prox}$); bold marks fewest total evaluations per row.}
\label{tab:lit_rep_1a}
\scriptsize
\setlength{\tabcolsep}{4.0pt}
\begin{tabular}{@{}l r r r r r r r r r r@{}}
\toprule
Instance & \multicolumn{2}{c}{\textbf{APD}} & \multicolumn{2}{c}{\textbf{AdapAPG}} & \multicolumn{2}{c}{\textbf{PANOC}} & \multicolumn{2}{c}{\textbf{AIPP}} & \multicolumn{2}{c}{\textbf{AG}} \\
\cmidrule(lr){2-3}\cmidrule(lr){4-5}\cmidrule(lr){6-7}\cmidrule(lr){8-9}\cmidrule(lr){10-11}
 & $g$ & $E_{\mathrm{tot}}$ & $g$ & $E_{\mathrm{tot}}$ & $g$ & $E_{\mathrm{tot}}$ & $g$ & $E_{\mathrm{tot}}$ & $g$ & $E_{\mathrm{tot}}$ \\
\midrule
Spec.\ QP ($10\times 10$), $\kappa=10$ & 24 & 82 & 16 & \textbf{48} & 22 & 66 & 25 & 98 & 20 & 69 \\
Spec.\ QP ($10\times 10$), $\kappa=40$ & 33 & 110 & 29 & 90 & 30 & 90 & 53 & 210 & 24 & \textbf{83} \\
Spec.\ QP ($10\times 10$), $\kappa=100$ & 52 & 168 & 49 & \textbf{154} & 50 & 156 & 49 & 194 & 60 & 213 \\
Spec.\ QP ($10\times 10$), $\kappa=250$ & 229 & 718 & 111 & 346 & 79 & \textbf{245} & 85 & 340 & 80 & 281 \\
Spec.\ QP ($10\times 10$), $\kappa=500$ & 207 & 644 & 83 & \textbf{268} & 129 & 397 & 94 & 384 & 326 & 1,150 \\
\midrule
Simplex QP ($n=40$), $\kappa=10$ & 95 & 306 & 72 & 232 & 64 & \textbf{196} & 119 & 478 & 72 & 255 \\
Simplex QP ($n=40$), $\kappa=40$ & 105 & 338 & 157 & 500 & 103 & \textbf{317} & 178 & 718 & 166 & 588 \\
Simplex QP ($n=40$), $\kappa=100$ & 187 & 590 & 143 & \textbf{466} & 175 & 537 & 381 & 1,534 & 412 & 1,453 \\
Simplex QP ($n=40$), $\kappa=250$ & 418 & 1,284 & 892 & 2,726 & 305 & \textbf{931} & 775 & 3,114 & 972 & 3,417 \\
Simplex QP ($n=40$), $\kappa=500$ & 2,052 & 6,188 & 432 & 1,358 & 349 & \textbf{1,065} & 1,145 & 4,596 & 2,058 & 7,220 \\
\bottomrule
\end{tabular}
\end{table}

\begin{table}[htb]
\centering
\caption{Literature replication I-B: constrained tolerance sweeps~\cite{kong2023alm} on \texttt{Lin.\ QP} ($n=24, m=4$) and $k$-Fantope SPCA ($8\times 8, k=2$) with $\text{opt\_tol}=\text{feas\_tol}=\varepsilon$ (\texttt{float32} CPU). Superscript $\text{m}$ marks \texttt{MAX\_ITER\_REACHED}; bold marks fewest converged evaluations ($E_{\mathrm{tot}}$) per row.}
\label{tab:lit_rep_1b}
\scriptsize
\setlength{\tabcolsep}{2.3pt}
\begin{tabular}{@{}l r r @{\hspace{6.5pt}} r r @{\hspace{6.5pt}} r r @{\hspace{6.5pt}} r r @{\hspace{6.5pt}} r r@{}}
\toprule
Instance & \multicolumn{2}{c}{\textbf{IALM (APD)}} & \multicolumn{2}{c}{\textbf{PANOC-ALM}} & \multicolumn{2}{c}{\textbf{SProxALM}} & \multicolumn{2}{c}{\textbf{QP-APD}} & \multicolumn{2}{c}{\textbf{QP-AIPP}} \\
\cmidrule(lr){2-3}\cmidrule(lr){4-5}\cmidrule(lr){6-7}\cmidrule(lr){8-9}\cmidrule(lr){10-11}
 & $g$ & $E_{\mathrm{tot}}$ & $g$ & $E_{\mathrm{tot}}$ & $g$ & $E_{\mathrm{tot}}$ & $g$ & $E_{\mathrm{tot}}$ & $g$ & $E_{\mathrm{tot}}$ \\
\midrule
Lin.\ QP, $\varepsilon=10^{-2}$ & 1,556 & 4,778 & 2,609 & 7,849 & 934 & \textbf{3,278} & 1,390 & 4,242 & 2,646 & 10,578 \\
Lin.\ QP, $\varepsilon=3\!\times\!10^{-3}$ & 2,170 & 6,631 & 3,026 & 9,102 & 1,130 & \textbf{3,964} & 3,339 & 10,106 & 8,190 & 32,752 \\
Lin.\ QP, $\varepsilon=10^{-3}$ & 2,992 & 9,104 & 3,323 & 9,993 & 1,402 & \textbf{4,916} & 25,052 & 75,311 & 17,291 & 69,155 \\
Lin.\ QP, $\varepsilon=3\!\times\!10^{-4}$ & 4,042 & 12,267 & 3,947 & 11,866 & 1,790 & \textbf{6,274} & 44,384 & 136,960$^{\text{m}}$ & 424,376 & 1,697,492 \\
\midrule
$k$-Fantope, $\varepsilon=10^{-2}$ & 200 & \textbf{639} & 282 & 857 & 320 & 1,121 & 282 & 891 & 425 & 1,689 \\
$k$-Fantope, $\varepsilon=3\!\times\!10^{-3}$ & 318 & \textbf{1,000} & 501 & 1,515 & 656 & 2,297 & 536 & 1,667 & 971 & 3,871 \\
$k$-Fantope, $\varepsilon=10^{-3}$ & 425 & \textbf{1,327} & 734 & 2,215 & 984 & 3,445 & 859 & 2,642 & 1,585 & 6,326 \\
$k$-Fantope, $\varepsilon=3\!\times\!10^{-4}$ & 593 & \textbf{1,836} & 958 & 2,888 & 1,352 & 4,733 & 31,047 & 99,776$^{\text{m}}$ & 1,487,298 & 5,949,212$^{\text{m}}$ \\
\bottomrule
\end{tabular}
  \par\smallskip
  \begin{minipage}{\linewidth}\footnotesize
    Pure quadratic-penalty schemes (\texttt{QP-APD}, \texttt{QP-AIPP}) require $\mathcal{O}(1/\varepsilon)$ penalty growth to enforce $\varepsilon$-feasibility, inflating inner subproblem conditioning (reaching $1{,}697{,}492$ evaluations for \texttt{QP-AIPP} at $\varepsilon = 3 \times 10^{-4}$ and hitting \texttt{MAX\_ITER\_REACHED} on $k$-Fantope). Dampened multiplier updates in \texttt{IALM} and \texttt{SProxALM} keep penalties moderate across the tolerance sweep.
  \end{minipage}
\end{table}

\begin{table}[htb]
\centering
\caption{Literature replication II-A: spectral matrix completion~\cite{kong2022spectral} (\texttt{float32}, $\text{tol}=10^{-3}$). Counts $g$ and $E_{\mathrm{tot}}$ come from the solver's oracle counter over outer and inner 1D ACG iterations (one thin SVD per outer step); superscript $\text{m}$ marks \texttt{MAX\_ITER\_REACHED}; bold marks fewest converged evaluations ($E_{\mathrm{tot}}$) per row.}
\label{tab:lit_rep_2a}
\scriptsize
\setlength{\tabcolsep}{4.0pt}
\begin{tabular}{@{}l r r r r r r@{}}
\toprule
Instance & \multicolumn{2}{c}{\textbf{DAICG (mono)}} & \multicolumn{2}{c}{\textbf{DAICG (nonmono)}} & \multicolumn{2}{c}{\textbf{IAICG}} \\
\cmidrule(lr){2-3}\cmidrule(lr){4-5}\cmidrule(lr){6-7}
 & $g$ & $E_{\mathrm{tot}}$ & $g$ & $E_{\mathrm{tot}}$ & $g$ & $E_{\mathrm{tot}}$ \\
\midrule
Spectral MC ($20\times 20$), $p=0.30$ & 4,868 & 17,070$^{\text{m}}$ & 4,859 & 17,034$^{\text{m}}$ & 3,905 & 13,218$^{\text{m}}$ \\
Spectral MC ($20\times 20$), $p=0.45$ & 2,405 & 8,426 & 2,335 & \textbf{8,170} & 4,046 & 13,782$^{\text{m}}$ \\
Spectral MC ($20\times 20$), $p=0.60$ & 1,612 & \textbf{5,606} & 1,800 & 6,258 & 3,602 & 12,006$^{\text{m}}$ \\
Spectral MC ($20\times 20$), $p=0.75$ & 1,055 & 3,662 & 1,003 & \textbf{3,482} & 2,936 & 9,786 \\
\bottomrule
\end{tabular}
  \par\smallskip
  \begin{minipage}{\linewidth}\footnotesize
    Applying Nesterov-style extrapolation to both the outer proximal-point sequence and the inner conditional-gradient subproblem lets \texttt{DAICG} reduce thin-SVD counts per unit of dual-gap reduction, converging for $p \ge 0.45$ where \texttt{IAICG} hits the iteration limit at $p \in \{0.30, 0.45, 0.60\}$.
  \end{minipage}
\end{table}

\begin{table}[htb]
\centering
\caption{Literature replication II-B: nonconvex--concave min--max QPs~\cite{kong2021minmax} (\texttt{float32}, $\text{opt\_tol}=10^{-4}$). \texttt{ProxPointMinMax} combines the outer anchor of~\cite{kong2021minmax} with inner \texttt{ExtraGradient}; bold marks fewest evaluations ($E_{\mathrm{tot}}$) or lowest objective.}
\label{tab:lit_rep_2b}
\scriptsize
\setlength{\tabcolsep}{3.5pt}
\begin{tabular}{@{}l r r r r r r r r r@{}}
\toprule
Instance & \multicolumn{3}{c}{\textbf{ProxPointMinMax}} & \multicolumn{3}{c}{\textbf{ExtraGradient}} & \multicolumn{3}{c}{\textbf{PDHG}} \\
\cmidrule(lr){2-4}\cmidrule(lr){5-7}\cmidrule(lr){8-10}
 & $g$ & $E_{\mathrm{tot}}$ & Obj & $g$ & $E_{\mathrm{tot}}$ & Obj & $g$ & $E_{\mathrm{tot}}$ & Obj \\
\midrule
NC--C QP ($16\times 16$), $m_y=0.05$ & 1,451 & 5,742 & $\mathbf{-8.973}$ & 172 & 686 & $-8.358$ & 194 & \textbf{462} & $-8.358$ \\
NC--C QP ($16\times 16$), $m_y=0.20$ & 1,330 & 5,258 & $\mathbf{-8.989}$ & 166 & 662 & $-8.388$ & 194 & \textbf{462} & $-8.388$ \\
NC--C QP ($16\times 16$), $m_y=0.50$ & 1,238 & 4,886 & $\mathbf{-9.020}$ & 166 & 662 & $-8.443$ & 194 & \textbf{462} & $-8.443$ \\
NC--C QP ($16\times 16$), $m_y=1.00$ & 1,250 & 4,934 & $\mathbf{-9.071}$ & 163 & 650 & $-8.522$ & 194 & \textbf{462} & $-8.522$ \\
\bottomrule
\end{tabular}
\end{table}

\begin{table}[htb]
\centering
\caption{Literature replication II-C: rank-deficient 3-block nonconvex QPs~\cite{kong2024dpadmm} (\texttt{float32}, $\text{tol}=10^{-3}$). Superscript $\text{m}$ marks \texttt{MAX\_ITER\_REACHED}; bold marks fewest converged evaluations ($E_{\mathrm{tot}}$) per row.}
\label{tab:lit_rep_2c}
\scriptsize
\setlength{\tabcolsep}{4.0pt}
\begin{tabular}{@{}l r r r r r r@{}}
\toprule
Instance & \multicolumn{2}{c}{\textbf{DP.ADMM}} & \multicolumn{2}{c}{\textbf{PAdaptADMM}} & \multicolumn{2}{c}{\textbf{ADMM ($\rho=5$)}} \\
\cmidrule(lr){2-3}\cmidrule(lr){4-5}\cmidrule(lr){6-7}
 & $g$ & $E_{\mathrm{tot}}$ & $g$ & $E_{\mathrm{tot}}$ & $g$ & $E_{\mathrm{tot}}$ \\
\midrule
3-Block QP ($n=24$), rank $r=1$ & 6,637,056 & 20,373,444 & 3,899,803 & 12,638,624$^{\text{m}}$ & 1,722 & \textbf{5,648} \\
3-Block QP ($n=24$), rank $r=2$ & 10,965,186 & 33,539,798 & 3,607,568 & 11,655,524$^{\text{m}}$ & 3,456 & \textbf{11,338} \\
3-Block QP ($n=24$), rank $r=4$ & 7,105,710 & 21,752,089 & 14,472,656 & 44,564,268$^{\text{m}}$ & 2,208 & \textbf{7,314} \\
3-Block QP ($n=24$), rank $r=6$ (full) & 6,139,138 & 18,765,512 & 4,206,973 & 13,482,404$^{\text{m}}$ & 822 & \textbf{2,774} \\
\bottomrule
\end{tabular}
  \par\smallskip
  \begin{minipage}{\linewidth}\footnotesize
    \texttt{DP.ADMM} requires $18.8\text{M}$--$33.5\text{M}$ evaluations here because its rank-deficient convergence guarantee relies on conservative theoretical dampening multipliers and small proximal steps, mirroring Table~\ref{tab:ext_cpu_2c}, whereas fixed-penalty \texttt{ADMM} at $\rho=5$ converges rapidly on these instances without a general rank-deficient guarantee.
  \end{minipage}
\end{table}

\begin{table}[htb]
\centering
\caption{Literature replication II-D: distributed nonconvex QPs~\cite[Table~1]{maia2026dqp} ($(m,n)$ dims, \texttt{float64} sequential CPU with JIT, 60\,s cap). Following~\cite{maia2026dqp}, $\text{rel\_tol}=10^{-3}$ sets absolute solver tolerances $\varepsilon_{\mathrm{opt}} = \text{rel\_tol}\cdot(1 + \|\nabla f(x_0)\|_2)$ and $\varepsilon_{\mathrm{feas}} = \text{rel\_tol}\cdot(1 + \|\mathcal{A}x_0 - b\|_2)$ (with \texttt{StoppingConfig} relative factors kept at $0$). \textbf{PAdapt-prac} uses adaptive $\tau$-bisection (\texttt{adaptive\_tau=True}); \textbf{PAdapt-theo} uses fixed geometric $\tau$. The 60\,s cap is checked between compiled stages in \texttt{PAdaptADMM}/\texttt{DP.ADMM}; single-stage \texttt{ADMM} omits \texttt{time\_limit} ($\texttt{max\_iters}=50{,}000$) to stay compiled. Bold marks fastest converged runtime.}
\label{tab:lit_rep_2d}
\scriptsize
\setlength{\tabcolsep}{3.5pt}
\begin{tabular}{@{}l r r r r r r r r@{}}
\toprule
Instance & \multicolumn{2}{c}{\textbf{PAdapt-prac}} & \multicolumn{2}{c}{\textbf{PAdapt-theo}} & \multicolumn{2}{c}{\textbf{DP.ADMM}} & \multicolumn{2}{c}{\textbf{ADMM}} \\
\cmidrule(lr){2-3}\cmidrule(lr){4-5}\cmidrule(lr){6-7}\cmidrule(lr){8-9}
 & $g$ & s & $g$ & s & $g$ & s & $g$ & s \\
\midrule
DQP $B=2$, $(2, 4)$ ($Bn=8$) & 2,126 & 3.25 & 5,386 & 4.34 & 1,420 & 2.95 & 724 & \textbf{0.61} \\
DQP $B=2$, $(4, 6)$ ($Bn=12$) & 7,744 & \textbf{6.03} & 31,590 & 8.64 & 61,514 & 14.12 & 200,000 & 34.86$^{\text{m}}$ \\
DQP $B=4$, $(4, 6)$ ($Bn=24$) & 14,216 & 7.87 & 146,784 & 27.32 & 12,518 & 6.68 & 2,016 & \textbf{1.14} \\
DQP $B=4$, $(4, 8)$ ($Bn=32$) & 11,894 & \textbf{8.74} & 233,746 & 48.38 & 45,726 & 18.89 & 80,896 & 17.10 \\
DQP $B=4$, $(8, 12)$ ($Bn=48$) & 447,102 & 61.30$^{\text{t}}$ & 394,758 & 63.83$^{\text{t}}$ & 66,734 & \textbf{19.40} & 400,000 & 62.44$^{\text{m}}$ \\
DQP $B=8$, $(8, 16)$ ($Bn=128$) & 594,944 & 99.99$^{\text{t}}$ & 762,240 & 107.58$^{\text{t}}$ & 106,974 & \textbf{28.26} & 800,000 & 105.48$^{\text{m}}$ \\
DQP $B=8$, $(16, 16)$ ($Bn=128$) & 714,470 & 111.14$^{\text{t}}$ & 820,132 & 112.68$^{\text{t}}$ & 110,122 & \textbf{31.16} & 800,000 & 100.47$^{\text{m}}$ \\
DQP $B=16$, $(16, 16)$ ($Bn=256$) & 276,988 & 67.78$^{\text{t}}$ & 751,170 & 112.33$^{\text{t}}$ & 306,598 & 67.37$^{\text{t}}$ & 1,600,000 & 189.44$^{\text{m}}$ \\
\bottomrule
\end{tabular}
\end{table}

\begin{table}[htb]
\centering
\caption{External CPU benchmarks I-A: conic optimization (\texttt{conic\_vs\_clarabel\_scs}, \texttt{float64}, $\text{tol}=10^{-4}$). First-order \proxax{} solvers report exact gradient evaluations ($g$) and steady-state wall time (ms); \textbf{CVXPY} invokes \texttt{CVXPY} with the \texttt{SCS} backend ($\texttt{eps}=\text{tol}$). Bold marks fastest converged solver per row.}
\label{tab:ext_cpu_1a}
\fontsize{6.6}{7.8}\selectfont
\setlength{\tabcolsep}{1.7pt}
\begin{tabular}{@{}l@{\hspace{4.5pt}} r r@{\hspace{5.5pt}} r r@{\hspace{5.5pt}} r r@{\hspace{5.5pt}} r r@{\hspace{5.5pt}} r r r r@{}}
\toprule
Instance & \multicolumn{2}{c@{\hspace{5.5pt}}}{\textbf{PANOC-ALM}} & \multicolumn{2}{c@{\hspace{5.5pt}}}{\textbf{IALM (APD)}} & \multicolumn{2}{c@{\hspace{5.5pt}}}{\textbf{QP-APD}} & \multicolumn{2}{c@{\hspace{5.5pt}}}{\textbf{QP-AIPP}} & \textbf{Clar.} & \textbf{SCS(d)} & \textbf{SCS(i)} & \textbf{CVXPY} \\
\cmidrule(r{5.5pt}){2-3}\cmidrule(r{5.5pt}){4-5}\cmidrule(r{5.5pt}){6-7}\cmidrule(r{5.5pt}){8-9}
 & $g$ & ms & $g$ & ms & $g$ & ms & $g$ & ms & ms & ms & ms & ms \\
\midrule
SOC Port. (n=32) & 614 & 9.31 & 1,459 & \textbf{1.80} & 10,994 & 5.08 & 19,352 & 24.19 & 7.95 & 3.78 & 5.98 & 70.11 \\
SOC Port. (n=128) & 1,125 & 17.90 & 2,966 & 8.38 & 18,710 & 45.31 & 57,184 & 238.9 & 14.74 & \textbf{1.14} & 6.77 & 8.95 \\
SOC Port. (n=512) & 2,348 & 134.1 & 5,441 & 211.1 & 134,052 & 4,927 & 115,191 & 5,766 & 78.41 & \textbf{20.78} & 141.2 & 72.24 \\
\midrule
ExpCone (k=1, n=3) & 168 & 1.64 & 142 & 1.17 & 475 & 1.53 & 1,797 & 4.37 & \textbf{0.12} & 0.20 & \textbf{0.12} & 5.80 \\
ExpCone (k=16, n=48) & 321 & 7.88 & 260 & 2.63 & 3,122 & 17.59 & 6,725 & 70.45 & \textbf{0.38} & 0.43 & 0.57 & 7.61 \\
ExpCone (k=64, n=192) & 360 & 9.95 & 292 & 5.11 & 5,119 & 39.16 & 9,004 & 129.4 & \textbf{0.84} & 1.17 & 1.74 & 5.65 \\
\midrule
Spec.\ SDP (n=8) & 301 & 7.14 & 206 & 1.93 & 2,631 & 8.77 & 4,488 & 26.19 & 3.02 & 1.30 & \textbf{0.89} & 8.48 \\
Spec.\ SDP (n=24) & 527 & 24.85 & 282 & 9.43 & 5,884 & 120.1 & 7,848 & 307.2 & 24.48 & \textbf{4.91} & 6.12 & 11.73 \\
Spec.\ SDP (n=48) & 621 & 149.4 & 367 & 54.54 & 6,483 & 1,416 & 9,444 & 3,836 & 705.3 & \textbf{30.31} & 31.77 & 35.71 \\
\bottomrule
\end{tabular}
\end{table}

\begin{table}[htb]
\centering
\caption{External CPU benchmarks I-B: convex--concave min--max optimization (\texttt{minmax\_\allowbreak convex\_\allowbreak concave}, \texttt{float64}, $\text{tol}=10^{-4}$). Bold marks fastest converged solver per row.}
\label{tab:ext_cpu_1b}
\scriptsize
\setlength{\tabcolsep}{3.0pt}
\begin{tabular}{@{}l r r r r r r r r r@{}}
\toprule
Instance & \multicolumn{2}{c}{\textbf{PDHG}} & \multicolumn{2}{c}{\textbf{ExtraGradient}} & \multicolumn{2}{c}{\textbf{ProxPointMinMax}} & \textbf{Clarabel} & \textbf{SCS(d)} & \textbf{SCS(i)} \\
\cmidrule(lr){2-3}\cmidrule(lr){4-5}\cmidrule(lr){6-7}
 & $g$ & ms & $g$ & ms & $g$ & ms & ms & ms & ms \\
\midrule
Matrix Game ($32\times 32$) & 3,970 & 17.71 & 4,039 & 98.77 & 5,512 & 140.9 & 0.74 & \textbf{0.57} & 2.97 \\
Matrix Game ($128\times 128$) & 1,442 & 14.33 & 987 & 45.64 & 11,069 & 435.2 & 16.37 & \textbf{7.12} & 77.40 \\
Matrix Game ($256\times 256$) & 1,250 & \textbf{25.32} & 1,006 & 76.07 & 8,501 & 597.5 & 161.8 & 51.64 & 690.7 \\
\midrule
Bilinear QP ($32\times 32$) & 386 & 2.10 & 454 & 11.37 & 3,928 & 96.33 & 1.03 & \textbf{0.57} & 8.74 \\
Bilinear QP ($128\times 128$) & 450 & \textbf{5.08} & 492 & 23.47 & 4,471 & 188.3 & 37.16 & 5.16 & 108.5 \\
Bilinear QP ($256\times 256$) & 418 & \textbf{12.10} & 541 & 46.23 & 4,995 & 399.9 & 241.1 & 27.00 & 638.8 \\
\bottomrule
\end{tabular}
\end{table}

\begin{table}[htb]
\centering
\caption{External CPU benchmarks II-A: nonconvex--concave min--max (\texttt{minmax\_\allowbreak nonconvex\_\allowbreak concave}, CPU \texttt{float64}, $\text{tol}=10^{-4}$). Superscript $\text{m}$ marks \texttt{MAX\_ITER\_REACHED}; bold marks fastest converged solver per row.}
\label{tab:ext_cpu_2a}
\scriptsize
\setlength{\tabcolsep}{2.8pt}
\begin{tabular}{@{}l r r r r r r r r@{}}
\toprule
Problem Instance & \multicolumn{2}{c}{\textbf{ProxPointMinMax}} & \multicolumn{2}{c}{\textbf{ExtraGradient}} & \multicolumn{2}{c}{\textbf{PDHG}} & \multicolumn{2}{c}{\textbf{Optax GDA (0.05)}} \\
\cmidrule(lr){2-3}\cmidrule(lr){4-5}\cmidrule(lr){6-7}\cmidrule(lr){8-9}
 & $g$ & ms & $g$ & ms & $g$ & ms & $g$ & ms \\
\midrule
NC--C QP (n=32, $m_y=0.05$) & 3,405 & 81.83 & 467 & 11.71 & 546 & \textbf{2.63} & 1,798 & 3.01 \\
NC--C QP (n=32, $m_y=0.2$) & 3,264 & 81.39 & 496 & 12.42 & 546 & \textbf{2.83} & 2,124 & 3.34 \\
NC--C QP (n=32, $m_y=1.0$) & 3,162 & 79.56 & 382 & 9.84 & 962 & \textbf{4.65} & 3,562 & 5.61 \\
NC--C QP (n=64, $m_y=0.2$) & 2,652 & 77.99 & 384 & 13.48 & 450 & \textbf{3.10} & 1,504 & 5.87 \\
NC--C QP (n=256, $m_y=0.2$) & 5,538 & 474.6 & 2,280 & 190.3 & 3,298 & \textbf{91.90} & 10,000 & 322.2$^{\text{m}}$ \\
\bottomrule
\end{tabular}
\end{table}

\begin{table}[htb]
\centering
\caption{External CPU benchmarks II-B: nuclear-norm matrix completion (\texttt{spectral\_\allowbreak vs\_\allowbreak clarabel\_\allowbreak scs}, CPU \texttt{float64}, $\text{tol}=10^{-4}$). Counts $g$ follow the solver's spectral oracle counter (one thin SVD per outer step); \texttt{CVXPY} dispatches \texttt{SCS} at $\texttt{eps}=\text{tol}$; bold marks fastest converged solver per row.}
\label{tab:ext_cpu_2b}
\scriptsize
\setlength{\tabcolsep}{2.8pt}
\begin{tabular}{@{}l r r r r r r r r r r@{}}
\toprule
Problem Instance & \multicolumn{2}{c}{\textbf{DAICG (mono)}} & \multicolumn{2}{c}{\textbf{DAICG (nonmono)}} & \multicolumn{2}{c}{\textbf{IAICG}} & \textbf{Clarabel} & \textbf{SCS(d)} & \textbf{SCS(i)} & \textbf{CVXPY} \\
\cmidrule(lr){2-3}\cmidrule(lr){4-5}\cmidrule(lr){6-7}
 & $g$ & ms & $g$ & ms & $g$ & ms & ms & ms & ms & ms \\
\midrule
Nuclear MC ($16\times 16$) & 1,093 & 18.52 & 1,046 & 17.33 & 1,097 & 18.34 & 93.71 & \textbf{3.61} & 3.89 & 13.63 \\
Nuclear MC ($32\times 32$) & 768 & 27.91 & 792 & 29.46 & 685 & 19.33 & 1,236 & \textbf{8.47} & 18.02 & 27.07 \\
Nuclear MC ($48\times 48$) & 703 & 109.3 & 696 & 190.0 & 525 & 169.0 & 5,301 & \textbf{18.69} & 36.24 & 53.66 \\
\bottomrule
\end{tabular}
\end{table}

\begin{table}[htb]
\centering
\caption{External CPU benchmarks II-C: $B$-block sharing QPs (\texttt{block\_vs\_clarabel\_scs}, CPU \texttt{float64}, $\text{tol}=10^{-3}$). Superscript $\text{m}$ marks \texttt{MAX\_ITER\_REACHED}; bold marks fastest converged solver per row.}
\label{tab:ext_cpu_2c}
\scriptsize
\setlength{\tabcolsep}{3.0pt}
\begin{tabular}{@{}l r r r r r r r r r@{}}
\toprule
Problem Instance & \multicolumn{2}{c}{\textbf{DP.ADMM}} & \multicolumn{2}{c}{\textbf{PAdaptADMM}} & \multicolumn{2}{c}{\textbf{ADMM}} & \textbf{Clarabel} & \textbf{SCS(d)} & \textbf{SCS(i)} \\
\cmidrule(lr){2-3}\cmidrule(lr){4-5}\cmidrule(lr){6-7}
 & $g$ & ms & $g$ & ms & $g$ & ms & ms & ms & ms \\
\midrule
Sharing QP (B=2, N=128) & 1,521,458 & 900.9$^{\text{m}}$ & 929,591 & 571.7$^{\text{m}}$ & 268 & \textbf{0.38} & 2.30 & 1.06 & 16.23 \\
Sharing QP (B=4, N=256) & 3,038,610 & 1,853$^{\text{m}}$ & 1,982,436 & 1,227$^{\text{m}}$ & 600 & \textbf{0.71} & 4.47 & 1.96 & 32.75 \\
Sharing QP (B=8, N=512) & 6,059,975 & 3,691$^{\text{m}}$ & 4,747,017 & 2,989$^{\text{m}}$ & 1,216 & \textbf{1.45} & 8.96 & 3.46 & 72.34 \\
\bottomrule
\end{tabular}
  \par\smallskip
  \begin{minipage}{\linewidth}\footnotesize
    \texttt{DP.ADMM} and \texttt{PAdaptADMM} target general nonconvex rank-deficient couplings using conservative theoretical dampening multipliers $\chi = \theta_{\mathrm{d}}^2/(2B(2-\theta_{\mathrm{d}})(1-\theta_{\mathrm{d}}))$ with $\theta_{\mathrm{d}} \in (0,1)$ per~\cite{kong2024dpadmm}, $c_0=1.0$, and \texttt{max\_stages=20} without exploiting block strong convexity $\mu_j=0.2$, hitting inner and stage iteration limits where convex linearized \texttt{ADMM} converges directly.
  \end{minipage}
\end{table}

\begin{table}[htb]
\centering
\caption{Discontinuous nonconvex proximal benchmarks (\texttt{px.prox.L0}, \texttt{CardinalityBall}; \texttt{float64} CPU, $\text{tol}=10^{-5}$). Unconstrained rows~\eqref{eq:form_sparse_l0} include fixed $2{,}000$-step \texttt{Optax PG} at $\eta = 1/(\|A\|_2^2 + \mu) \in \{0.1940, 0.1742\}$ and $\eta=0.05$ (\emph{uncert.}: no KKT check); \textbf{SuppGrad} is $\|(\nabla f + A_{\mathrm{eq}}^\top p)_S\|_2$ on $S = \{i : |x_i| > 10^{-12}\}$. Bold marks lowest objective and fastest runtime per task.}
\label{tab:ext_nonconvex_prox}
\scriptsize
\setlength{\tabcolsep}{2.4pt}
\begin{tabular}{@{}l l r r r r r r r@{}}
\toprule
Problem & Solver & \textbf{Obj.} & \textbf{NNZ} & \textbf{OptRes} & \textbf{FeasRes} & \textbf{SuppGrad} & $g$ & \textbf{Min / Med (IQR) ms} \\
\midrule
\texttt{L0Reg\_n200} & \texttt{PANOC} & 3.4226 & 20 & 7.30e-6 & 0.00e+0 & 6.12e-6 & 148 & 0.53 / 0.56 (0.11) \\
 & \texttt{AdapAPG} & \textbf{1.9327} & 15 & 5.67e-6 & 0.00e+0 & 1.45e-6 & 65 & 0.31 / 0.40 (0.11) \\
 & \texttt{ECG} & \textbf{1.9327} & 15 & 6.63e-6 & 0.00e+0 & 2.88e-6 & 46 & \textbf{0.22} / 0.23 (0.04) \\
 & \texttt{Optax PG(1/L)} & 3.5644 & 20 & \emph{uncert.} & 0.00e+0 & 1.42e-15 & 2,000 & 4.21 / 4.29 (0.18) \\
 & \texttt{Optax PG(0.05)} & 9.3963 & 5 & \emph{uncert.} & 0.00e+0 & 4.47e-15 & 2,000 & 4.18 / 4.36 (0.11) \\
\rowrule
\texttt{L0Reg\_n1000} & \texttt{PANOC} & 4.7264 & 22 & 6.10e-6 & 0.00e+0 & 5.59e-6 & 88 & 9.73 / 10.08 (0.55) \\
 & \texttt{AdapAPG} & \textbf{3.6369} & 25 & 2.41e-6 & 0.00e+0 & 1.57e-6 & 59 & 9.28 / 9.54 (0.32) \\
 & \texttt{ECG} & \textbf{3.6369} & 25 & 8.14e-6 & 0.00e+0 & 2.14e-6 & 32 & \textbf{5.19} / 5.61 (0.15) \\
 & \texttt{Optax PG(1/L)} & 5.1736 & 20 & \emph{uncert.} & 0.00e+0 & 2.44e-15 & 2,000 & 166.77 / 167.02 (0.82) \\
 & \texttt{Optax PG(0.05)} & 20.7199 & 3 & \emph{uncert.} & 0.00e+0 & 6.14e-15 & 2,000 & 164.42 / 166.30 (0.18) \\
\rowrule
\texttt{CardReg\_n200\_K15} & \texttt{PANOC} & \textbf{0.4327} & 15 & 9.26e-6 & 0.00e+0 & 4.41e-6 & 78 & 1.21 / 1.27 (0.08) \\
 & \texttt{AdapAPG} & \textbf{0.4327} & 15 & 9.63e-6 & 0.00e+0 & 7.01e-6 & 56 & 0.87 / 1.04 (0.17) \\
 & \texttt{ECG} & \textbf{0.4327} & 15 & 9.31e-6 & 0.00e+0 & 3.83e-6 & 42 & \textbf{0.49} / 0.56 (0.07) \\
 & \texttt{Optax PG(1/L)} & 1.4867 & 15 & \emph{uncert.} & 0.00e+0 & 1.63e-15 & 2,000 & 13.36 / 13.50 (0.15) \\
 & \texttt{Optax PG(0.05)} & 1.9692 & 15 & \emph{uncert.} & 0.00e+0 & 6.59e-15 & 2,000 & 13.68 / 13.72 (0.04) \\
\rowrule
\texttt{CardReg\_n1000\_K25} & \texttt{PANOC} & \textbf{1.1369} & 25 & 4.77e-6 & 0.00e+0 & 3.13e-6 & 70 & 11.96 / 12.35 (1.79) \\
 & \texttt{AdapAPG} & \textbf{1.1369} & 25 & 8.73e-6 & 0.00e+0 & 4.84e-6 & 47 & 10.97 / 11.29 (0.32) \\
 & \texttt{ECG} & \textbf{1.1369} & 25 & 7.03e-6 & 0.00e+0 & 1.82e-6 & 30 & \textbf{6.06} / 6.51 (0.23) \\
 & \texttt{Optax PG(1/L)} & 1.3508 & 25 & \emph{uncert.} & 0.00e+0 & 2.19e-15 & 2,000 & 257.61 / 258.65 (2.27) \\
 & \texttt{Optax PG(0.05)} & 3.8061 & 25 & \emph{uncert.} & 0.00e+0 & 9.36e-15 & 2,000 & 259.08 / 261.83 (2.45) \\
\midrule
\texttt{CardPort\_n100\_K10} & \texttt{PANOC-ALM} & $-0.2666$ & 10 & 3.09e-6 & 4.91e-6 & 2.59e-6 & 1,621 & \textbf{13.46} / 13.66 (0.22) \\
 & \texttt{IALM (APD)} & $\mathbf{-0.3394}$ & 10 & 9.57e-6 & 5.91e-6 & 8.13e-6 & 4,442 & 20.98 / 21.50 (0.09) \\
\rowrule
\texttt{CardPort\_n300\_K20} & \texttt{PANOC-ALM} & $-0.5152$ & 20 & 5.71e-6 & 7.27e-6 & 3.12e-6 & 1,527 & \textbf{39.00} / 39.81 (1.91) \\
 & \texttt{IALM (APD)} & $\mathbf{-0.5297}$ & 20 & 9.82e-6 & 8.72e-6 & 9.82e-6 & 8,439 & 214.53 / 215.65 (3.72) \\
\bottomrule
\end{tabular}
  \par\smallskip
  \begin{minipage}{\linewidth}\footnotesize
    Online Proposition~\ref{prop:refine} checks certify approximate $L$-stationarity (Remark~\ref{rem:discont_sparsity}) in $30$--$148$ gradient calls on the unconstrained tasks and $1{,}527$--$8{,}439$ on constrained \texttt{CardPort}; adaptive backtracking in \texttt{AdapAPG} and \texttt{ECG} recovers the planted $K \in \{15, 25\}$ supports.
  \end{minipage}
\end{table}

\begin{table}[htb]
\centering
\caption{Large-scale FFT matrix-free operators (\texttt{large\_matrix\_free}, \texttt{float64} CPU, $\text{tol}=10^{-6}$). \proxax{} reports gradient calls ($g$), compile time (s), and steady-state runtime (ms); bold marks fastest runtime and speedups $>1$. \texttt{Clarabel} exceeded 225\,s on 2D deblurring at $n=16{,}384$ and was omitted at $n=65{,}536$.}
\label{tab:mf_fft}
\scriptsize
\setlength{\tabcolsep}{3.5pt}
\begin{tabular}{@{}l r r r r r@{}}
\toprule
Problem Instance & \multicolumn{3}{c}{\textbf{proxax-PANOC}} & \textbf{Clarabel} & \textbf{Speedup} \\
\cmidrule(lr){2-4}
 & $g$ & Comp.\ (s) & Run (ms) & Run (ms) & vs.\ Clarabel \\
\midrule
\texttt{circ\_lasso\_n1024} ($n=1{,}024$) & 318 & 0.31 & \textbf{7.56} & 158.0 & \textbf{20.9$\times$} \\
\texttt{circ\_lasso\_n4096} ($n=4{,}096$) & 451 & 0.28 & \textbf{40.98} & 963.8 & \textbf{23.5$\times$} \\
\texttt{circ\_lasso\_n16384} ($n=16{,}384$) & 542 & 0.43 & \textbf{188.9} & 9,038 & \textbf{47.8$\times$} \\
\texttt{circ\_lasso\_n65536} ($n=65{,}536$) & 570 & 1.33 & \textbf{1,073} & --- & --- \\
\midrule
\texttt{deblur\_2d\_n1024} ($n=1{,}024$) & 202 & 0.34 & \textbf{4.70} & 3,388 & \textbf{720.9$\times$} \\
\texttt{deblur\_2d\_n4096} ($n=4{,}096$) & 210 & 0.32 & \textbf{13.18} & 31,475 & \textbf{2,388.1$\times$} \\
\texttt{deblur\_2d\_n16384} ($n=16{,}384$) & 219 & 0.37 & \textbf{62.48} & $>$225,000 & \textbf{$>$3,600$\times$} \\
\texttt{deblur\_2d\_n65536} ($n=65{,}536$) & 230 & 0.69 & \textbf{352.3} & --- & --- \\
\bottomrule
\end{tabular}
\end{table}

\begin{table}[htb]
\centering
\caption{Matrix-free factor-model, logistic regression, and dense QPs (\texttt{matrix\_\allowbreak free\_\allowbreak vs\_\allowbreak clarabel}, \texttt{float64} CPU, $\text{tol}=10^{-6}$). Superscript $\text{t}$ marks the 10\,s limit; bold marks fastest converged runtime and speedups $>1$.}
\label{tab:mf_factor}
\scriptsize
\setlength{\tabcolsep}{3.2pt}
\begin{tabular}{@{}l r r r r r r@{}}
\toprule
Problem Instance & \multicolumn{2}{c}{\textbf{IAIPAL}} & \multicolumn{2}{c}{\textbf{IALM}} & \textbf{Clarabel} & \textbf{Best Speedup} \\
\cmidrule(lr){2-3}\cmidrule(lr){4-5}
 & $g$ & Run (ms) & $g$ & Run (ms) & Run (ms) & vs.\ Clarabel \\
\midrule
FactorQP 1000 (n=1000,r=20,m=20) & 181 & \textbf{7.23} & 518 & 9.21 & 548.6 & \textbf{75.9$\times$} \\
FactorQP 2000 (n=2000,r=20,m=20) & 181 & \textbf{9.61} & 469 & 16.35 & 2,464 & \textbf{256.4$\times$} \\
FactorQP 3000 (n=3000,r=20,m=20) & 195 & \textbf{13.40} & 396 & 17.81 & 4,378 & \textbf{326.7$\times$} \\
LogReg 300 (N=300,n=300) & 12,378 & 388.1 & 2,449 & \textbf{31.97} & 128.0 & \textbf{4.0$\times$} \\
LogReg 600 (N=600,n=600) & 20,197 & 2,667 & 3,675 & \textbf{250.6} & 585.6 & \textbf{2.3$\times$} \\
LogReg 1000 (N=1000,n=1000) & 24,778 & 9,989 & 4,929 & \textbf{986.9} & 1,149 & \textbf{1.2$\times$} \\
DenseQP 1000 (n=1000,m=20,$\kappa$=20) & 261 & \textbf{115.1} & 1,681 & 458.1 & 470.0 & \textbf{4.1$\times$} \\
DenseQP 1500 (n=1500,m=20,$\kappa$=20) & 1,350 & 10,106$^{\text{t}}$ & 16,136 & 10,871$^{\text{t}}$ & \textbf{1,103} & --- \\
\midrule
\multicolumn{7}{@{}l}{\emph{Auxiliary-slack \texttt{Clarabel} formulation} ($w = F^\top x \in \R^{20}$, \texttt{ZeroConeT(20)}; isolated single-problem timing)} \\
FactorQP 1000 (slack Clar.) & --- & \textbf{2.19} & --- & --- & 29.08 & \textbf{13.3$\times$} \\
FactorQP 2000 (slack Clar.) & --- & \textbf{4.86} & --- & --- & 71.76 & \textbf{14.8$\times$} \\
FactorQP 3000 (slack Clar.) & --- & \textbf{8.24} & --- & --- & 92.00 & \textbf{11.2$\times$} \\
\bottomrule
\end{tabular}
  \par\smallskip
  \begin{minipage}{\linewidth}\footnotesize
    Auxiliary slacks $w = F^\top x \in \R^{20}$ in \texttt{Clarabel} match objectives within $1.41\times 10^{-6}$; matrix-free \texttt{IAIPAL} leads by $5.93\times$ SGM on the main-sweep timings and $12.0\times$ SGM in the isolated warm-cache run at bottom (where single-problem execution reduces CPU frequency-scaling and cache-eviction overhead relative to the full multi-problem sweep).
  \end{minipage}
\end{table}

\begin{table}[htb]
\centering
\caption{Sparse \texttt{BCOO} vs.\ dense arrays (\texttt{sparse\_\allowbreak bcoo\_\allowbreak vs\_\allowbreak clarabel}, $1\%$ nonzeros, \texttt{float64} CPU, $\text{tol}=10^{-6}$). Bold marks fastest converged runtime and speedups $>1$.}
\label{tab:bcoo_sparse}
\scriptsize
\setlength{\tabcolsep}{4.0pt}
\begin{tabular}{@{}l r r r r r r r r@{}}
\toprule
Problem Instance & \multicolumn{3}{c}{\textbf{IALM (BCOO)}} & \multicolumn{3}{c}{\textbf{IALM (dense)}} & \textbf{Clarabel} & \textbf{Speedup} \\
\cmidrule(lr){2-4}\cmidrule(lr){5-7}
 & $g$ & Comp.\,(s) & Run\,(ms) & $g$ & Comp.\,(s) & Run\,(ms) & Run\,(ms) & vs.\ Clarabel \\
\midrule
\texttt{sparse\_qp\_n1000} ($n=1{,}000$) & 6,006 & 0.63 & 94.61 & 6,004 & 1.82 & 639.5 & \textbf{72.56} & 0.77$\times$ \\
\texttt{sparse\_qp\_n2000} ($n=2{,}000$) & 4,621 & 0.87 & 311.4 & 4,638 & 7.35 & 3,960 & \textbf{238.3} & 0.77$\times$ \\
\texttt{sparse\_qp\_n4000} ($n=4{,}000$) & 2,630 & 1.38 & \textbf{645.9} & 1,752 & 18.82 & 13,615 & 982.3 & \textbf{1.52$\times$} \\
\texttt{sparse\_logreg\_n1000} ($n=1{,}000$) & 644 & 0.59 & \textbf{23.74} & 646 & 1.27 & 124.4 & 194.2 & \textbf{8.18$\times$} \\
\texttt{sparse\_logreg\_n2000} ($n=2{,}000$) & 699 & 0.72 & \textbf{98.55} & 701 & 2.87 & 901.1 & 615.6 & \textbf{6.25$\times$} \\
\texttt{sparse\_logreg\_n4000} ($n=4{,}000$) & 627 & 1.11 & \textbf{227.9} & 627 & 8.82 & 4,945 & 1,981 & \textbf{8.69$\times$} \\
\bottomrule
\end{tabular}
  \par\smallskip
  \begin{minipage}{\linewidth}\footnotesize
    On \texttt{sparse\_qp\_n4000}, \texttt{BCOO} cuts compile time $13.6\times$ and runtime $21.1\times$ relative to dense arrays; sparse gather ordering shifts floating-point summation near the $10^{-6}$ stopping threshold and triggers an extra outer stage update ($g=2{,}630$ vs.\ $1{,}752$).
  \end{minipage}
\end{table}

\begin{table}[htb]
\centering
\caption{Maros--M\'esz\'aros large-scale sparse QPs (8 instances, $n=1{,}000\text{--}10{,}197$, CPU \texttt{float64}, $\text{tol}=10^{-6}$, $10\text{\,s}$ cap). \texttt{QPALM} runs unscaled (\texttt{equilibrate=False}), \texttt{IAIPAL (BCOO)} uses default Ruiz scaling, and native \texttt{qpalm} uses default $\texttt{eps\_rel}=10^{-6}$. Columns \texttt{it} report outer(inner) ALM and Newton iterations; superscript $\text{t}$ marks timeouts; bold marks fastest runtime.}
\label{tab:mm_large}
\scriptsize
\setlength{\tabcolsep}{2.5pt}
\begin{tabularx}{\linewidth}{@{}l *{8}{R}@{}}
\toprule
Problem Instance & \textbf{Clar.} & \textbf{qpalm} & \multicolumn{2}{c}{\textbf{QPALM (FFI)}} & \multicolumn{2}{c}{\textbf{QPALM (Dense)}} & \multicolumn{2}{c}{\textbf{IAIPAL}} \\
\cmidrule(lr){4-5}\cmidrule(lr){6-7}\cmidrule(lr){8-9}
 & ms & ms & it & ms & it & ms & $g$ & ms \\
\midrule
\texttt{CVXQP1\_M (n=1000,m=500)} & 276.5 & \textbf{99.38} & 13(39) & 144.7 & 14(757) & 5,714 & 249,166 & 10,001$^{\text{t}}$ \\
\texttt{CVXQP2\_M (n=1000,m=250)} & 272.7 & \textbf{60.98} & 10(25) & 68.84 & 10(100) & 693.3 & 17,987 & 665.5 \\
\texttt{CVXQP3\_M (n=1000,m=750)} & 475.7 & \textbf{147.0} & 18(362) & 1,161 & 19(1,209) & 9,855 & 300,512 & 10,035$^{\text{t}}$ \\
\texttt{MOSARQP1 (n=2500,m=700)} & \textbf{8.32} & 12.47 & 5(15) & 86.42 & 6(125) & 949.5 & 2,198 & 117.9 \\
\texttt{STCQP1 (n=4097,m=2052)} & 640.9 & \textbf{99.24} & 10(17) & 2,797 & 10(98) & 7,127 & 6,967 & 1,718 \\
\texttt{STCQP2 (n=4097,m=2052)} & 1,486 & \textbf{181.5} & 11(22) & 2,923 & 3(169) & 11,832$^{\text{t}}$ & 18,124 & 4,318 \\
\texttt{CONT-050 (n=2597,m=2401)} & 39.39 & \textbf{19.60} & 4(8) & 120.1 & 9(705) & 10,296$^{\text{t}}$ & 128,493 & 10,001$^{\text{t}}$ \\
\texttt{CONT-100 (n=10197,m=9801)} & 941.8 & \textbf{497.7} & 5(20) & 3,254 & --- & OOM & 42,003 & 10,002$^{\text{t}}$ \\
\bottomrule
\end{tabularx}
  \par\smallskip
  \begin{minipage}{\linewidth}\footnotesize
    \texttt{QPALM (FFI)} reaches $503.2\text{\,ms}$ SGM vs.\ $88.15\text{\,ms}$ for \texttt{qpalm} and $265.3\text{\,ms}$ for \texttt{Clarabel}. Dense \texttt{QPALM} was skipped on \texttt{CONT-100} ($n=10{,}197$) because the dense system and factor workspace exceeds $1.6\text{\,GB}$.
  \end{minipage}
\end{table}

\begin{table}[htb]
\centering
\caption{Extended Maros--M\'esz\'aros audit across the remaining 80 parseable QPs ($n \le 10{,}200$, \texttt{float64} CPU, $\text{tol}=10^{-6}$, $10\text{\,s}$ cap applied uniformly to all non-converged instances, $k=10\text{\,ms}$ SGM; screening in Subsection~\ref{app:exp_audits}). Under uniform \texttt{FFI+Ruiz}, \proxax{} \texttt{QPALM} solves $44/46$ core plus $46/80$ extended QPs ($90/126$; $92/126$ with unscaled core \texttt{FFI}); \texttt{OSQP} omits the 15 small QPs. $^\dagger$\texttt{qpalm} \texttt{Total (/126)} combines $71/80$ extended and $23/23$ medium core QPs verified at $\texttt{eps\_rel}=0$ with $15/15$ small and $8/8$ large core QPs run at default $\texttt{eps\_rel}=10^{-6}$. Bold marks highest solve rate and lowest SGM.}
\label{tab:mm_audit_summary}
\scriptsize
\setlength{\tabcolsep}{3.5pt}
\begin{tabularx}{\linewidth}{@{}l r r r r@{\hspace{8pt}}>{\raggedright\arraybackslash}X@{}}
\toprule
Solver & \textbf{80-QP} & \textbf{Total (/126)} & \textbf{Conv.\ SGM} & \textbf{Cap.\ SGM} & \textbf{Non-Converged Breakdown (80-QP Audit)} \\
\midrule
\texttt{Clarabel 0.11.1} & \textbf{76/80} & \textbf{122/126} & \textbf{35.95\,ms} & \textbf{50.14\,ms} & 3 \texttt{AlmostSolved} (\texttt{YAO}, \texttt{LISWET9/12}); 1 solver-reported \texttt{PrimalInfeasible} (\texttt{POWELL20}) \\
\rowrule
\texttt{qpalm} (\CC{}, \texttt{eps\_rel=0}) & 71/80 & 117/126$^\dagger$ & 117.17\,ms & 197.82\,ms & 4 time limit (\texttt{CVXQP*\_L}, \texttt{POWELL20}); 2 max iter (\texttt{QCAPRI}, \texttt{QGROW22}); 3 solver-reported infeasible (\texttt{QPCBOEI2}, \texttt{QSHARE1B}, \texttt{QSCORPIO}) \\
\rowrule
\proxax{} \texttt{QPALM (FFI+Ruiz)} & 46/80 & 90/126 & 311.92\,ms & 1,377.19\,ms & 23 \texttt{TIME\_LIMIT}; 7 \texttt{MAX\_ITER}; 3 \texttt{NON\_FINITE} (\texttt{QSCSD1/6}, \texttt{QSHIP12S}); 1 XLA OOM (\texttt{EXDATA}, $108.1\text{\,GB}$ \texttt{jax.hessian} trace) \\
\rowrule
\texttt{OSQP 1.1.3} & 40/80 & --- & 168.79\,ms & 1,327.80\,ms & 21 max iter; 13 solved inaccurate; 4 infeasible/inacc.; 2 time limit (also 19/23 med., 8/8 large core) \\
\bottomrule
\end{tabularx}
\end{table}

\begin{table}[htb]
\centering
\caption{Batched implicit differentiation forward + VJP vs.\ \texttt{JAXopt 0.8.5} (\texttt{BoxOSQP} / acc.\ \texttt{PG}) and \texttt{cvxpylayers 1.2.0} (\texttt{float64} CPU, $\text{tol}=10^{-6}$). \textbf{px Err} and \textbf{JX Err} give relative $\ell_2$ gradient error vs.\ \texttt{cvxpylayers}; \textbf{vs.\ cvxpyl.} uses best \proxax{} column; bold marks fastest runtime.}
\label{tab:diff_vjp}
\scriptsize
\setlength{\tabcolsep}{2.4pt}
\begin{tabular}{@{}l@{\hspace{5pt}}r@{\hspace{6pt}}r r r r@{\hspace{6pt}}r r r@{}}
\toprule
Instance (Solver) & $g_{\text{fwd}}$ & \multicolumn{4}{c}{\textbf{Runtimes (ms)}} & \textbf{px Err} & \textbf{JX Err} & \textbf{vs.\ cvxpyl.} \\
\cmidrule(lr){3-6}
 & & \textbf{thr} & \textbf{vmap} & \textbf{JAXopt} & \textbf{cvxpyl.} & & & \\
\midrule
\texttt{qp\_layer\_n50\_B1} (IALM) & 1,328 & 1.64 & \textbf{0.96} & 1.52 & 14.05 & 6.47e-06 & 7.96e-06 & 14.64$\times$ \\
\texttt{qp\_layer\_n50\_B16} (IALM) & 26,204 & \textbf{9.01} & 37.49 & 42.81 & 70.81 & 8.52e-06 & 1.76e-03 & 7.86$\times$ \\
\texttt{qp\_layer\_n50\_B64} (IALM) & 116,079 & \textbf{42.93} & 252.1 & 134.65 & 227.7 & 1.04e-05 & 1.58e-03 & 5.30$\times$ \\
\texttt{qp\_layer\_n50\_B256} (IALM) & 420,971 & \textbf{156.2} & 1,109 & 926.97 & 806.7 & 1.07e-05 & 1.42e-02 & 5.16$\times$ \\
\texttt{simplex\_layer\_n100\_B1} (PANOC) & 46 & 1.12 & 0.80 & \textbf{0.53} & 26.29 & 8.51e-06 & 8.75e-06 & 32.86$\times$ \\
\texttt{simplex\_layer\_n100\_B16} (PANOC) & 640 & \textbf{7.80} & 8.47 & 15.04 & 114.5 & 3.86e-06 & 4.22e-05 & 14.68$\times$ \\
\texttt{simplex\_layer\_n100\_B64} (PANOC) & 2,471 & \textbf{26.34} & 37.84 & 58.67 & 344.1 & 5.51e-06 & 4.04e-05 & 13.06$\times$ \\
\texttt{simplex\_layer\_n100\_B256} (PANOC) & 10,479 & \textbf{88.86} & 193.7 & 303.94 & 1,566 & 4.27e-06 & 7.08e-05 & 17.62$\times$ \\
\texttt{l2ball\_layer\_n100\_B1} (PANOC) & 38 & 0.69 & 0.29 & \textbf{0.14} & 22.92 & 1.08e-06 & 4.09e-06 & 79.03$\times$ \\
\texttt{l2ball\_layer\_n100\_B16} (PANOC) & 624 & 6.29 & 2.50 & \textbf{1.78} & 127.1 & 1.25e-06 & 2.56e-06 & 50.84$\times$ \\
\texttt{l2ball\_layer\_n100\_B64} (PANOC) & 2,604 & 26.27 & 10.46 & \textbf{5.17} & 349.9 & 1.39e-06 & 2.99e-06 & 33.45$\times$ \\
\texttt{l2ball\_layer\_n100\_B256} (PANOC) & 9,988 & 87.87 & 44.52 & \textbf{28.90} & 1,574 & 1.09e-06 & 2.99e-06 & 35.36$\times$ \\
\bottomrule
\end{tabular}
  \par\smallskip
  \begin{minipage}{\linewidth}\footnotesize
    For $B \ge 16$, early-exit CPU \texttt{threads} beat \texttt{vmap} by $4.16\text{--}7.10\times$ on \texttt{qp\_layer} and $1.09\text{--}2.18\times$ on \texttt{simplex\_layer}. On homogeneous \texttt{l2ball\_layer}, \texttt{JAXopt PG} leads \proxax{} \texttt{vmap} by $1.40\text{--}2.07\times$. On \texttt{qp\_layer}, \texttt{cvxpylayers} at $\text{tol}=10^{-6}$ sets the $\sim 10^{-6}$ reference floor, while unregularized \texttt{JAXopt BoxOSQP} encounters near-degenerate active sets across 256 draws ($7.96\times 10^{-6}$ to $1.42\times 10^{-2}$).
  \end{minipage}
\end{table}

\begin{table}[htb]
\centering
\caption{50-step end-to-end Adam training loops (\texttt{diff\_training\_loop}, \texttt{float64} CPU, $\text{tol}=10^{-6}$). Column $g_{50}$ sums forward gradient calls across 50 steps; \textbf{thr} runs \texttt{batch\_\allowbreak implicit\_\allowbreak solve(...,}\allowbreak\texttt{ backend="threads")} per step, and \textbf{scan}/\textbf{JAXopt} fuse all 50 steps inside \texttt{jax.lax.scan} with \texttt{vmap}. Bold marks fastest runtime and speedup over \texttt{cvxpylayers}.}
\label{tab:diff_adam}
\scriptsize
\setlength{\tabcolsep}{2.8pt}
\begin{tabular}{@{}l r r r r r r r@{}}
\toprule
Instance & $g_{50}$ & \multicolumn{4}{c}{\textbf{Runtimes (ms)}} & Loss & Speedup \\
\cmidrule(lr){3-6}
 & & \textbf{thr} & \textbf{scan} & \textbf{JAXopt} & \textbf{cvxpylayers} & & vs.\ \texttt{cvxpyl.} / \texttt{JAXopt} \\
\midrule
\texttt{qp\_train\_n50\_B16} & 476,383 & \textbf{189.0} & 1,165 & 1,640 & 3,271 & 1.21806 & \textbf{17.30$\times$} / 8.68$\times$ \\
\texttt{simplex\_train\_n100\_B16} & 20,928 & \textbf{168.2} & 250.1 & 257.1 & 3,777 & 0.14787 & \textbf{22.46$\times$} / 1.53$\times$ \\
\texttt{qp\_train\_n50\_B64} & 1,926,962 & \textbf{691.3} & 5,785 & 7,554 & 10,498 & 1.38402 & \textbf{15.19$\times$} / 10.93$\times$ \\
\texttt{simplex\_train\_n100\_B64} & 88,512 & \textbf{581.6} & 1,196 & 1,265 & 12,401 & 0.13569 & \textbf{21.32$\times$} / 2.18$\times$ \\
\bottomrule
\end{tabular}
  \par\smallskip
  \begin{minipage}{\linewidth}\footnotesize
    Final training losses match \texttt{JAXopt BoxOSQP} ($1.22007$ for \texttt{JAXopt} vs.\ $1.21806$ for \proxax{} and \texttt{cvxpylayers} at $B=16$, and $1.38395$ vs.\ $1.38402$ at $B=64$).
  \end{minipage}
\end{table}

\begin{table}[htb]
\centering
\caption{Batched convex solves vs.\ thread-pooled \texttt{Clarabel} (\texttt{batch\_vs\_clarabel}, \texttt{float64} CPU, $\text{tol}=10^{-6}$; varying linear costs $q_i$ on \texttt{factor\_qp} and label vectors $y_i$ on \texttt{logreg\_simplex}). Columns $g$, \textbf{thr}, and \textbf{vmap} report \texttt{IAIPAL} on \texttt{factor\_qp} and \texttt{PANOC} on \texttt{logreg\_simplex}; \textbf{IALM (thr)} runs \texttt{IALM} with \texttt{backend="threads"}; \textbf{Clar.\,(d)} uses dense $Q$ and \textbf{Clar.\,(s)} uses auxiliary slacks $w = F^\top x \in \R^{20}$ (\texttt{ZeroConeT(20)}), each constructing a fresh \texttt{DefaultSolver} per batch item rather than calling \texttt{update\_q}. Speedup uses best \proxax{} column; bold marks fastest runtime and speedups $>1$.}
\label{tab:batch_clarabel}
\scriptsize
\setlength{\tabcolsep}{2.5pt}
\begin{tabular}{@{}l@{\hspace{6pt}}r r r r r r@{\hspace{7pt}}r@{}}
\toprule
Instance (Solver) & $g$ & \textbf{thr} (ms) & \textbf{vmap} (ms) & \begin{tabular}[t]{@{}r@{}}\textbf{IALM (thr)}\\[-1pt]($g$/ms)\end{tabular} & \begin{tabular}[t]{@{}r@{}}\textbf{Clar.\,(d)}\\[-1pt](ms)\end{tabular} & \begin{tabular}[t]{@{}r@{}}\textbf{Clar.\,(s)}\\[-1pt](ms)\end{tabular} & Speedup (d/s) \\
\midrule
\texttt{factor\_qp\_n500\_B1} (IAIPAL/IALM) & 186 & 1.45 & \textbf{1.13} & 566 / 2.62 & 135.5 & 12.17 & \textbf{119.9$\times$}/\textbf{10.8$\times$} \\
\texttt{factor\_qp\_n500\_B16} (IAIPAL/IALM) & 2,880 & \textbf{6.41} & 17.78 & 7,228 / 7.94 & 634.2 & 46.22 & \textbf{98.9$\times$}/\textbf{7.2$\times$} \\
\texttt{factor\_qp\_n500\_B64} (IAIPAL/IALM) & 11,577 & \textbf{25.49} & 87.33 & 29,675 / 25.79 & 1,863 & 154.78 & \textbf{73.1$\times$}/\textbf{6.1$\times$} \\
\texttt{logreg\_simplex\_n200\_B1} (PANOC) & 223 & \textbf{3.80} & 4.54 & --- & 113.6 & --- & \textbf{29.9$\times$}/--- \\
\texttt{logreg\_simplex\_n200\_B16} (PANOC) & 3,270 & \textbf{12.05} & 85.93 & --- & 2,836 & --- & \textbf{235.3$\times$}/--- \\
\texttt{logreg\_simplex\_n200\_B64} (PANOC) & 13,161 & \textbf{32.48} & 413.3 & --- & 10,960 & --- & \textbf{337.4$\times$}/--- \\
\bottomrule
\end{tabular}
  \par\smallskip
  \begin{minipage}{\linewidth}\footnotesize
    Em-dashes (---) occur on \texttt{logreg\_simplex} because \texttt{proximal=Simplex()} encodes the unit simplex directly without \texttt{IALM} or slack constraints. Pooling the three slack-reformulated \texttt{factor\_qp} rows with lifted exp-cone \texttt{logreg\_simplex} gives a $26.7\times$ SGM ratio ($k=10\text{\,ms}$).
  \end{minipage}
\end{table}

\begin{table}[htb]
\centering
\caption{Batched nonconvex solves vs.\ \texttt{alpaqa} (\texttt{batch\_vs\_alpaqa}, \texttt{float64} CPU, $\text{tol}=10^{-6}$, 5 repeats; \texttt{PANOC} on \texttt{box\_qp}, \texttt{IALM} on constrained QPs; \texttt{alpaqa 0.0.1} runs sequentially via Python callbacks without \CC{}/CasADi codegen). Entries report min ms with (median; IQR) underneath; speedup uses best \proxax{} column; bold marks fastest runtime and speedups $>1$.}
\label{tab:alpaqa_batch}
\scriptsize
\setlength{\tabcolsep}{4.8pt}
\begin{tabular}{@{}l r r r@{\hspace{8pt}}r r@{}}
\toprule
Instance & \multicolumn{4}{c}{\textbf{Runtimes: min / (med; IQR) ms}} & Speedup \\
\cmidrule(lr){2-5}
 & \textbf{vmap} & \textbf{thr ($c{=}1$)} & \textbf{thr ($c{=}4$)} & \textbf{alpaqa (seq)} & vs.\ \texttt{alpaqa} \\
\midrule
\texttt{box\_qp\_n100\_B1} & \begin{tabular}[t]{@{}r@{}}\textbf{0.30}\\(0.40; 0.00)\end{tabular} & \begin{tabular}[t]{@{}r@{}}0.42\\(0.53; 0.12)\end{tabular} & --- & \begin{tabular}[t]{@{}r@{}}0.89\\(1.52; 6.66)\end{tabular} & \textbf{2.97$\times$} \\
\rowrule
\texttt{box\_qp\_n100\_B16} & \begin{tabular}[t]{@{}r@{}}6.59\\(6.78; 0.18)\end{tabular} & \begin{tabular}[t]{@{}r@{}}4.79\\(5.03; 0.65)\end{tabular} & \begin{tabular}[t]{@{}r@{}}\textbf{3.72}\\(4.13; 0.19)\end{tabular} & \begin{tabular}[t]{@{}r@{}}19.19\\(23.29; 2.88)\end{tabular} & \textbf{5.16$\times$} \\
\rowrule
\texttt{box\_qp\_n100\_B64} & \begin{tabular}[t]{@{}r@{}}42.73\\(43.20; 0.19)\end{tabular} & \begin{tabular}[t]{@{}r@{}}17.68\\(18.02; 0.22)\end{tabular} & \begin{tabular}[t]{@{}r@{}}\textbf{10.29}\\(10.80; 0.73)\end{tabular} & \begin{tabular}[t]{@{}r@{}}117.71\\(157.93; 165.54)\end{tabular} & \textbf{11.44$\times$} \\
\rowrule
\texttt{lin\_qp\_n50\_B1} & \begin{tabular}[t]{@{}r@{}}\textbf{1.42}\\(1.44; 0.10)\end{tabular} & \begin{tabular}[t]{@{}r@{}}1.52\\(1.63; 0.06)\end{tabular} & --- & \begin{tabular}[t]{@{}r@{}}2.19\\(2.29; 0.90)\end{tabular} & \textbf{1.54$\times$} \\
\rowrule
\texttt{lin\_qp\_n50\_B16} & \begin{tabular}[t]{@{}r@{}}123.01\\(123.97; 1.04)\end{tabular} & \begin{tabular}[t]{@{}r@{}}\textbf{7.47}\\(7.82; 0.08)\end{tabular} & \begin{tabular}[t]{@{}r@{}}45.05\\(45.54; 16.70)\end{tabular} & \begin{tabular}[t]{@{}r@{}}58.00\\(58.83; 0.66)\end{tabular} & \textbf{7.76$\times$} \\
\rowrule
\texttt{lin\_qp\_n50\_B64} & \begin{tabular}[t]{@{}r@{}}603.21\\(607.07; 1.22)\end{tabular} & \begin{tabular}[t]{@{}r@{}}\textbf{20.40}\\(20.95; 0.57)\end{tabular} & \begin{tabular}[t]{@{}r@{}}104.58\\(122.28; 12.27)\end{tabular} & \begin{tabular}[t]{@{}r@{}}228.84\\(244.28; 2.08)\end{tabular} & \textbf{11.22$\times$} \\
\rowrule
\texttt{nl\_ball\_qp\_n50\_B1} & \begin{tabular}[t]{@{}r@{}}\textbf{0.69}\\(0.71; 0.02)\end{tabular} & \begin{tabular}[t]{@{}r@{}}0.77\\(0.88; 0.08)\end{tabular} & --- & \begin{tabular}[t]{@{}r@{}}2.72\\(3.01; 2.35)\end{tabular} & \textbf{3.94$\times$} \\
\rowrule
\texttt{nl\_ball\_qp\_n50\_B16} & \begin{tabular}[t]{@{}r@{}}12.63\\(12.77; 0.15)\end{tabular} & \begin{tabular}[t]{@{}r@{}}\textbf{4.92}\\(5.14; 0.25)\end{tabular} & \begin{tabular}[t]{@{}r@{}}6.25\\(6.55; 1.03)\end{tabular} & \begin{tabular}[t]{@{}r@{}}21.47\\(21.93; 0.38)\end{tabular} & \textbf{4.36$\times$} \\
\rowrule
\texttt{nl\_ball\_qp\_n50\_B64} & \begin{tabular}[t]{@{}r@{}}66.83\\(68.20; 1.66)\end{tabular} & \begin{tabular}[t]{@{}r@{}}\textbf{18.28}\\(18.87; 0.47)\end{tabular} & \begin{tabular}[t]{@{}r@{}}21.67\\(22.79; 3.15)\end{tabular} & \begin{tabular}[t]{@{}r@{}}85.17\\(86.35; 0.97)\end{tabular} & \textbf{4.66$\times$} \\
\bottomrule
\end{tabular}
  \par\smallskip
  \begin{minipage}{\linewidth}\footnotesize
    Setting \texttt{chunk\_size=4} accelerates homogeneous \texttt{box\_qp} batches ($6.29\text{\,ms}$ SGM over best chunk sizes); Panel~19's \texttt{px(c=4)} curve falls back to $c=1$ on $B=1$ rows. Batched \texttt{vmap} falls behind \texttt{alpaqa(seq)} on heterogeneous \texttt{lin\_qp} ($603.21$ vs.\ $228.84\text{\,ms}$ at $B=64$), and callback/GC jitter drives \texttt{alpaqa}'s $165.54\text{\,ms}$ IQR on \texttt{box\_qp\_n100\_B64}. In-process Python \texttt{f}/\texttt{grad\_f} callbacks serialize under Python's Global Interpreter Lock (GIL) in thread pools, so \texttt{alpaqa} is benchmarked sequentially here.
  \end{minipage}
\end{table}

\begin{table}[htb]
\centering
\caption{Single-instance nonconvex QPs vs.\ \texttt{alpaqa} (\texttt{panoc\_vs\_alpaqa}, \texttt{float64} CPU, $\text{tol}=10^{-6}$). \textbf{IAIPAL / PANOC} reports \texttt{PANOC} on \texttt{box\_qp} and \texttt{IAIPAL} on constrained QPs; speedup uses best \proxax{} column; bold marks fastest runtime and speedups $>1$.}
\label{tab:alpaqa_single}
\scriptsize
\setlength{\tabcolsep}{3.0pt}
\begin{tabular}{@{}l r r r r r r r r r@{}}
\toprule
Problem Instance & \multicolumn{2}{c}{\textbf{IAIPAL / PANOC}} & \multicolumn{2}{c}{\textbf{IALM (APD)}} & \multicolumn{2}{c}{\textbf{PANOC-ALM}} & \multicolumn{2}{c}{\textbf{alpaqa}} & \textbf{Speedup} \\
\cmidrule(lr){2-3}\cmidrule(lr){4-5}\cmidrule(lr){6-7}\cmidrule(lr){8-9}
 & $g$ & ms & $g$ & ms & $g$ & ms & $g$ & ms & vs.\ alpaqa \\
\midrule
\texttt{box\_qp\_n50} (PANOC) & 126 & \textbf{0.53} & --- & --- & --- & --- & 79 & 0.58 & \textbf{1.09$\times$} \\
\texttt{box\_qp\_n200} (PANOC) & 102 & 1.21 & --- & --- & --- & --- & 50 & \textbf{0.69} & 0.57$\times$ \\
\texttt{box\_qp\_n500} (PANOC) & 276 & 10.31 & --- & --- & --- & --- & 141 & \textbf{5.64} & 0.55$\times$ \\
\texttt{lin\_qp\_n50\_m25} & 441 & \textbf{2.85} & 1,818 & 3.15 & 1,226 & 6.02 & 308 & 3.72 & \textbf{1.31$\times$} \\
\texttt{lin\_qp\_n200\_m100} & 32,060 & 333.4 & 5,432 & \textbf{36.89} & 4,134 & 49.06 & 589 & 48.67 & \textbf{1.32$\times$} \\
\texttt{nl\_ball\_qp\_n50\_m25} & 176 & \textbf{0.77} & 718 & 2.79 & 730 & 4.69 & 110 & 1.68 & \textbf{2.18$\times$} \\
\texttt{nl\_ball\_qp\_n200\_m100} & 110 & \textbf{2.18} & 456 & 7.04 & 588 & 9.87 & 134 & 9.17 & \textbf{4.21$\times$} \\
\bottomrule
\end{tabular}
\end{table}

\begin{table}[htb]
\centering
\caption{Closed-loop 20-step MPC rollouts (\texttt{mpc\_rollout}, \texttt{float64} CPU, $\text{tol}=10^{-6}$, 5 repeats; \texttt{PANOC} on \texttt{mpc\_box}, \texttt{IAIPAL} on \texttt{mpc\_state}). Entries report min ms (with medians in parentheses on the primary \texttt{warm}/\texttt{thr} and \texttt{OSQP} columns) for \texttt{jax.lax.scan} (\textbf{cold}, \textbf{warm}, \textbf{thr}), persistent \texttt{OSQP} (sequential \textbf{OSQP-s} and thread-pooled \textbf{OSQP-t}), \texttt{alpaqa}, and \texttt{Clarabel}. \textbf{vs.\ C\,(O)} compares best \proxax{} against \texttt{Clarabel} and best \texttt{OSQP}; bold marks fastest runtime and \texttt{vs.\ C\,(O)} cells beating both.}
\label{tab:mpc_rollout}
\scriptsize
\setlength{\tabcolsep}{2.7pt}
\begin{tabular}{@{}l r r r r r r r r@{}}
\toprule
Instance & \textbf{cold} & \textbf{warm} & \textbf{thr} & \textbf{OSQP-s} & \textbf{OSQP-t} & \textbf{alpaqa} & \textbf{Clar.} & \textbf{vs.\ C\,(O)} \\
\midrule
\texttt{mpc\_box\_N10\_B1} & 0.35 & \textbf{0.25}\,(0.26) & --- & 1.14\,(1.32) & --- & 1.68 & 6.00 & \textbf{24.0$\times$\,(4.56$\times$)} \\
\texttt{mpc\_state\_N10\_B1} & 10.69 & 7.84\,(8.01) & --- & \textbf{3.81}\,(4.08) & --- & --- & 39.69 & 5.06$\times$\,(0.49$\times$) \\
\texttt{mpc\_box\_N20\_B1} & 1.44 & \textbf{1.12}\,(1.12) & --- & 3.84\,(4.84) & --- & 3.22 & 22.09 & \textbf{19.7$\times$\,(3.43$\times$)} \\
\texttt{mpc\_state\_N20\_B1} & 69.48 & 52.67\,(52.84) & --- & \textbf{10.65}\,(14.88) & --- & --- & 204.63 & 3.89$\times$\,(0.20$\times$) \\
\texttt{mpc\_box\_N10\_B16} & 7.79 & 6.71 & \textbf{1.26}\,(1.46) & 19.55 & 23.18\,(24.10) & 30.40 & 65.64 & \textbf{52.1$\times$\,(15.5$\times$)} \\
\texttt{mpc\_state\_N10\_B16} & 268.28 & 215.87 & 27.49\,(36.40) & 59.35 & \textbf{23.01}\,(23.67) & --- & 224.13 & 8.15$\times$\,(0.84$\times$) \\
\texttt{mpc\_box\_N20\_B16} & 41.18 & 31.53 & \textbf{4.54}\,(5.61) & 42.98 & 21.50\,(22.92) & 53.73 & 149.91 & \textbf{33.0$\times$\,(4.74$\times$)} \\
\texttt{mpc\_state\_N20\_B16} & 1,788.6 & 1,431.6 & 163.67\,(212.36) & 137.31 & \textbf{26.88}\,(27.63) & --- & 787.63 & 4.81$\times$\,(0.16$\times$) \\
\bottomrule
\end{tabular}
  \par\smallskip
  \begin{minipage}{\linewidth}\footnotesize
    On \texttt{mpc\_box}, \proxax{} leads \texttt{alpaqa} by $2.88\text{--}24.1\times$. Taking \texttt{OSQP-s} on \texttt{mpc\_box\_N10\_B16} lowers \texttt{OSQP}'s 8-row SGM from $12.05$ to $11.74\text{\,ms}$ ($0.80\times$).
  \end{minipage}
\end{table}

\begin{table}[htb]
\centering
\caption{GPU benchmarks I (NVIDIA RTX~3060, \texttt{jax[cuda12]}, $\text{tol}=10^{-4}$): batched conic and saddle QPs ($n=64$) in \texttt{float64}, plus \texttt{SaddleQP} \texttt{float32} GPU/CPU columns, against CPU \texttt{Clarabel} and \texttt{SCS (direct)} (direct single call at $B=1$, 8-worker \texttt{ThreadPoolExecutor} for $B > 1$). Batched \texttt{vmap} $g$ sums active non-converged evaluations across lanes; the rightmost column reports \texttt{CPU f64 (thr)} speedup over \texttt{Clarabel}, and bold marks fastest converged \texttt{float64} runtime.}
\label{tab:gpu_batched}
\scriptsize
\setlength{\tabcolsep}{1.9pt}
\begin{tabular}{@{}l r r r r r r r r r@{}}
\toprule
Problem Instance ($n=64$) & \multicolumn{2}{c}{\textbf{GPU \texttt{f64} (\texttt{vmap})}} & \multicolumn{2}{c}{\textbf{CPU \texttt{f64} (\texttt{thr})}} & \textbf{GPU \texttt{f32}} & \textbf{CPU \texttt{f32}} & \textbf{Clar.} & \textbf{SCS} & \textbf{CPU Spd.} \\
\cmidrule(lr){2-3}\cmidrule(lr){4-5}
 & $g$ & ms & $g$ & ms & ms & ms & ms & ms & vs.\ Clar. \\
\midrule
SOCP, B=1 (IALM) & 1,975 & 137.5 & 1,975 & 1.77 & --- & --- & 0.74 & \textbf{0.39} & 0.42$\times$ \\
SOCP, B=16 (IALM) & 30,432 & 221.6 & 30,430 & 5.34 & --- & --- & 7.25 & \textbf{3.52} & 1.36$\times$ \\
SOCP, B=64 (IALM) & 123,596 & 266.2 & 123,582 & 20.22 & --- & --- & 22.02 & \textbf{10.53} & 1.09$\times$ \\
SOCP, B=256 (IALM) & 492,241 & 352.3 & 492,109 & 77.13 & --- & --- & 81.53 & \textbf{38.93} & 1.06$\times$ \\
SOCP, B=1024 (IALM) & 1,965,223 & 798.9 & 1,964,931 & 295.2 & --- & --- & 314.8 & \textbf{187.8} & 1.07$\times$ \\
SaddleQP, B=1 (PDHG) & 322 & 13.84 & 322 & \textbf{1.12} & 11.28 & 0.92 & 3.66 & 1.34 & 3.26$\times$ \\
SaddleQP, B=16 (PDHG) & 5,888 & 51.07 & 5,888 & 8.03 & 16.24 & 7.65 & 21.26 & \textbf{5.96} & 2.65$\times$ \\
SaddleQP, B=64 (PDHG) & 23,232 & 126.8 & 23,232 & 30.85 & 20.78 & 29.21 & 65.70 & \textbf{17.50} & 2.13$\times$ \\
SaddleQP, B=256 (PDHG) & 92,576 & 163.0 & 92,576 & 120.6 & 36.41 & 116.7 & 245.5 & \textbf{61.71} & 2.04$\times$ \\
SaddleQP, B=1024 (PDHG) & 374,336 & 529.1 & 374,304 & 472.9 & 113.9 & 472.8 & 960.0 & \textbf{239.9} & 2.03$\times$ \\
\bottomrule
\end{tabular}
  \par\smallskip
  \begin{minipage}{\linewidth}\footnotesize
    From $B=1$ to $B=1{,}024$ on \texttt{SOCP}, GPU \texttt{f64} \texttt{vmap} scales by $5.8\times$, while CPU \texttt{thr} ($32.89\text{\,ms}$ \texttt{SOCP} SGM; $38.69\text{\,ms}$ across all 10 rows) stays faster. In \texttt{float32}, \texttt{SaddleQP} GPU \texttt{vmap} reaches $2.11\times$ vs.\ \texttt{SCS}, $4.15\times$ vs.\ \proxax{} CPU, $4.64\times$ vs.\ GPU \texttt{f64}, and $8.43\times$ vs.\ \texttt{Clarabel} at $B=1{,}024$ ($114.36\text{\,ms}$ median, $0.32\text{\,ms}$ IQR). On \texttt{SOCP}, GPU \texttt{f32} \texttt{PANOC-ALM} converges $100\%$ in $244.9$--$532.0\text{\,ms}$ but trails CPU \texttt{f64} due to backtracking kernel launches.
  \end{minipage}
\end{table}

\begin{table}[htb]
\centering
\caption{GPU benchmarks I-B (NVIDIA RTX~3060, \texttt{float32}, $\text{tol}=10^{-4}$): batched \texttt{BoxIneqQP} ($n=128, m=32$) comparing \proxax{} \texttt{PDHG} (cast as a Lagrangian \texttt{MinMaxProblem} with dual $y \in \R_+^m$) against \texttt{MPAX 0.2.4} \texttt{raPDHG} at $\texttt{eps\_rel}\in\{10^{-4}, 10^{-7}\}$. Column \texttt{f64} opt/feas gives worst-case post-hoc \texttt{float64} residuals; bold marks fastest run meeting $\le 10^{-4}$.}
\label{tab:gpu_mpax}
\scriptsize
\setlength{\tabcolsep}{3.0pt}
\begin{tabular}{@{}l r r r r r r r r r@{}}
\toprule
Batch & \multicolumn{3}{c}{\textbf{proxax PDHG (f32)}} & \multicolumn{3}{c}{\textbf{MPAX ($\mathrm{rel}{=}10^{-4}$)}} & \multicolumn{3}{c}{\textbf{MPAX ($\mathrm{rel}{=}10^{-7}$)}} \\
\cmidrule(lr){2-4}\cmidrule(lr){5-7}\cmidrule(lr){8-10}
$B$ & Conv & ms (med) & \texttt{f64} opt/feas & Conv & ms (med) & \texttt{f64} opt/feas & Conv & ms (med) & \texttt{f64} opt/feas \\
\midrule
1 & 1/1 & \begin{tabular}[t]{@{}r@{}}12.85\\(13.08)\end{tabular} & \begin{tabular}[t]{@{}r@{}}4.76e-05\\7.64e-06\end{tabular} & \textbf{1/1} & \textbf{\begin{tabular}[t]{@{}r@{}}10.26\\(10.77)\end{tabular}} & \textbf{\begin{tabular}[t]{@{}r@{}}5.41e-05\\2.60e-05\end{tabular}} & 1/1 & \begin{tabular}[t]{@{}r@{}}12.21\\(12.80)\end{tabular} & \begin{tabular}[t]{@{}r@{}}6.40e-06\\4.83e-06\end{tabular} \\
\rowrule
16 & \textbf{16/16} & \textbf{\begin{tabular}[t]{@{}r@{}}16.55\\(16.59)\end{tabular}} & \textbf{\begin{tabular}[t]{@{}r@{}}8.54e-05\\6.07e-05\end{tabular}} & 16/16 & \begin{tabular}[t]{@{}r@{}}10.61\\(10.72)\end{tabular} & \begin{tabular}[t]{@{}r@{}}4.56e-03\\4.39e-04\end{tabular} & 14/16 & \begin{tabular}[t]{@{}r@{}}1,512.1\\(1,519.0)\end{tabular} & \begin{tabular}[t]{@{}r@{}}4.68e-03\\4.03e-04\end{tabular} \\
\rowrule
64 & \textbf{64/64} & \textbf{\begin{tabular}[t]{@{}r@{}}30.26\\(30.56)\end{tabular}} & \textbf{\begin{tabular}[t]{@{}r@{}}8.64e-05\\8.21e-05\end{tabular}} & 64/64 & \begin{tabular}[t]{@{}r@{}}13.82\\(14.93)\end{tabular} & \begin{tabular}[t]{@{}r@{}}5.20e-03\\5.39e-04\end{tabular} & 57/64 & \begin{tabular}[t]{@{}r@{}}1,673.0\\(1,677.8)\end{tabular} & \begin{tabular}[t]{@{}r@{}}5.38e-03\\5.27e-04\end{tabular} \\
\rowrule
256 & \textbf{256/256} & \textbf{\begin{tabular}[t]{@{}r@{}}40.29\\(40.83)\end{tabular}} & \textbf{\begin{tabular}[t]{@{}r@{}}9.09e-05\\8.27e-05\end{tabular}} & 256/256 & \begin{tabular}[t]{@{}r@{}}17.50\\(17.57)\end{tabular} & \begin{tabular}[t]{@{}r@{}}5.41e-03\\6.49e-04\end{tabular} & 231/256 & \begin{tabular}[t]{@{}r@{}}2,325.9\\(2,334.3)\end{tabular} & \begin{tabular}[t]{@{}r@{}}5.38e-03\\6.49e-04\end{tabular} \\
\bottomrule
\end{tabular}
  \par\smallskip
  \begin{minipage}{\linewidth}\footnotesize
    \texttt{MPAX r2HPDHG} supports linear programs only, so \texttt{raPDHG} is the QP baseline. At $\texttt{eps\_rel}=10^{-7}$, \texttt{raPDHG} stalls at $100{,}105$ iterations.
  \end{minipage}
\end{table}

\begin{table}[htb]
\centering
\caption{GPU benchmarks II (NVIDIA RTX~3060, \texttt{minmax\_nonconvex\_concave}, $\text{opt\_tol}=10^{-4}$), with CPU \texttt{f64} \texttt{PDHG} from Table~\ref{tab:ext_cpu_2a}. Columns \textbf{EG} and \textbf{PP} abbreviate \texttt{ExtraGradient} (shown in \texttt{f32}) and \texttt{ProxPointMinMax} (shown in \texttt{f64}, matching each solver's stable GPU precision); superscript $\text{m}$ marks \texttt{MAX\_ITER\_REACHED}; bold marks fastest GPU time, and italic marks faster CPU \texttt{f64} time.}
\label{tab:gpu_minmax}
\fontsize{6.6}{7.8}\selectfont
\setlength{\tabcolsep}{1.6pt}
\begin{tabular}{@{}l@{\hspace{5pt}} r@{\hspace{5.5pt}} r r@{\hspace{5.5pt}} r r@{\hspace{5.5pt}} r r@{\hspace{5.5pt}} r r@{\hspace{5.5pt}} r r@{\hspace{5.5pt}} r r@{}}
\toprule
Instance & \textbf{CPU} & \multicolumn{2}{c@{\hspace{5.5pt}}}{\textbf{PDHG \texttt{f64}}} & \multicolumn{2}{c@{\hspace{5.5pt}}}{\textbf{PDHG \texttt{f32}}} & \multicolumn{2}{c@{\hspace{5.5pt}}}{\textbf{EG \texttt{f32}}} & \multicolumn{2}{c@{\hspace{5.5pt}}}{\textbf{PP \texttt{f64}}} & \multicolumn{2}{c@{\hspace{5.5pt}}}{\textbf{Optax \texttt{f64}}} & \multicolumn{2}{c@{}}{\textbf{Optax \texttt{f32}}} \\
\cmidrule(r{5.5pt}){3-4}\cmidrule(r{5.5pt}){5-6}\cmidrule(r{5.5pt}){7-8}\cmidrule(r{5.5pt}){9-10}\cmidrule(r{5.5pt}){11-12}\cmidrule(){13-14}
 & \texttt{f64} ms & $g$ & ms & $g$ & ms & $g$ & ms & $g$ & ms & $g$ & ms & $g$ & ms \\
\midrule
NC--C (n=32, $m_y=0.05$) & \emph{2.63} & 546 & 28.85 & 450 & \textbf{21.24} & 403 & 59.02 & 3,405 & 506.9 & 1,798 & 81.65 & 1,394 & 44.92 \\
NC--C (n=32, $m_y=0.2$) & \emph{2.83} & 546 & 26.69 & 482 & \textbf{24.48} & 437 & 66.98 & 3,264 & 489.1 & 2,124 & 96.89 & 1,540 & 79.27 \\
NC--C (n=32, $m_y=1.0$) & \emph{4.65} & 962 & 68.27 & 674 & \textbf{53.25} & 609 & 144.9 & 3,162 & 452.5 & 3,562 & 163.2 & 2,198 & 177.2 \\
NC--C (n=64, $m_y=0.2$) & \emph{3.10} & 450 & \textbf{29.24} & 610 & 47.93 & 490 & 103.8 & 2,652 & 524.9 & 1,504 & 91.43 & 2,068 & 137.2 \\
NC--C (n=256, $m_y=0.2$) & 91.90 & 3,298 & 225.4 & 1,282 & \textbf{65.19} & 715 & 112.1 & 5,538 & 1,018 & 10,000 & 670.3$^{\text{m}}$ & 6,166 & 274.0 \\
\bottomrule
\end{tabular}
  \par\smallskip
  \begin{minipage}{\linewidth}\footnotesize
    At $n=256$, GPU \texttt{f32} \texttt{PDHG} cuts GPU \texttt{f64} time by $3.46\times$ and beats CPU \texttt{f64} by $1.41\times$; \texttt{float32} rounding shifts adaptive $L_{\text{est}}$ step-size triggers on indefinite $Q_x$ ($1{,}282$ vs.\ $3{,}298$ gradients).
  \end{minipage}
\end{table}

\begin{table}[htb]
\centering
\caption{GPU benchmarks III: batched nonconvex Box-DQP scaling across execution backends (\texttt{padapt\_vmap\_gpu}, \texttt{float32}, batch size $N_{\mathrm{b}} \in \{1,8,32\}$, $\text{rel\_tol}=10^{-2}$ scaling absolute tolerances as in Table~\ref{tab:lit_rep_2d}, \texttt{adaptive\_tau=False}, $\texttt{max\_stages}=15$, $\texttt{max\_stage\_iters}=500$, $\texttt{max\_inner\_iters}=100$, under which $11/82$ batch draws hit iteration/stage caps). Batch totals (\textbf{CPU seq}, \textbf{CPU \texttt{vmap}}, \textbf{GPU \texttt{vmap}}) were logged at $1\text{\,ms}$ resolution while \textbf{CPU/inst} records unrounded per-instance mean time (hence the sub-millisecond difference at $N_{\mathrm{b}}=1$). Bold marks fastest batch total runtime per row.}
\label{tab:gpu_padapt}
\scriptsize
\setlength{\tabcolsep}{3.5pt}
\begin{tabular}{@{}l r r r r r r r r@{}}
\toprule
Config & Conv & Avg It. & Avg $g$ & Total $g$ & \multicolumn{4}{c}{\textbf{Runtimes (ms)}} \\
\cmidrule(lr){6-9}
 & & & & & \textbf{CPU seq} & \textbf{CPU/inst} & \textbf{CPU \texttt{vmap}} & \textbf{GPU \texttt{vmap}} \\
\midrule
$B=2$, $(m,n)=(16, 32)$, $N_{\mathrm{b}}=1$ & 1/1 & 43.0 & 2,986 & 2,986 & \textbf{1.00} & 1.37 & \textbf{1.00} & 213.0 \\
$B=2$, $(m,n)=(16, 32)$, $N_{\mathrm{b}}=8$ & 7/8 & 730.5 & 148,349 & 1,186,793 & \textbf{257.0} & 32.07 & 1,416 & 130,155 \\
$B=2$, $(m,n)=(16, 32)$, $N_{\mathrm{b}}=32$ & 27/32 & 918.2 & 190,626 & 6,100,030 & \textbf{1,254} & 39.19 & 14,804 & 286,229 \\
$B=2$, $(m,n)=(64, 128)$, $N_{\mathrm{b}}=1$ & 1/1 & 44.0 & 3,518 & 3,518 & \textbf{9.00} & 8.54 & \textbf{9.00} & 366.0 \\
$B=2$, $(m,n)=(64, 128)$, $N_{\mathrm{b}}=8$ & 7/8 & 668.5 & 135,628 & 1,085,022 & \textbf{2,138} & 267.22 & 14,398 & 119,693 \\
$B=2$, $(m,n)=(64, 128)$, $N_{\mathrm{b}}=32$ & 28/32 & 669.4 & 143,425 & 4,589,598 & \textbf{9,675} & 302.34 & 223,522 & 241,503 \\
\bottomrule
\end{tabular}
\end{table}

\endgroup
\end{document}